\documentclass[11pt,oneside]{amsart}

\usepackage{geometry}                
\usepackage{graphicx}
\usepackage{amssymb}
\usepackage{color}
\usepackage{bbm, dsfont}
\usepackage[hidelinks]{hyperref}
\usepackage{upgreek}

\hypersetup{
	colorlinks=false,
	pdfborder={0 0 0},
	pdfborderstyle={/S/U/W 0},
}

\numberwithin{equation}{section}

\usepackage{verbatim}

\usepackage[dvipsnames]{xcolor}

\usepackage{ulem}
\newtheorem{theorem}{Theorem}[section]
\newtheorem{lemma}[theorem]{Lemma}

\newtheorem{proposition}[theorem]{Proposition}

\theoremstyle{definition}
\newtheorem{definition}[theorem]{Definition}
\theoremstyle{remark}
\newtheorem{remark}[theorem]{Remark}
\newtheorem*{remark*}{Note}

\numberwithin{equation}{section}

\newcommand{\rfi}{\widehat{\mathcal{FI}}}
\newcommand{\wt}{\widetilde}

\newcommand{\yb}[1]{{\color{black}#1}}

\newcommand{\chgb}[1]{{\color{black}#1}} 
\newcommand{\ufr}{\mathfrak{u}}   
\definecolor{RevisionPurple}{RGB}{128,0,160}

\renewcommand{\mathbbm}[1]{\mathds{#1}}
\newcommand{\connect}[1]{\stackrel{#1}{\longleftrightarrow}}
\newcommand{\disconnect}[1]{\stackrel{#1}{\nleftrightarrow}}

\usepackage{amsmath}
\usepackage{mathrsfs}

\usepackage{verbatim}
\usepackage{amsmath,amssymb,amsthm}             
\usepackage{amssymb}             
\usepackage{amsfonts}            
\usepackage{mathrsfs}            
\usepackage{amsthm}
\usepackage{algorithm}  
\usepackage{algorithmicx}  
\usepackage{algpseudocode}  
\usepackage{mathtools}
\usepackage{commath}
\usepackage{physics}
\usepackage{bm}
\usepackage{graphicx}

\usepackage{float}
\usepackage{listings}
\usepackage{subfigure}
\usepackage{multirow}
\usepackage{color}
\usepackage{bbm}
\usepackage[export]{adjustbox}
\usepackage{enumerate}
\usepackage{bbm}

\usepackage{amsmath}
\usepackage{mathrsfs}

\begin{document}

	\title{Critical Threshold Asymptotics in 3D Finitary Random Interlacements}
	
		\author{Yijie Bi$^1$}
		\address[Yijie Bi]{Department of Pure Mathematics and Mathematical Statistics, University of Cambridge}
		\email{yb355@cam.ac.uk}
		\thanks{$^1$Department of Pure Mathematics and Mathematical Statistics, University of Cambridge. Most of this work was carried out while Y.~Bi was an undergraduate student at the School of Mathematical Sciences, Peking University.}

		\author{Zhenhao Cai$^2$}
		\address[Zhenhao Cai]{Faculty of Mathematics and Computer Science, Weizmann Institute of Science}
		\email{zhenhao.cai@weizmann.ac.il}
		\thanks{$^2$Faculty of Mathematics and Computer Science, Weizmann Institute of Science}

		\author{Xinyi Li$^3$}
		\address[Xinyi Li]{Beijing International Center for Mathematical Research, Peking University}
		\email{xinyili@bicmr.pku.edu.cn}
		\thanks{$^3$Beijing International Center for Mathematical Research, Peking University}	

		\author[Yuan Zhang]{Yuan Zhang$^4$}
        \address[Yuan Zhang]{Center for Applied Statistics, School of Statistics,
            Renmin University of China, Beijing, China}
        \email{zhang\_probab@ruc.edu.cn}
        \thanks{$^4$Center for Applied Statistics, School of Statistics,
        Renmin University of China, Beijing, China.}

	
	%
	%
	
\begin{abstract}
    We consider the asymptotics of the critical intensity 
    for Finitary Random Interlacements (FRI) on $\mathbb{Z}^3$ with respect to a geometric random fiber length with expectation $T$. We prove that this critical intensity admits an asymptotic limit of the form $cT^{-\frac12}$, where the pre-factor $c$ can be represented by the critical parameter of a new percolation model named Finitary Brownian Interlacements (FBI). In addition, we prove the equality of the critical parameters of the FBI model.
\end{abstract}
\maketitle
\section{Introduction}\label{sec:intro}

\subsection{Background: finitary random interlacements}
Finitary Random Interlacements (FRI) is a Poisson cloud of geometrically killed random walk trajectories. The model was introduced by Bowen in \cite{bowen2019finitary} to solve the Gaboriau--Lyons problem, and has been studied extensively in the past few years (see, e.g., \cite{bowen2019finitary,cai2021non,cai2021some,cai2022continuity,cai2023exact,procaccia2021percolation}). FRI can be viewed as a truncated version of Random Interlacements (RI), a model introduced by Sznitman in \cite{sznitman2010vacant} which has been intensively investigated over the last decade (see, e.g., \cite{teixeira2011fragmentation,10.1214/10-AOP545,sznitman2017disconnection,sznitman2012decoupling,10.1214/09-AOP450,10.1214/11-AOP683}, and \cite{drewitz2014introduction} for a self-contained introduction).

Let us recall the definition of FRI on $\mathbb Z^d$, $d\ge3$. The model is characterized by two parameters: the intensity $u>0$, which governs the density of trajectories, and the fiber length $T>0$, which determines the expected length of a trajectory. Let $W^{[0,\infty)}$ denote the set of all finite nearest-neighbor paths on $\mathbb Z^d$. For $x\in\mathbb Z^d$ and $T>0$, let $P_x^{(T)}$ be the law of a simple random walk started at $x$ and killed independently with probability $1/(T+1)$ at the beginning of each step (so that its number of steps is geometric with expectation $T$), and define the following $\sigma$-finite measure on $W^{[0,\infty)}$:
\begin{equation*}
    \nu^{(T)}:=\sum_{x\in\mathbb Z^d}\frac{2d}{T+1}\,P_x^{(T)}.
\end{equation*}

\begin{definition}\label{def_FRI}
    For $0<u,T<\infty$, let $\omega$ be a Poisson point process (PPP) on $W^{[0,\infty)}$ with intensity measure $u\nu^{(T)}$. The FRI with intensity $u$ and expected fiber length $T$, denoted by $\mathcal{FI}^{u,T}$, is the set of edges traversed by the trajectories in $\omega$.
\end{definition}

\begin{remark}
    With a slight abuse of notation, we sometimes also write $\mathcal{FI}^{u,T}$ for the underlying point process $\omega$ when no confusion arises.
\end{remark} 
For fixed $u$, as $T\to\infty$, the law of the trajectories of $\mathcal{FI}^{u,T}$ traversing an arbitrary finite set $A\subset\mathbb Z^d$ converges to that of the trajectories traversing $A$ in RI with intensity $u$, denoted by $\mathcal I^u$. This property was discussed in \cite{bowen2019finitary} and made rigorous in \cite{cai2021non}. Finite-range models similar to FRI (hereinafter referred to as ``finite-range interlacements'') have also played a significant role in the study of RI itself. For instance, in \cite{10.1214/23-EJP950} it was shown that RI is a factor of i.i.d.\ by means of the convergence in law of a sequence of finite-range interlacements, and the recent breakthroughs on the sharpness of the phase transition for the vacant set of RI \cite{duminil2024characterization,duminil2023finite,duminil2023phase} rely crucially on couplings between finite-range interlacements and RI to overcome the obstacles imposed by the long-range dependence of the latter.

In contrast to RI, whose range $\mathcal I^u$ almost surely percolates for all $u>0$ and $d\ge3$, FRI undergoes phase transitions with respect to both parameters as a bond percolation model. On the one hand, for fixed $u>0$, the percolative properties of $\mathcal{FI}^{u,T}$ as a function of $T$ have been studied in several papers. Bowen \cite{bowen2019finitary} proved the existence of infinite clusters in $\mathcal{FI}^{u,T}$ on non-amenable graphs for any fixed $u>0$ and sufficiently large $T$. It was shown in \cite{procaccia2021percolation} that $\mathcal{FI}^{u,T}$ on $\mathbb Z^d$ has a non-trivial phase transition with respect to $T$ for all $u>0$ and $d\ge3$. However, it was shown in \cite{cai2021non} that FRI is not stochastically monotone w.r.t.\ $T$, and the existence and uniqueness of a critical length $T_c$ remain open.

On the other hand, one may also fix $T$ and vary $u$; the model is then monotone in $u$ and the phase transition is unique. In \cite{cai2021some} it was proved that for each fixed $T>0$ there exists $\ufr_*(d,T)\in(0,\infty)$ (we use the Fraktur letter $\mathfrak u$ for the thresholds of FRI on $\mathbb Z^d$, in order to distinguish them from those of the rescaled model and of the FBI introduced below) such that the probability that $\mathcal{FI}^{u,T}$ on $\mathbb Z^d$ contains an infinite cluster is zero for $u\in(0,\ufr_*(d,T))$ and one for $u\in(\ufr_*(d,T),\infty)$. Concerning the asymptotics of $\ufr_*(d,T)$, it was shown in \cite{cai2021some} that $\ufr_*(d,T)\cdot T\to-\log(1-p_d^c)/2$ as $T\to0$, where $p_d^c$ is the critical parameter of Bernoulli bond percolation on $\mathbb Z^d$. Moreover, it was proved in \cite{cai2023exact} that for $d\ge3$ there exist constants $C_\dagger(d)>c_\dagger(d)>0$ such that for all sufficiently large $T$,
\begin{equation}\label{previous_bound}
    c_\dagger f_d(T)\le \ufr_*(d,T)\le C_\dagger f_d(T),
\end{equation}
where
\begin{equation*}
    f_d(T):=\left\{
        \begin{aligned}
            T^{-1/2},\ &d=3;\\
            T^{-1}\log T,\ &d=4;\\
            T^{-1},\ &d\ge5.
        \end{aligned}
        \right.
\end{equation*}
Similar estimates were established for the percolation of Wiener sausages in \cite{erhard2015asymptotics}. It was conjectured in \cite{cai2023exact} that $\ufr_*(d,T)/f_d(T)$ actually converges as $T\to\infty$, i.e., that the constants $c_\dagger$ and $C_\dagger$ in \eqref{previous_bound} can be taken arbitrarily close to each other. In \cite{bi2025asymptotics}, R{\'a}th and the authors of this paper proved this conjecture in dimensions $4$ and above by comparing the construction of the FRI cluster with a related branching process and identifying the FRI threshold with the critical parameter of the branching process. In this paper we confirm the conjecture in dimension three and identify the limit of the threshold.

\subsection{Finitary Brownian interlacements and main results}
In $\mathbb R^3$, two independent Brownian motions intersect with positive probability, whereas this is not the case in dimensions $d\ge4$ (see, e.g., \cite[Theorem 9.1]{morters2010brownian}). Inspired by \cite{erhard2015asymptotics}, and in view of Donsker's invariance principle, it is therefore natural to compare the clusters of FRI on $\mathbb Z^3$ with those of the following continuous analogue, which we call \emph{Finitary Brownian Interlacements} (FBI). Let $\wt W^{[0,\infty)}$ denote the space of continuous trajectories in $\mathbb R^3$ parameterized by a compact interval. For $x\in\mathbb R^3$, let $\wt P^x$ denote the law of a Brownian motion started at $x$ and killed at an independent exponential time of rate $1$ (here and throughout, Brownian motion is normalized so that its covariance matrix at time $t$ is $\frac t3 I_3$, where $I_3$ denotes the $3\times3$ identity matrix, i.e.\ its generator is $\frac16\Delta$), and let
\begin{equation}\label{eq:intro_nu}
    \nu:=\int_{\mathbb R^3}\wt P^x\,dx
\end{equation}
be the corresponding $\sigma$-finite measure on $\wt W^{[0,\infty)}$.
\begin{definition}\label{def:BFI}
    For $0<u<\infty$, the FBI point process $\Theta^u$ is a PPP on $\wt W^{[0,\infty)}$ with intensity measure $u\nu$. Its occupied set $\uptheta^u\subset\mathbb R^3$ is the union of the ranges of all trajectories in $\Theta^u$.
\end{definition}

Throughout the paper, $B(x,r)$ denotes the closed $\ell^\infty$-ball of radius $r$ centered at $x\in\mathbb R^3$ and $\partial B(x,r)$ its boundary; for $A_1,A_2,\mathcal J\subset\mathbb R^3$, we write $A_1\connect{\mathcal J}A_2$ if some connected component of $\mathcal J$ intersects both $A_1$ and $A_2$, and $A_1\connect{\mathcal J}\infty$ if $A_1$ intersects an unbounded connected component of $\mathcal J$ (see Section \ref{sec:prelim} for precise definitions). We associate with $\uptheta^u$ two critical intensities:
\begin{equation}\label{eq:intro_thresholds}
    \begin{aligned}
        \wt u_*&:=\sup\Big\{u>0:\ \mathbb P\big[B(0,\tfrac12)\connect{\uptheta^u}\infty\big]=0\Big\},\\
        \wt u_{**}&:=\sup\Big\{u>0:\ \inf_{R\in\mathbb N^*}\mathbb P\big[B(0,R)\connect{\uptheta^u}\partial B(0,2R)\big]=0\Big\}.
    \end{aligned}
\end{equation}
Here $\wt u_*$ is the usual percolation threshold, while $\wt u_{**}$ is the threshold of the ``strongly subcritical'' regime, in which annulus-crossing probabilities can be made arbitrarily small. Since $u\mapsto\uptheta^u$ is stochastically non-decreasing, one has $\wt u_{**}\le\wt u_*$. It is not hard to show that $\wt u_{**}>0$ and $\wt u_*<\infty$, so that $\uptheta^u$ undergoes a non-trivial percolation phase transition; see Proposition \ref{prop:nontrivial}, where this and similar facts about the other thresholds used in the paper are collected.

A closely related continuum model was recently studied by Jego and Lupu \cite{jego2026three}, who established a non-trivial percolation phase transition for the three-dimensional Brownian loop soup and, with a fixed lower cutoff on loop diameters, convergence of critical intensities under finite-range truncation. Unlike the scale-invariant Brownian loop soup, FBI is built from exponentially killed Brownian trajectories, whose faster upper-tail decay yields stronger locality and makes its percolative properties more tractable, while at the same time providing a natural finite-scale continuum counterpart of FRI.

The first main result of this paper confirms the conjecture of \cite{cai2023exact} in dimension three, and shows that the limiting constant is given by the critical intensity of the FBI.
\begin{theorem}\label{main_result}
    \begin{equation}\label{1.1}
        \lim_{T\to\infty}T^{1/2}\cdot \ufr_*(3,T)=\frac16\,\wt u_*.
    \end{equation}
\end{theorem}

The second main result is the equivalence of the critical parameters of the FBI.
\begin{theorem}\label{thm:sharpness}
    \begin{equation}\label{eq:sharpness}
        \wt u_{**}=\wt u_*.
    \end{equation}
\end{theorem}

\begin{remark}
    (i) Similar results on the equality of critical parameters have been established for the level-set percolation of the Gaussian free field \cite{duminil2023equality}, for the vacant set of RI \cite{duminil2023phase} and for FRI \cite{cai2022continuity}. For the first two models, the main obstacle is the long-range dependence, which is overcome by delicate renormalization arguments. The FBI, like FRI, has exponentially decaying correlations, so this obstacle is absent here. Instead, the main technical difficulty in our setting is the lack of a uniform lower bound on the capacity of FBI clusters, which makes the cost of gluing two clusters by a Brownian trajectory hard to control; see Section \ref{subsec:strategy}.

    (ii) In view of Theorem \ref{thm:sharpness}, the right-hand side of \eqref{1.1} may equivalently be written as $\frac16\wt u_{**}$. It is in fact this form which arises naturally from the proof, since the comparison between FRI and FBI is carried out at the level of annulus-crossing probabilities.

    (iii) We stress that Theorem \ref{thm:sharpness} is a statement on the equivalence of critical parameters, \chgb{which may also be extended to a stronger statement that the phase transition of FBI is sharp.} The terminology ``sharpness of the phase transition'' usually refers to the stronger property that connection probabilities decay exponentially fast throughout the subcritical regime; see, e.g., \cite{aizenman1987sharpness,duminil2019sharp}. Nevertheless, combined with the renormalization argument underlying Proposition \ref{cor:character**}, Theorem \ref{thm:sharpness} implies that for every $u<\wt u_*$, the probability $\mathbb P[B(0,\frac12)\connect{\uptheta^u}\partial B(0,R)]$ decays stretched-exponentially in $R$. Moreover, this stretched-exponential decay can in fact be strengthened to exponential decay by adapting the argument in \cite[Lemma 4.2 and Section 4.4]{duminil2020subcritical}. 
\end{remark}

\subsection{Strategy of the proofs}\label{subsec:strategy}

Before going into details, let us describe the overall strategy in words. The heuristic behind Theorem \ref{main_result} is that under the diffusive scaling $x\mapsto x/\sqrt T$, a geometrically killed random walk of expected length $T$ converges to an exponentially killed Brownian motion, so that FRI on $\mathbb Z^3$ with fiber length $T$ should look like the FBI at large scales; the factor $T^{1/2}$ in \eqref{1.1} and the constant $\frac16$ are exactly what is needed to match the intensities of the two models. Turning this heuristic into a statement about critical intensities is delicate for two reasons. First, the invariance principle only provides a coupling of the two models inside a fixed box (Proposition \ref{prop:coupling}), whereas percolation is a global property. We therefore work with the ``strongly subcritical'' threshold $\wt u_{**}$ of \eqref{eq:intro_thresholds} and its discrete analogue $u_{**}(T)$, which are characterized by annulus-crossing probabilities at a single, large but finite scale and are thus amenable to a local comparison (Proposition \ref{prop:DtoC}), and transfer the result to the usual thresholds afterwards by means of the equivalence of critical values for both models (\eqref{eq:intro_FRIsharp} and Theorem \ref{thm:sharpness}). Second, even under a coupling in which each trajectory of one model is uniformly close to its counterpart in the other, connectivity is not preserved: two discrete trajectories may pass close to each other without actually hitting each other, and vice versa. To handle this we compare the rescaled FRI with a slightly ``fattened'' version of itself, in which every trajectory is replaced by a small neighborhood of it, and show that fattening only changes the critical intensity by an arbitrarily small amount (Proposition \ref{prop:fattening}). The comparison of the fattened discrete model with the FBI is then carried out by a renormalization argument (Proposition \ref{prop:comparison}), which requires both models to have finite-range property; this is achieved by discarding the trajectories of large diameter, and a key step is to show that such a truncation does not change the strongly subcritical threshold of the FBI in the limit (Proposition \ref{prop:converge_ss}).

The proof of Theorem \ref{thm:sharpness} follows the (by now) classical route of the OSSS inequality, which again requires finite-range property. We therefore prove the corresponding result for the truncated FBI (Lemma \ref{lem:sub_sharp_trun}) and pass to the FBI itself by means of Proposition \ref{prop:converge_ss}, thus making it the common technical core for both of our main theorems. Its proof compares, via Russo's formula, the annulus-crossing probabilities of the FBIs truncated at two consecutive scales; the main difficulty, specific to the FBI, is the absence of a uniform lower bound on the capacity of its clusters. We now describe each individual step in more detail.

\medskip\noindent\textbf{Truncation of the FBI.} For $L>0$, let $\Theta^u_L$ denote the point process of trajectories $\eta$ in $\Theta^u$ whose diameters are \emph{bounded by $L$}, i.e., whose range is contained in $B(\eta(0),L)$, and let $\uptheta^u_L$ be its occupied set. We write $\wt u_*^L$ and $\wt u_{**}^L$ for the critical intensities of $\uptheta^u_L$ defined as in \eqref{eq:intro_thresholds}. Since $\uptheta^u_L$ is non-decreasing in $L$ and contained in $\uptheta^u$, the thresholds $\wt u_*^L$ and $\wt u_{**}^L$ are non-increasing in $L$ and bounded from below by $\wt u_*$ and $\wt u_{**}$ respectively; in particular, $\lim_{L\to\infty}\wt u_{**}^L$ exists. The truncated model enjoys the finite-range property, which the FBI itself lacks, and is therefore considerably more tractable. A common ingredient in the proofs of both main theorems is the fact that truncation does not affect the strongly subcritical threshold in the limit:
\begin{proposition}\label{prop:converge_ss}
    \begin{equation}\label{eq:FBI_convergence}
        \lim_{L\to\infty}\wt u_{**}^L=\wt u_{**}.
    \end{equation}
\end{proposition}
The proof of Proposition \ref{prop:converge_ss} is given in Section \ref{sec:converge_ss}; it follows the multi-scale scheme of \cite{duminil2023equality} and \cite{cai2022continuity}, applied to a geometric sequence of scales $(L_n)_{n\in\mathbb N}$. The key step is to show that the total mass of pivotal trajectories of large diameter is much smaller than that of the pivotal trajectories whose diameter is small. This is achieved through a geometric construction: given a pivotal trajectory of large diameter, we build, at an affordable probabilistic cost, a ``bridge'' of shorter trajectories which brings the two clusters to be connected close to each other, thereby producing pivotal trajectories of smaller diameter. A difficulty specific to the FBI is that its clusters admit no uniform lower bound on their capacity. Near the points where a long pivotal trajectory meets the two clusters, these clusters may carry an arbitrarily small capacity, so that the cost of the classical gluing constructions of \cite{duminil2023equality,cai2022continuity} cannot be controlled directly. We circumvent this issue by noting that small capacities also make long pivotal trajectories rare. More precisely, the total mass of such trajectories is bounded by a factor comparable to the product of the capacities of the two clusters restricted to the mesoscopic boxes where they meet the long pivotal trajectory, and this factor compensates for the cost of the gluing construction.

\medskip\noindent\textbf{From FRI to FBI.} To compare the discrete and the continuous models, we introduce in Section \ref{sec:prelim} the \emph{rescaled FRI} $\rfi^{u,T}$ (Definition \ref{def:sFRI}). Roughly speaking, it is obtained from FRI by shrinking the lattice $\mathbb Z^3$ by a factor $n_T:=\lfloor\sqrt T\rfloor$, choosing the killing rate $1-e^{-1/T}$ so that the trajectories have Brownian scaling, and normalizing the intensity so that each vertex of $n_T^{-1}\cdot\mathbb Z^3$ is the starting point of a ${\rm Poi}(un_T^{-3})$ number of trajectories. We denote by $u_*(T)$ and $u_{**}(T)$ the critical intensities of $\rfi^{u,T}$, defined as in \eqref{eq:intro_thresholds} (see also \eqref{eq:intro_alpha} for a generalized notation). The two models are related by the scaling identity
\begin{equation}\label{eq:intro_scaling}
    \ufr_*(3,T')=\frac16(T'+1)\,n_T^{-3}\cdot u_*(T),\qquad T':=(e^{1/T}-1)^{-1},
\end{equation}
see Lemma \ref{relation}. Moreover, since $\rfi^{u,T}$ is a deterministic spatial rescaling of $\mathcal{FI}^{u',T'}$ for suitable $u'$, the equivalence of critical parameters of FRI established in \cite{cai2022continuity} transfers to the rescaled model:
\begin{equation}\label{eq:intro_FRIsharp}
    u_*(T)=u_{**}(T)\quad\mbox{for all }T\ge1.
\end{equation}
As $(T')^{1/2}(T'+1)n_T^{-3}\to1$ when $T\to\infty$, Theorem \ref{main_result} is equivalent to
\begin{equation}\label{eq:intermediate}
    \lim_{T\to\infty}u_*(T)=\wt u_*.
\end{equation}
By \eqref{eq:intro_FRIsharp} and Theorem \ref{thm:sharpness}, the limit \eqref{eq:intermediate} is a consequence of Proposition \ref{prop:converge_ss} and the following comparison between the strongly subcritical thresholds of the rescaled FRI and of the (truncated) FBI.
\begin{proposition}\label{prop:DtoC}
    \begin{equation}\label{eq:sandwich}
        \wt u_{**}\le\liminf_{T\to\infty}u_{**}(T)\le\limsup_{T\to\infty}u_{**}(T)\le\lim_{L\to\infty}\wt u_{**}^L.
    \end{equation}
\end{proposition}
Indeed, Propositions \ref{prop:converge_ss} and \ref{prop:DtoC} yield $\lim_{T\to\infty}u_{**}(T)=\wt u_{**}$, which is turned into \eqref{eq:intermediate} by \eqref{eq:intro_FRIsharp} and Theorem \ref{thm:sharpness}; the details are given in Section \ref{sec:main}.

Both inequalities in \eqref{eq:sandwich} rely on a local coupling between $\rfi^{u,T}$ and $\Theta^u$ obtained from Skorokhod's embedding (Proposition \ref{prop:coupling}), under which, with high probability, every trajectory of $\Theta^u$ traversing a given box is within a small Hausdorff distance from a trajectory of $\rfi^{u,T}$ and vice versa.

For the bound on the lower limit in \eqref{eq:sandwich}, we use the following property of the strongly subcritical threshold: for $u\ge u_{**}(T)$ (resp.\ $u\ge\wt u_{**}$), the probability that $B(0,R)$ is connected to $\partial B(0,8R)$ in $\rfi^{u,T}$ (resp.\ $\uptheta^u$) is bounded from below by a universal constant, independent of $u$, $R$ and $T$ (Proposition \ref{cor:character**}). This follows from a standard renormalization argument based on a decoupling inequality (Proposition \ref{prop:decouple}). Given $u<\wt u_{**}$, the aforementioned coupling then shows that the crossing probabilities of $\rfi^{u,T}$ are small for $T$ large, which forces $u\le u_{**}(T)$.

The upper bound of the upper limit in \eqref{eq:sandwich} is more involved and occupies Sections \ref{sec:main}--\ref{sec:comparison}. Its proof consists of three steps. First, we show that slightly fattening the trajectories of the rescaled FRI (i.e., replacing each trajectory by its $r$-neighborhood for a small $r>0$) has a negligible effect on the critical intensity (Proposition \ref{prop:fattening}). For this we introduce a few further modifications of the rescaled FRI, and control their effect on the threshold through Russo's formula. A truncation in the diameter of the trajectories is introduced at this stage in order to obtain the finite-range property, which is why the limiting threshold of the truncated FBI, rather than that of the FBI itself, appears on the right-hand side of \eqref{eq:sandwich}. Second, we compare the truncated and fattened rescaled FRI with the FBI with the same modifications: using the coupling and a renormalization argument inspired by \cite{rath2013effect}, we show that the former is supercritical as soon as the latter is in its local uniqueness regime, i.e., above the threshold $\wt u_\#^{L,r}$ defined in \eqref{eq:intro_alpha} (Proposition \ref{prop:comparison}). Third, the truncated and fattened FBI has both the finite-range property and a ``sprinkling'' property (it dominates independent Bernoulli boxes paving $\mathbb R^3$), which allows us to adapt the arguments of \cite{cai2022continuity} and obtain the equality of all its thresholds, $\wt u_{**}^{L,r}=\wt u_*^{L,r}=\wt u_\#^{L,r}$ (Proposition \ref{prop:trivial_sharp}). Combining the three steps, letting $r\to0$ and then $L\to\infty$ yields the upper bound in \eqref{eq:sandwich}.

\medskip\noindent\textbf{Equivalence of critical values} for the FBI. We now turn to Theorem \ref{thm:sharpness}. As already mentioned, the inequality $\wt u_{**}\le\wt u_*$ is trivial. For the converse inequality, we first prove the corresponding result for the truncated model:
\begin{lemma}\label{lem:sub_sharp_trun}
    For all $L>0$, we have $\wt u_{**}^L=\wt u_*^L$.
\end{lemma}
Since the truncated FBI has the finite-range property, Lemma \ref{lem:sub_sharp_trun} follows from an adaptation of the argument of Duminil-Copin, Raoufi and Tassion \cite{duminil2020subcritical} for Bernoulli percolation, which is based on the OSSS inequality; see Section \ref{sec:sharpness}. Combined with Proposition \ref{prop:converge_ss} and the monotonicity of $\wt u_*^L$ in $L$, it gives
\begin{equation*}
    \wt u_{**}=\lim_{L\to\infty}\wt u_{**}^L=\lim_{L\to\infty}\wt u_*^L\ge\wt u_*,
\end{equation*}
which is Theorem \ref{thm:sharpness}. Note that the difficulty in proving Theorem \ref{thm:sharpness} directly lies in the lack of the finite-range property for $\uptheta^u$; Proposition \ref{prop:converge_ss} is precisely what allows us to bypass it.

\medskip\noindent\textbf{Summary of dependencies.} For the reader's convenience, we summarize the logical structure of the paper.
\begin{itemize}
    \item Theorem \ref{main_result} follows from \eqref{eq:intro_scaling}, \eqref{eq:intro_FRIsharp}, Theorem \ref{thm:sharpness} and Propositions \ref{prop:converge_ss} and \ref{prop:DtoC} (Section \ref{sec:main}).
    \item Proposition \ref{prop:converge_ss} is proved in Section \ref{sec:converge_ss}; its main inputs are the decoupling inequality (Proposition \ref{prop:decouple}) and the ``bridge'' construction (Proposition \ref{prop:french_stick}).
    \item The lower bound in Proposition \ref{prop:DtoC} follows from the coupling (Proposition \ref{prop:coupling}) and Proposition \ref{cor:character**} (Section \ref{subsec:lower}). The upper bound follows from Propositions \ref{prop:fattening}, \ref{prop:comparison} and \ref{prop:trivial_sharp} (Section \ref{subsec:upper}), the first two of which are proved in Sections \ref{sec:fattening} and \ref{sec:comparison} respectively.
    \item Theorem \ref{thm:sharpness} follows from Proposition \ref{prop:converge_ss} and Lemma \ref{lem:sub_sharp_trun} (Section \ref{sec:sharpness}).
\end{itemize}

\subsection{Organization of the paper}
Section \ref{sec:prelim} collects the notation, the preliminary estimates and the two basic tools used throughout the paper: a decoupling inequality and the local coupling between the rescaled FRI and the FBI. Section \ref{sec:converge_ss} is devoted to the proof of Proposition \ref{prop:converge_ss}, and Section \ref{sec:sharpness}, which relies only on Section \ref{sec:converge_ss}, contains the proof of Theorem \ref{thm:sharpness}. In Section \ref{sec:main} we prove Theorem \ref{main_result}, assuming Propositions \ref{prop:fattening} and \ref{prop:comparison}, which are proved in Sections \ref{sec:fattening} and \ref{sec:comparison} respectively. Several auxiliary results stated in Section \ref{sec:prelim} (in particular Lemmas \ref{lem:inter_estimate}, \ref{lem:longshort}, \ref{lemma4.4} and \ref{lemma4.5}, and the non-triviality of the thresholds, Proposition \ref{prop:nontrivial}) are standard, and we only indicate the ideas of their proofs.


\section{Notations and Preliminaries}\label{sec:prelim}
\subsection{General notation}\label{subsec:notation}
     Throughout the paper, $c,c',c'',\dots$ and $C,C',C'',\dots$ denote positive finite constants without any global meaning: their values may change from one occurrence to the next, even within a single chain of inequalities when no confusion is caused, and a constant introduced in the statement of a result keeps its meaning only within that statement and its proof. Constants carrying a numerical subscript ($c_1,c_2,\dots$ and $C_1,C_2,\dots$) are fixed throughout the paper, with the value assigned to them where they are first introduced. The dependence of a constant on parameters is recorded where the constant is introduced (e.g.\ $c'=c'(\epsilon)$), and constants carrying no such indication are universal. When the value of a constant plays no role, we also use the notation $\lesssim,\gtrsim$ introduced below to indicate their orders.

     We write $\mathbb N:=\{0,1,2,\dots\}$ and $\mathbb N^*:=\mathbb N\setminus\{0\}$. For any two real positive quantities depending on some set of parameters, say $f_n,g_n$, we write $f_n\lesssim g_n$ (resp. $f_n\gtrsim g_n$) if there exists some universal constant $c>0$ such that $cf_n\le g_n$ (resp. $f_n\ge cg_n$). Let $|\cdot|=|\cdot|_\infty$ (resp. $|\cdot|_1$) denote the  $l^\infty$-norm (resp. $l^1$-norm) on $\mathbb R^3$. For two nonempty subsets $A,B\subset\mathbb{R}^3$,  define the ${\ell}^\infty$ distance between $A$ and $B$ by $d(A,B):=\inf_{x\in A,y\in B}|x-y|$, and define the diameter of $A$ by ${\rm diam}(A):=\sup_{x,y\in A}|x-y|$. In addition, we introduce the Hausdorff distance between $A$ and $B$, $d_H(A,B):=\max\{h(A,B), h(B,A)\}$, where $h(A,B):=\sup_{x\in A}\inf_{y\in B}|x-y|$. For $r>0$ and $A\subset\mathbb{R}^3$ nonempty, let $B(A,r)=\{y\in\mathbb{R}^3:{\rm d}(y,A)\le r\}$ be $r$-neighborhood of $A$, and abbreviate $B(x,r)=B(\{x\},r)$ for $x\in\mathbb R^3$. For a countable space $\mathscr X$ equipped with the canonical sigma-field and a measure $\mathcal \mu$ on $\mathscr X$, we define the support of $\mu$ by ${\rm supp}(\mu)\coloneq\{x\in\mathscr X:\mu(x)>0\}$.
     
     Let $L_0\ge100$, $l_0\ge1000$ be even perfect squares to be specified later, and $\ell:=10\cdot 4^3$ be a constant. Write $\vec 1=(1,1,1)\in\mathbb Z^3$. For all $r>0$, we define the rescaled lattice with mesh size $r$ by $r\cdot \mathbb Z^3\coloneq\{rx:x\in\mathbb Z^3\}$. Two vertices $x,y\in r\cdot \mathbb Z^3$ are called nearest neighbors (resp. *-neighbors) if $|x-y|_1=r$ (resp. $|x-y|=r$). For all $n\in\mathbb N$, we define a coarse-grained lattice $\mathbb L_n\coloneq L_n\cdot\mathbb Z^3$, where $L_n\coloneq L_0\cdot(l_0)^n$. For all $T\ge1$, we let $n_T\coloneq\lfloor \sqrt T\rfloor$, define $\mathbb L_T^*\coloneq n_T^{-1}\cdot\mathbb Z^3$ and let $\mathscr E_T$ denote all the edges connecting nearest neighbors on $\mathbb L_T^*$. In particular, let $\mathscr E\coloneq\mathscr E_1$ denote the collection of edges on the lattice $\mathbb Z^3$. In the following sections, we will work on percolation models defined on both rescaled lattices and the Euclidean space $\mathbb{R}^3$. For consistency, we embed the lattices as subsets of $\mathbb R^3$, and interpret bond percolation on those lattices as continuum percolation on $\mathbb R^3$. 

    We denote the collection of unit grid faces by
    \begin{equation}\label{eq:faces}
        \mathbb F:=\big\{z+\{t\in[0,1]^3:t_i=0\}:z\in\mathbb Z^3,\ i\in\{1,2,3\}\big\}.
    \end{equation}

    \hspace{\fill}

    \textbf{Connection between subsets of} $\mathbb{R}^3$\textbf{:} For any $A,B,I\subset\mathbb{R}^3$, we say $A$ and $B$ are connected by ${I}$ if either $A\cap B\neq\emptyset$ or there is a cluster (path-connected component) of $ I$ which we denote by $\mathcal{C}$ such that $A\cap\mathcal{C}\neq\emptyset$ and $B\cap\mathcal{C}\neq\emptyset$. We denote this event by $\{A\stackrel{ I}{\longleftrightarrow}B\}$ or $\{A\longleftrightarrow B\mbox{ in I}\}$. We say $A$ is connected to infinity in $ I$ if $A$ intersects a cluster of $ I$ with infinite diameter, and we denote this event by $\{A\stackrel{I}{\longleftrightarrow}\infty\}$. Similarly, For two vertex sets $A,B\subset\mathbb Z^3$(resp. $\mathbb L_T^*$) and an edge set $\mathcal E\subset\mathscr E$(resp. $\mathscr E_T$), we say $A,B$ are connected by $\mathcal E$ if there is a finite nearest-neighbor path on $\mathbb Z^3$ (resp. $\mathbb L_T^*$) that only traverses edges in $\mathcal E$, and denote this event by $\{A\stackrel{\mathcal E}{\longleftrightarrow}B\}$; we say that $A$ is connected to infinity in $\mathcal E$ and write $\{A\stackrel{\mathcal E}{\longleftrightarrow}\infty\}$ if there is an infinite self-avoiding nearest-neighbor path composed of edges in $\mathcal E$ starting from $A$.

    \hspace{\fill}

    \textbf{Trajectories on $\mathbb L_T^*$ and $\mathbb{R}^3$:} Let $W_T^{[0,\infty)}$ denote the collection of all finite nearest-neighbor paths (trajectories) on $\mathbb L_T^*$, and let $\widetilde W^{[0,\infty)}$ denote the set of all continuous curves on $\mathbb R^3$ parameterized by a closed interval $[0,t]$($0\le t<\infty$). Similarly, let $\widetilde W^\infty$ denote the collection of all continuous curves parameterized by $t\in[0,\infty)$ that tends to infinity as $t\to\infty$. For $\eta=(\eta(i))_{i=0}^t\in  W^{[0,\infty)}_T$ (resp. $\eta=(\eta(s))_{_{0\le s\le t}}\in \widetilde W^{[0,\infty)}$), let $|\eta|\coloneq t$ denote the length of $\eta$. For $\eta\in W^{{[0,\infty)}}_T$ (resp. $\widetilde W^{[0,\infty)}$) and $0\le a<b\le |\eta|$, let $\eta[a,b]$ denote the sub-path $(\eta(i))_{\lfloor a\rfloor\le i\le\lceil b\rceil}$ (resp. $(\eta(s))_{a\le s\le b}$).

    For $\eta\in W_T^{[0,\infty)}$, let ${\rm range}(\eta)\subset\mathbb R^3$ be the polygonal line connecting $\eta(0),\eta(1),...,\eta(|\eta|)$ in sequence. Similarly, for $\eta\in \widetilde W^{[0,\infty)}$, we define ${\rm range}({\eta}):=\{{\eta}(t):0\leq t\leq|\eta|\}$. We further define the ``diameter'' of $\eta$ by
    \begin{equation}\label{eq:intro_D}
        {\rm D}(\eta):=\inf\{r>0:{\rm range}(\eta)\subset B(\eta(0),r)\}.
    \end{equation}
    To simplify the notation, we sometimes identify $\eta$ with ${\rm range}(\eta)$ when no confusion arises (e.g. $B(\eta,r)\coloneq B({\rm range}(\eta),r)$).

    For any point measure $\mathcal X$ on $\wt W^{[0,\infty)}$ or $W_T^{[0,\infty)}$ and any subset $A\subset\mathbb R^3$, define the restriction of $\mathcal X$ to trajectories starting from $A$ by
    \begin{equation}\label{eq:def_X[A]}
        \mathcal X[A]:=\sum_{\eta\in\mathcal X}\delta_\eta\mathbbm 1_{\eta(0)\in A},
    \end{equation}
    and that to trajectories traversing $A$ by
    \begin{equation}\label{eq:intro_X(A)}
        \mathcal X(A):=\sum_{\eta\in\mathcal X}\delta_\eta\mathbbm 1_{\{{\rm range}(\eta)\cap A\neq\emptyset\}}.
    \end{equation}
    Define the occupied set of $\mathcal X$ by
    \begin{equation}\label{eq:def_OX}
        \mathcal O(\mathcal X):=\bigcup_{\eta\in\mathcal X}{\rm range}(\eta).
    \end{equation}

    We will frequently use the following notion of ``pivotal set''. We say that an event $\mathcal E$ on subsets of $\mathbb R^3$ is increasing if $\mathcal J\in\mathcal E$ and $\mathcal J\subset\mathcal J'$ imply $\mathcal J'\in\mathcal E$. For any deterministic set $A\subset\mathbb R^3$, any increasing event $\mathcal E$ and any random subset $\mathcal J\subset\mathbb R^3$, we say that $A$ is pivotal in $\mathcal J$ for $\mathcal E$ if the following event happens:
    \begin{equation}\label{eq:pivotal_general}
        {\rm Piv}_A(\mathcal J;\mathcal E):=\{\mathcal J\notin\mathcal E\}\cap\{\mathcal J\cup A\in\mathcal E\}.
    \end{equation}
    For a trajectory $\eta$, we write ${\rm Piv}_\eta(\mathcal J;\mathcal E):={\rm Piv}_{{\rm range}(\eta)}(\mathcal J;\mathcal E)$. The most important example is that of connection events: for any two deterministic non-empty subsets $A_1,A_2\subset\mathbb R^3$, we say that $A$ is pivotal in $\mathcal J$ for the connection between $A_1$ and $A_2$ if the following event happens:
    \begin{equation}\label{eq:intro_pivotal}\begin{aligned}
        {\rm Piv}_A(\mathcal J;A_1,A_2):={\rm Piv}_A\big(\mathcal J;\{A_1\connect{}A_2\}\big)=&\{A_1\connect{\mathcal J}A_2\}^c\cap\{A_1\connect{\mathcal J\cup A}A_2\}.
    \end{aligned}\end{equation}
    We will sometimes write ${\rm Piv}_A$ for short if there is no risk of confusion.

\subsection{Killed random walks and Brownian motions}\label{subsec:killed}
    For $x\in\mathbb Z^3$(resp. $\mathbb L_T^*$), let $Q^x$ (resp. $Q^{x,T}$) be the law of the simple random walk on $\mathbb Z^3$ (resp. $\mathbb L_T^*$) starting from $x$, denoted by $S$. For $x\in\mathbb R^3$, let $\widetilde{Q}^x$ denote the law of the Brownian motion starting from $x$ denoted by $W$; as stated in Section \ref{sec:intro}, $W$ is normalized so that $W_t-W_0$ has covariance matrix $\frac t3I_3$, i.e.\ its generator is $\frac16\Delta$. We will also use the notations for killed trajectories on $\mathbb L_T^*$ for $T\ge1$ and on $\mathbb R^3$ defined below. For $x\in\mathbb R^3$, let $\widetilde P^x$ be the law of the exponentially killed Brownian motion $W[0,\tau]$, where $W$ is a Brownian motion starting from $x$ and $\tau\sim{\rm Exp}(1)$ is an independent killing time. Similarly, for $T\ge1$ and $x\in\mathbb L_T^*$, let $P^{x,T}$ be law of $S[0,\sigma]$, where $S$ is a simple random walk on $\mathbb L_T^*$ starting from $x$ and $\sigma\sim{\rm Geo}(1-e^{-1/T})$ is independent. In other words, $P^{x,T}$ is the law of a geometrically killed simple random walk with starting point $x$ and killing rate $1-e^{-1/T}$ at each step. (We take the killing rate of the random walk as above so as to  technically facilitate its comparison with the exponentially killed Brownian motion.) For $x,y\in\mathbb L_T^*$ (resp. $x,y\in\mathbb R^3$), we define the product measure $P^{x,y,T}\coloneq P^{x,T}\times P^{y,T}$ (resp. $\widetilde P^{x,y}\coloneq \widetilde P^x\times \widetilde P^y$), and denote the two independent random walks (resp. Brownian motions) and their killing times by $S^1,S^2$ (resp. $W^1,W^2$) and $\sigma_1,\sigma_2$ (resp. $\tau_1,\tau_2$) respectively. 

    \hspace{\fill}

    \textbf{Potential theory}: For a simple random walk $S$ on $\mathbb Z^3$ (resp. $\mathbb L_T^*$) and any nonempty $A\subset\mathbb Z^3$ (resp. $\mathbb L_T^*$), we define the first hitting/entrance time of $A$ by $S$ by
    \begin{align*}
        H_A\coloneq&\inf\{i\in\mathbb N:S_i\in A\},\\
        H_A^*\coloneq&\inf\{i\in\mathbb N^*:S_i\in A\},
    \end{align*}
    with the convention that $\inf\emptyset=\infty$. For any finite nonempty subset $A\subset\mathbb Z^3$, we define the equilibrium measure of $A$ by $$e^{\mathbb Z^3}_A(x)\coloneq Q^x[H_A^*=\infty]\mathbbm1_{x\in A},\ \forall x\in\mathbb Z^3,$$ and define the capacity of $A$ by
    ${\rm cap}_{\mathbb Z^3}(A)\coloneq\sum_{x\in A}e^{\mathbb Z^3}_A(x)$ (the subscript distinguishes it from the Brownian capacity introduced below).
    For $T\ge1$ and $A\subset\mathbb L_T^*$, we define the scaled capacity of $A$ by
    \begin{equation}
        {\rm cap}^{(T)}(A):=n_T^{-1}\cdot {\rm cap}_{\mathbb Z^3}(n_T\cdot A).
    \end{equation}

    We now introduce the continuous counterparts of these notions. For a closed set $A\subset\mathbb R^3$, let $H_A:=\inf\{t\ge0:W_t\in A\}$ denote the entrance time of $A$ by the Brownian motion $W$. Let $p_t(x,y)=(2\pi t/3)^{-3/2}\exp(-3|x-y|_2^2/(2t))$ denote the transition density of $W$, where $|\cdot|_2$ denotes the Euclidean norm, and let
    \begin{equation}\label{eq:green}
        g(x,y):=\int_0^\infty p_t(x,y)\,dt=\frac{3}{2\pi|x-y|_2}\quad\mbox{and}\quad g_1(x,y):=\int_0^\infty e^{-t}p_t(x,y)\,dt=\frac{3\,e^{-\sqrt6|x-y|_2}}{2\pi|x-y|_2}
    \end{equation}
    ($x\neq y$) be the Green functions of $W$ and of $W$ killed at rate $1$, respectively (cf.\ \cite[Chapter 2, (2.3)]{sznitman1998brownian}, where the Brownian motion has generator $\frac12\Delta$).
 For a compact set $A\subset\mathbb R^3$, there exist unique finite measures $e_A$ and $e^1_A$ supported on $A$, called the equilibrium measures of $A$ with respect to $g$ and $g_1$, such that
    \begin{equation}\label{eq:last_exit}
        \wt Q^x[H_A<\infty]=\int g(x,y)\,e_A(dy)\quad\mbox{and}\quad\wt P^x[H_A<\tau]=\int g_1(x,y)\,e^1_A(dy)\quad\mbox{for quasi-every }x\in\mathbb R^3;
    \end{equation}
    see, e.g., \cite[Chapter 8]{morters2010brownian} and \cite[Chapter 2, Theorem 3.4]{sznitman1998brownian}. The (Newtonian) capacity and the killed capacity of $A$ are defined by
    \begin{equation}\label{eq:cap_cont}
        {\rm cap}(A):=e_A(A)\qquad\mbox{and}\qquad{\rm cap}_1(A):=e^1_A(A),
    \end{equation}
    respectively. Both are non-decreasing and subadditive in $A$, and ${\rm cap}(rA)=r\,{\rm cap}(A)$ for all $r>0$; for instance, the capacity of a Euclidean ball of radius $r$ equals $\frac{2\pi r}{3}$. Integrating the second identity in \eqref{eq:last_exit} over $x\in\mathbb R^3$ and noting that 
    \begin{align*}
        \int_{\mathbb R^3}g_1(x,y)\,dx=&\int_{\mathbb R^3}dx\int_0^\infty e^{-t}p_t(x,y)dt=\int_0^\infty\left(\int_{\mathbb R^3} p_t(x,y)dx\right)e^{-t}dt\\
        =&\int_0^\infty e^{-t}\,dt=1,
    \end{align*}
    we obtain the interpretation of ${\rm cap}_1$ in terms of the measure $\nu$ of \eqref{eq:intro_nu}:
    \begin{equation}\label{eq:nu_cap}
        \nu\big(\{\eta\in\wt W^{[0,\infty)}:{\rm range}(\eta)\cap A\neq\emptyset\}\big)={\rm cap}_1(A);
    \end{equation}
    in particular $\mathbb P[\Theta^u(A)=\emptyset]=e^{-u\,{\rm cap}_1(A)}$.
    Finally, the two capacities are comparable on sets of bounded diameter: since $g_1\le g$ everywhere and $g_1\ge e^{-3\sqrt2\rho}g$ on $A\times A$ whenever ${\rm diam}(A)\le\rho$ (recall that ${\rm diam}$ refers to the $l^\infty$-norm, so that $|x-y|_2\le\sqrt3\rho$ for $x,y\in A$), the characterization of the capacity as the minimal total mass of a measure on $A$ whose potential is at least $1$ quasi-everywhere on $A$ (applied to both kernels) yields
    \begin{equation}\label{eq:cap_compare}
        {\rm cap}(A)\le{\rm cap}_1(A)\le e^{3\sqrt2\rho}\,{\rm cap}(A)\quad\mbox{for compact }A\subset\mathbb R^3\mbox{ with }{\rm diam}(A)\le\rho.
    \end{equation}
    Moreover, $0\le g-g_1\le\frac{3\sqrt6}{2\pi}$ by \eqref{eq:green}, so the same variational characterization gives, for every compact $A\subset\mathbb R^3$,
    \begin{equation}\label{eq:cap_compare_small}
        {\rm cap}_1(A)\le\frac{{\rm cap}(A)}{1-\frac{3\sqrt6}{2\pi}{\rm cap}(A)}\qquad\mbox{if }{\rm cap}(A)<\frac{2\pi}{3\sqrt6}.
    \end{equation}

    We shall use the following lower bounds on hitting probabilities.
    \begin{lemma}\label{lem:inter_estimate}
        Fix $\epsilon\in(0,1)$. There exists a constant $C=C(\epsilon)>0$ such that the following holds for all large $L$ and all $T>100$. Let $A,A_1,A_2\subset B(0,L)\cap\mathbb L_T^*$ be finite and $\wt A,\wt A_1,\wt A_2\subset B(0,L)$ be compact.
        \begin{enumerate}
            \item[(i)] We have
            \begin{align*}
                P^{0,T}\big[S[0,\sigma]\cap A\neq\emptyset,\ S[0,\sigma]\subset B(0,2L)\big]&\ge{\rm cap}^{(T)}(A)e^{-CL}\qquad\mbox{and}\\
                \wt P^0\big[W[0,\tau]\cap\wt A\neq\emptyset,\ W[0,\tau]\subset B(0,2L)\big]&\ge{\rm cap}(\wt A)e^{-CL}.
            \end{align*}
            \item[(ii)] Under $P^{0,T}$, we introduce an event
        $$\mathcal E:=\{S[0,\sigma]\cap A_i\neq\emptyset\mbox{ for }i=1,2\}\cap\{S[0,\sigma]\cap \partial B(0,\epsilon L)\neq\emptyset,S[0,\sigma]\subset B(0,2L)\};$$
        under $\wt P^0$, introduce an event $\wt{\mathcal E}$ defined by replacing $S[0,\sigma]$ with $W[0,\tau]$ and $A_i$ with $\wt A_i$ in $\mathcal E$.
        Then,
        $$P^{0,T}[\mathcal E]\ge{\rm cap}^{(T)}(A_1){\rm cap}^{(T)}(A_2)e^{-CL}\qquad\mbox{and}\qquad\wt P^0[\wt{\mathcal E}]\ge{\rm cap}(\wt A_1){\rm cap}(\wt A_2)e^{-CL}.$$
        \end{enumerate}
    \end{lemma}
    We omit the proof of this lemma, which rests on the last-exit decomposition for the trajectories killed at rate $1$ (resp. $1-e^{-1/T}$) and upon exiting $B(0,2L)$: by Gaussian estimates their Green function is at least $e^{-CL}$ times the free one on $B(0,L)\times B(0,L)$, and the associated equilibrium measure of $\wt A$ (resp. $A$) has mass at least ${\rm cap}(\wt A)$ (resp. ${\rm cap}_{\mathbb Z^3}(n_TA)$). Part (ii) follows by applying this bound successively, via the strong Markov property, to the hitting of $\partial B(0,\epsilon L)$, $\wt A_1$ and $\wt A_2$.

    In Section \ref{sec:converge_ss} we shall also need an upper bound on the $\nu$-mass of the trajectories of large diameter hitting two given sets. A bound of the product form ${\rm cap}(A_1){\rm cap}(A_2)e^{-cL}$ fails when $A_1$ and $A_2$ are close to each other, and we instead compare this mass with that of the trajectories of small diameter hitting the same two sets. Recall the measure $\nu$ from \eqref{eq:intro_nu}, the diameter ${\rm D}(\eta)$ of a trajectory from \eqref{eq:intro_D} and the capacity ${\rm cap}(\cdot)$ from \eqref{eq:cap_cont}.
    \begin{lemma}[Long--short comparison]\label{lem:longshort}
    There exist universal constants $c,C,C'>0$ such that the following holds. Let $\rho\ge1$, and let $A_1,A_2\subset\mathbb R^3$ be compact sets with ${\rm diam}(A_1)\vee{\rm diam}(A_2)\le\rho$. Then, for all $L\ge C'\rho$,
    \begin{equation}\label{eq:longshort}
    \begin{aligned}
        &\nu\big(\big\{\eta\in\wt W^{[0,\infty)}:\ {\rm range}(\eta)\cap A_i\neq\emptyset\ (i=1,2),\ {\rm D}(\eta)>L\big\}\big)\\
        \le\ &Ce^{-cL}\Big[\nu\big(\big\{\eta\in\wt W^{[0,\infty)}:\ {\rm range}(\eta)\cap A_i\neq\emptyset\ (i=1,2),\ {\rm D}(\eta)\le L\big\}\big)
        +{\rm cap}(A_1)\,{\rm cap}(A_2)\Big].
    \end{aligned}
    \end{equation}
    \end{lemma}
    We now sketch the proof. By symmetry, we only consider the trajectories $\eta$ which hit $A_1$ no later than $A_2$. For such a trajectory, we denote by $\eta_-$ the part of $\eta$ before its first visit to $A_1$, by $\eta_0$ the part between its first visit to $A_1$ and its first visit to $A_2$, and by $\eta_+$ the part after its first visit to $A_2$. Write $K:=A_1\cup A_2$, fix a small universal constant $c_0\in(0,\frac1{12}]$, and distinguish two cases according to the size of $K$.

    \emph{Case 1: ${\rm diam}(K)>c_0L$.} Since ${\rm diam}(A_i)\le\rho\le L/C'$ with $C'$ large, the distance between $A_1$ and $A_2$ is at least $(c_0-2/C')L$, i.e.\ of order $L$. In this case, we do not even need the constraint on the diameter of $\eta$ \chgb{or the first term on RHS of \eqref{eq:longshort}}. On the one hand, by \eqref{eq:nu_cap} and \eqref{eq:cap_compare}, the total mass of the trajectories hitting $A_1$ is ${\rm cap}_1(A_1)\le e^{3\sqrt2\rho}\,{\rm cap}(A_1)$. On the other hand, by the strong Markov property at the first visit to $A_1$, together with \eqref{eq:last_exit} and \eqref{eq:green}, the subsequent part of $\eta$ hits $A_2$, which lies at distance of order $L$, with probability at most $e^{-cL}{\rm cap}_1(A_2)\le e^{-cL+3\sqrt2\rho}\,{\rm cap}(A_2)$. As $\rho\le L/C'$ with $C'$ large, the factors $e^{3\sqrt2\rho}$ can be absorbed into $e^{-cL}$, which yields in this case
    \begin{equation}\label{eq:longshort_far}
       \nu\big(\big\{\eta\in\wt W^{[0,\infty)}:{\rm range}(\eta)\cap A_i\neq\emptyset\ (i=1,2),\ {\rm D}(\eta)>L\big\}\big)
            \lesssim e^{-cL}\,{\rm cap}(A_1)\,{\rm cap}(A_2).
    \end{equation}

    \emph{Case 2: ${\rm diam}(K)\le c_0L$.} Since each of $\eta_-$, $\eta_0$ and $\eta_+$ has an endpoint in $K$, if all of them had diameter at most $L/3$, then the range of $\eta$ would be contained in the $L/3$-neighbourhood of $K$, whose diameter is at most $c_0L+\frac{2L}3<L$. Hence, on the event $\{{\rm D}(\eta)>L\}$, at least one of $\eta_-$, $\eta_0$ and $\eta_+$ has diameter larger than $L/3$. If $\eta_-$ or $\eta_+$ does, \chgb{then recalling that the killed SRW is formed by i.i.d.\ jumps and killing trials, one may condition} on the other two parts, this costs a factor $e^{-cL}$ by the exponential law of the killing time (for $\eta_+$, this follows from the strong Markov property at the first visit to $A_2$, and for $\eta_-$, from a time reversal). Consequently, the mass of these trajectories is at most $Ce^{-cL}$ times the mass of all the trajectories hitting both $A_1$ and $A_2$. Splitting the latter into the contributions of the trajectories with ${\rm D}(\eta)\le L$ and ${\rm D}(\eta)>L$, and absorbing the second one into the left-hand side for large $L$, we obtain a contribution of at most
    $$Ce^{-cL}\,\nu\big(\big\{\eta\in\wt W^{[0,\infty)}:\ {\rm range}(\eta)\cap A_i\neq\emptyset\ (i=1,2),\ {\rm D}(\eta)\le L\big\}\big).$$
    If $\eta_0$ has diameter larger than $L/3$, then $\eta$ reaches distance at least $L/6-c_0L\ge L/12$ from $K$ before hitting $A_2$, so that the argument of Case 1 applies and yields a contribution of at most $Ce^{-cL}{\rm cap}(A_1){\rm cap}(A_2)$.

    Combining the two cases yields \eqref{eq:longshort}. This concludes the sketch.

    \hspace{\fill}

    \textbf{Intersection estimates}: We state a few estimates concerning the intersection probabilities of killed Brownian motions and simple random walks. We refer to \cite{lawler1996cut} for similar estimates in a setup where the trajectories are killed upon hitting the boundary of a large ball.
    \begin{lemma}\label{lemma4.4}
        For every $\epsilon>0$, there is an $r>0$ such that
    \begin{equation}\label{eq:closeC}
        \displaystyle\sup_{z\in\mathbb{R}^3}\widetilde P^{0,z}[0<d(W^1[0,\tau_1],W^2[0,\tau_2])\leq r]<\epsilon.
    \end{equation}
    \end{lemma}
    \begin{lemma}\label{lemma4.5}
        For every $\epsilon>0$, there exist $r>0,$ such that for all large $T>0$,
        \begin{equation}\label{eq:closeD}
            \sup_{z\in \mathbb L_T^*}P^{0,z,T}[0<d(S^1[0,\sigma_1],S^2[0,\sigma_2])\leq r]<\epsilon.
        \end{equation}
    \end{lemma}
    \begin{remark}
        Note that on the events in (\ref{eq:closeC}) and (\ref{eq:closeD}), the two trajectories in question are not allowed to intersect. In words, the above two lemmas state that in dimension $3$, two random walks (or Brownian motions) tend to intersect whenever they come close.
    \end{remark}
    Moreover, we have the following variant of Lemma \ref{lemma4.5}:
    \begin{lemma}\label{lem:near_box_face}
        For every $\epsilon>0$, there exist $r>0,T_0\ge1$ such that
        \begin{equation}
            \sup_{T>T_0}\sup_{z\in\mathbb L_T^*,w\in\mathbb{Z}^3}P^{z,T}[0<d(S[0,\sigma],B(w,1/2))\leq r]<\epsilon,
        \end{equation}
        and
        \begin{equation}\label{eq:close_face}
            \sup_{T>T_0}\sup_{z\in\mathbb L_T^*,\,f\in{\mathbb F}}P^{z,T}[0<d(S[0,\sigma],f)\le r]<\epsilon.
        \end{equation}
    \end{lemma}
    These estimates follow by adapting the hittability estimates of \cite[Sections~2--3]{lawler1996cut}, where the trajectories are killed upon exiting a large ball, to independent killing times. For Lemmas \ref{lemma4.4} and \ref{lemma4.5}, one first shows that with high probability the trace of a killed Brownian motion (resp.\ random walk) is hittable, in the sense that an independent trajectory started within distance $r$ of it hits it before travelling distance $\sqrt r$ with probability close to $1$ (around every point of the trace, at most scales between $r$ and $\sqrt r$, the trace carries capacity of the order of the scale), and then conditions on the second trajectory and applies the strong Markov property to the first one at the first time it comes within distance $r$ of the second. Lemma \ref{lem:near_box_face} is easier, since boxes and faces are hittable in the above sense by standard boundary-hitting estimates, and the second step applies verbatim.

\subsection{\texorpdfstring{{Intermediate}}{Intermediate} models and their modifications}\label{subsec:models}
    Recall from Section \ref{sec:intro} the FBI $\Theta^u$, a Poisson point process on $\wt W^{[0,\infty)}$ with intensity $u\nu$, and its occupied set $\uptheta^u$. We now introduce its discrete counterpart, the rescaled FRI, together with the modifications of both models used in the paper.

    \textbf{Rescaled FRI}: 
    For $u>0, T\geq1$, we define the rescaled FRI on $\mathbb L_T^*$ with intensity $u$ as follows. \begin{definition}\label{def:sFRI}
        Let $\mathcal X^{u,T}$ be a Poisson point process (PPP) on the space $W_T^{[0,\infty)}$ with intensity $u\cdot\mu^{(T)}$, where $$\mu^{(T)}:=\sum_{x\in\mathbb L_T^*} n_T^{-3}\cdot P^{x,T}.$$
        We then define the occupied set $\rfi^{u,T}\subset\mathbb R^3$ by
        $$\rfi^{u,T}\coloneq\bigcup_{\eta\in\mathcal X^{u,T}}{\rm range}(\eta).$$
    \end{definition}

    We first introduce a notion of visibility for trajectories on $\mathbb L_T^*$. For any $A\subset\mathbb L_T^*$, $x\in\mathbb L_T^*$ and $\delta_0>0$, we say that $A$ is $(\delta_0,T)$-visible at $x$ if 
    $${\rm cap}^{(T)}(A\cap B(x,1))\geq\delta_0.$$ 
    To facilitate estimates on connection events concerning (rescaled) FRI, we put restrictions on the visibility of trajectories in $\mathbb L_T^*$, as demonstrated below. For $x\in\mathbb R^3$ and $L\in(0,\infty)$, we define the collection of closed boxes of side length $L/5$ surrounding $x$ within distance $L$ by
    $$\mathcal{K}_x:=\{x+B(y,\frac{L}{10}):y\in\{-L,-\frac{4}{5}L,-\frac{3}{5}L,...,\frac{4}{5}L,L\}^3\backslash\{0\}\}.$$
    For $T\ge1$ and $\eta\in W_T^{[0,\infty)}$, let $m=|\mathcal K_{\eta(0)}|-1$ and rewrite $\mathcal{K}_{\eta(0)}$ as $\mathcal K_{\eta(0)}=\{K_j\}_{j=0}^m$. Define the first entrance time of $K_j$($j=0,...,m$) by
    \begin{equation}\label{eq:sigma_j}
        \sigma_j^{\rm K}=\sigma_j^{\rm K}(\eta):=\inf\{0\leq k\leq|\eta|:\eta(k)\in K_j\}.
    \end{equation}
    \begin{definition}\label{def:visible}
        For any $L>0$, $\delta>0$, we say that $\eta$ is $(\delta,T,L)$-visible if the following restrictions are satisfied.
        \begin{itemize}
            \item $|\eta|\geq\lfloor\delta\cdot T\rfloor$;
            \item $\eta\left[\sigma_j^{\rm K},|\eta|-\lfloor\delta T\rfloor\right]$ is $(\delta^2,T)$-visible at $\eta(\sigma_j^{\rm K})$ if $\sigma_j^K\leq|\eta|-\lfloor\delta T\rfloor;$
            \item $\eta\left[|\eta|-\lfloor\delta T\rfloor,|\eta|\right]$ is $(\delta^2,T)$-visible at $\eta\left(|\eta|-\lfloor\delta T\rfloor\right)$ if $\delta>0$.
        \end{itemize}
     In addition, we say that $\eta$ is $(\delta,T,\infty)$-visible if the first and third restrictions hold. At $\delta=0$, every trajectory is declared visible.
    \end{definition}
    \begin{remark}
        The exponent $2$ is inessential: any $a>\frac12$ yields a vanishing loss of trajectories as $T\to\infty$ followed by $\delta\downarrow0$; see \cite[Theorem 1.2]{chang2017two}.
    \end{remark}
        In words, we require that the trajectory $\eta$ carries a certain amount of capacity both on its tail and on the sections where it first enters some new box in the collection $\mathcal K_{\eta(0)}$.
    
    Furthermore, we introduce a set of ``good'' trajectories, with good visibility and bounded ranges, based on which we will construct the diluted rescaled FRI.
    For $L>0$, $\delta\in[0,\infty)$, let 
    \begin{equation}\label{eq:intro_G}\begin{aligned}
        G_{\delta,L}(T)\coloneq\{&\eta\in W_T^{[0,\infty)}:\eta\mbox{ is }(\delta,T,L)\mbox{-visible, }{\rm D}\big(\eta[0,|\eta|-\lfloor\delta T\rfloor]\big)\le L,\\
        &{\rm D}\big(\eta[|\eta|-\lfloor\delta T\rfloor,|\eta|]\big)\le 1\}.
    \end{aligned}\end{equation}

    \textbf{Modified versions of the rescaled FRI and the FBI:} 
    We will first define a dilution of the point process $\mathcal X^{u,T}$, and then introduce two modifications to the occupied set $\rfi^{u,T}$. Recall the definition of $G_{\delta,L}(T)$ from \eqref{eq:intro_G}. The diluted version of the rescaled FRI point process is defined by
    \begin{equation}\label{eq:intro_dilute}
        \mathcal X_{(\delta,L)}^{u,T}:=\displaystyle\sum_{\eta\in \mathcal X^{u,T}}\delta_{\eta}\mathbbm1_{\eta\in G_{\delta, L}(T)}.
    \end{equation}
    When $\delta=0$, the truncated model preserves a trajectory $\eta$ if and only if ${\rm D}(\eta)\le L$. In this case, we abbreviate $\mathcal X^{u,T}_L=\mathcal X_{(0,L)}^{u,T}$.
    
    Let $p\in[0,1]$, $r\in[0,\infty)$ and $\zeta_x,x\in\mathbb{Z}^3$ be i.i.d. with distribution ${\rm U}(0,1)$, independent of $\mathcal X^{u,T}$. We list two types of modifications:
    \begin{itemize}
        \item Spontaneous addition: Define $\overline{\zeta}_p:=\cup_{\zeta_x<p}B(x,1/2)$. We attach $\overline\zeta_p$ to the original occupied set; we refer to the boxes $B(x,\frac12)$ with $\zeta_x<p$ as the Bernoulli boxes. This modification will only be used in Section \ref{sec:fattening}.

        \item Fattening: When $r>0$, we attach the $r$-neighborhood of all the trajectories to the original occupied set.
    \end{itemize}
    More precisely, We define
    \begin{equation}\label{eq:intro_rfimod}
        \rfi_{(\delta,L),p,r}^{u,T}:=\displaystyle\bigcup_{\eta\in\mathcal X_{(\delta,L)}^{u,T}}B(\eta,r)\cup\overline{\zeta}_p.
    \end{equation}
    To ease the notation, we replace the letters in the above notation with ``$\_$'' when the corresponding truncation or modification is trivial, i.e., when $(\delta,L)=(0,\infty)$, $p=0$ or $r=0$, and we further omit the ``$\_$'' when the parameters following it are all replaced by ``$\_$''.  Moreover, when $\delta=0$ but $L<\infty$, we write $L$ as a shorthand for $(0,L)$ (e.g. $\rfi_{L,\_,r}^{u,T}=\rfi_{(0,L),0,r}^{u,T}$, $\rfi_{(\delta,L)}^{u,T}=\rfi_{(\delta,L),0,0}^{u,T}$, $\rfi_{L}^{u,T}=\rfi_{(0,L),0,0}^{u,T}$).
    
    Since $\nu$ is invariant under every isometry of $\mathbb R^3$ and the modifications above only involve the $l^\infty$-diameter and the capacity, the laws of $\uptheta^u$ and of its truncated, diluted and fattened versions are invariant under translations and under the symmetries of the cube (reflections in coordinate hyperplanes and permutations of coordinates).

    We also introduce the continuous counterpart of Definition \ref{def:visible}. For $\delta\in[0,\delta_\star]$ (where $\delta_\star$ is the universal constant given by Lemma \ref{connection} below) and $L\in(0,\infty]$, we say that $\eta\in\wt W^{[0,\infty)}$ is $(\delta,L)$-visible if
    $$|\eta|\ge\delta,\quad {\rm D}\big(\eta[0,|\eta|-\delta]\big)\le L,\quad {\rm D}\big(\eta[|\eta|-\delta,|\eta|]\big)\le1,\quad {\rm cap}\big(\eta[|\eta|-\delta,|\eta|]\big)\ge\delta^2,$$
    and we define the diluted FBI point process and its occupied set by
    \begin{equation}\label{eq:intro_dilute_c}
        \Theta^u_{(\delta,L)}:=\sum_{\eta\in\Theta^u}\delta_\eta\mathbbm 1_{\{\eta\mbox{ is }(\delta,L)\mbox{-visible}\}},\qquad \uptheta^u_{(\delta,L)}:=\mathcal O\big(\Theta^u_{(\delta,L)}\big).
    \end{equation}
    As in the discrete case, we write $\Theta^u_L=\Theta^u_{(0,L)}$. 
    \begin{remark}
        Note that, unlike Definition \ref{def:visible}, the continuous $(\delta,L)$-visibility only imposes a capacity lower bound on the tail of the trajectory, and no condition at its first entrances into the boxes of $\mathcal K_{\eta(0)}$.
    \end{remark}

    Parallel to rescaled FRI, we introduce dilution and fattening to the FBI. More specifically, for all $L,r>0$, recall that $\Theta_L^u$ represents the point measure of all the trajectories $\eta$ in $\Theta^u$ with ${\rm D}(\eta)\le L$, and define $\uptheta_{L,r}^u:=\bigcup_{\widetilde\eta\in\Theta_L^u}B(\widetilde{\eta},r)$ for all $u>0$. We adopt the same abbreviation rule as in the rescaled FRI case (e.g. $\uptheta^u_L\coloneq\uptheta^u_{L,0}$, $\uptheta^{\_,r}\coloneq\uptheta^{\infty,r}$).

    We will need the following estimate which can be viewed as a generalization of Lemma \ref{lem:inter_estimate}.
    \begin{lemma}\label{connection}
        There exists a universal constant $\delta_\star\in(0,1/4)$ such that the following holds. Let $L\ge100$, $T\ge1$, $\delta\in(0,\delta_\star]$, $y_i\in B(0,L/4)\cap\mathbb L_T^*$, $A_i\subset B(y_i,1)\cap\mathbb L_T^*$ satisfy ${\rm cap}^{(T)}(A_i)\geq\delta^2$, $i=1,2$. Then, there are $T_0=T_0(\delta,L)>0$ and $\kappa=\kappa(\delta,L)>0$ such that for $T>T_0$,
        \begin{equation}\label{eq:good_connection}
            P^{0,T}[S[0,\sigma]\in G_{\delta,L}(T),\ S[0,\sigma]\cap A_i\neq\emptyset,i=1,2]\geq \kappa(\delta,L).
        \end{equation}
    \end{lemma}
    \begin{proof}
        We will construct the required trajectory using the strong Markov property. Write $m:=\lfloor\delta T\rfloor$ and let $\sigma'=\sigma-m$. Then, conditioning on $\sigma\ge m$, $S[0,\sigma']$ is still a geometrically killed random walk by the memoryless property. Further conditioning on $S[0,\sigma']$, $S[\sigma',\sigma]$ is a simple random walk path of fixed length $m$ started at $S_{\sigma'}$. We will require that $S[0,\sigma']$ hits all the $|\mathcal K_0|$ boxes. After first hitting a box, we begin a block of duration $m$ where we require that the walker stays $r_0$ close to the hitting point, where $r_0$ is a small constant to be specified later, and creates $\delta^2$ capacity, meeting the visibility requirement of $G_{\delta,L}(T)$ regarding that specific box. If a new box is first hit during this block, we immediately begin a new block with the same requirements, which accounts for the visibility around the hitting point of the new box. We repeatedly construct blocks of this kind until each box that has been hit has its own block. Note that there are exactly $|\mathcal K_0|$ blocks, each of which is required to stay within distance $r_0$ of its starting point. Therefore, even if the block for some box does not begin immediately after the walk hits that box, it is separated from the hitting time only by consecutive blocks, so that it lies within distance $(|\mathcal K_0|+1)r_0<1$ of the hitting point, meaning that its capacity lower bound implies the visibility of the walk trajectory around that hitting point. After hitting all $|\mathcal K_0|$ boxes and constructing the blocks, we require that the remainder of $S[0,\sigma']$ hits $A_i, i=1,2$, without leaving $B(0,L)$, and that the last $m$ steps $S[\sigma',\sigma]$ have diameter at most $1$ and capacity at least $\delta^2$. 
        
        We first collect some estimates. Put $Y={\rm cap}(W[0,1])$ under $\wt Q^0$. Then
        $$
            \mathbb E\!\left[\int_0^1\!\int_0^1 g(W_s,W_t)\,ds\,dt\right]
            \le C\int_0^1\!\int_0^1 |t-s|^{-1/2}\,ds\,dt<\infty,
            \qquad Y>0\quad\hbox{a.s.}
        $$
        Brownian scaling and \cite[Theorem 1.2]{chang2017two} give, for each fixed $\delta>0$,
        $$
            {\rm cap}(W[0,\delta])\stackrel{\rm d}{=}\sqrt\delta\,Y,
            \qquad {\rm cap}^{(T)}(S[0,\lfloor\delta T\rfloor])
            \xrightarrow[T\to\infty]{\rm d}\sqrt\delta\,Y.
        $$
        Since $|\mathcal K_0|=11^3-1$, fix a universal $r_0>0$ so small that $(2|\mathcal K_0|+4)r_0<1/10$, and choose a universal $C_0$ large enough for the maximal-displacement bounds at radius $r_0$. Set
        $$
            \pi(0):=0,\qquad
            \pi(\delta):=\mathbb P[Y\le4\delta^{3/2}]+(C_0+2)\delta,
            \quad\delta>0.
        $$
        For each fixed $\delta>0$ and all sufficiently large $T$,
        \begin{equation}\label{eq:scalar_tail_retention}
        \begin{aligned}
            Q^{0,T}\big[ {\rm D}(S[0,\lfloor\delta T\rfloor])\le r_0,
                \ {\rm cap}^{(T)}(S[0,\lfloor\delta T\rfloor])\ge\delta^2\big]
                &\ge1-\pi(\delta)+\delta,\\
            \wt Q^0\big[ {\rm D}(W[0,\delta])\le r_0,
                \ {\rm cap}(W[0,\delta])\ge\delta^2\big]
                &\ge1-\pi(\delta)+\delta.
        \end{aligned}
        \end{equation}
        The same bounds hold for blocks of half the duration, i.e.\ with $\lfloor\delta T\rfloor$ and $W[0,\delta]$ replaced by $\lfloor\delta T/2\rfloor$ and $W[0,\delta/2]$, with the same capacity threshold $\delta^2$. Since $\pi(\delta)\to0$ as $\delta\downarrow0$, choose $\delta_\star\in(0,1/4)$ so that $\pi(\delta)<1/2$ for $0<\delta\le\delta_\star$.
        
        Now we describe the construction strategy in more detail. For $t\ge0$, let $N_t$ be the number of boxes from $\mathcal K_0$ that the walk $S$ has entered by time $t$. Define a sequence of stopping times as follows. Let $\chi_0:=-m$; for $0\le i<|\mathcal K_0|$, define 
        $$\chi_{i+1}:=\inf\{t\ge\chi_i+m: N_t>i\}.$$
        In words, $\chi_{i+1}$ is the end of the $i$-th block if a new box has been entered during this block, and the next first entrance time into a box of $\mathcal K_0$ otherwise. Define $\tau_{\rm out}^i:=\inf\{t\ge 0:S_t\notin B\left(0,L-2(|\mathcal K_0|+1-i)r_0\right)\}$ for $1\le i\le|\mathcal K_0|$, and $\tau_{\rm out}:=\inf\{t\ge0:S_t\notin B(0,L)\}$.
        Let $E_i^\chi$ and $F_i^\chi$ be the following events:
        $$\begin{aligned}
            E_i^\chi:=&\{\chi_i<\sigma'\wedge\tau_{\rm out}^i\},\\
            F_i^\chi:=&\{\chi_i+m<\sigma'\}\cap\{{\rm D}(S[\chi_i,\chi_i+m])\le r_0,\ {\rm cap}^{(T)}(S[\chi_i,\chi_i+m])\ge\delta^2\}.
        \end{aligned}$$
        Moreover, let 
        $$\begin{aligned}
            E_*:=&\{S[\chi_{|\mathcal K_0|},\sigma']\cap A_i\neq\emptyset,\ i=1,2\}\cap\{\tau_{\rm out}>\sigma'\},\\
            F_*:=&\{{\rm D}(S[\sigma',\sigma])\le 1,\ {\rm cap}^{(T)}(S[\sigma',\sigma])\ge\delta^2\}.
        \end{aligned}$$
        We bound from below the probability of $\mathcal E:=\{\sigma\ge m\}\cap\bigcap_{i=1}^{|\mathcal K_0|}(E_i^\chi\cap F_i^\chi)\cap E_*\cap F_*$, using the strong Markov property at the times $\chi_i$, $\chi_i+m$ and $\sigma'$, and assuming $T$ large. First, $P^{0,T}[\sigma\ge m]\ge e^{-\delta}$. On $E_i^\chi$, the memoryless property and \eqref{eq:scalar_tail_retention} give a conditional probability at least $e^{-\delta}(1-\pi(\delta)+\delta)\ge\frac14$ for $F_i^\chi$. On $E_i^\chi\cap F_i^\chi$ (for $i=0$, on the sure event), the walk at time $\chi_i+m$ has stayed in $B(0,L-2(|\mathcal K_0|-i)r_0-r_0)$; then either $\chi_{i+1}=\chi_i+m$ and $E_{i+1}^\chi$ holds, or the walk has to enter one of the remaining boxes of $\mathcal K_0$, each of which contains a box $B(p,1)$ with $p\in B(0,\frac{9L}{10}+1)$, and a variant of Lemma \ref{lem:inter_estimate}(i) (with the starting point at distance at least $r_0$ from the boundary of the confining box) gives a conditional probability at least $c_1(L)>0$ for $E_{i+1}^\chi$. On $E_{|\mathcal K_0|}^\chi\cap F_{|\mathcal K_0|}^\chi$, the walk is in $B(0,L-r_0)$ at time $\chi_{|\mathcal K_0|}+m$, and a variant of Lemma \ref{lem:inter_estimate}(ii) shows that the remainder of $S[0,\sigma']$ hits $A_1$ and $A_2$ without leaving $B(0,L)$ with conditional probability at least $c_2(\delta,L)>0$. Finally, conditionally on $\{\sigma\ge m\}$ and $S[0,\sigma']$, $F_*$ has probability at least $1-\pi(\delta)+\delta\ge\frac12$ by \eqref{eq:scalar_tail_retention}, since $r_0\le1$. Multiplying these bounds, we obtain
        $$P^{0,T}[\mathcal E]\ge\tfrac12e^{-\delta}\big(\tfrac14c_1(L)\big)^{|\mathcal K_0|}c_2(\delta,L)=:\kappa(\delta,L)>0.$$
        We conclude the proof by noting that $\mathcal E$ implies the event on the left-hand side of \eqref{eq:good_connection}: order the boxes of $\mathcal K_0$ according to their first entrance times (ties being broken arbitrarily); then the $j$-th box is first entered at some time $t\le\chi_j$, and if $t<\chi_j$, the time interval $[t,\chi_j]$ is covered by consecutive blocks, so that the $j$-th block, which ends before $\sigma'$, lies within distance $(|\mathcal K_0|+1)r_0<1$ of the entrance point; the tail $S[\sigma',\sigma]$ satisfies the requirements of $G_{\delta,L}(T)$ by $F_*$, and the prefix $S[0,\sigma']$ stays in $B(0,L)$ and hits $A_1$ and $A_2$ by $E_*$.
       
    \end{proof}

    \hspace{\fill}

For two distributions of random subsets of $\mathbb{R}^3$, $\rho_1,\rho_2$, we say $\rho_1$ stochastically dominates $\rho_2$, or $\rho_1\succeq\rho_2$, if there is a coupling $\mathbb Q$ between two random subsets $A_1\sim\rho_1$,$A_2\sim\rho_2$ such that $\mathbb{Q}[A_1\supset A_2]=1$. For any two random subsets  $B_i\sim\rho_i,i=1,2$, we also write $B_1\succeq B_2$ if $\rho_1\succeq\rho_2$. We introduce a stochastic domination between modified versions of the rescaled FRI which will be useful later.
    \begin{lemma}\label{stochastic_domination}
        Let $\pi:[0,\delta_\star]\to[0,1/2)$ be the function defined in the proof of Lemma \ref{connection}, with $\pi(0)=0$ and $\pi(\delta)\to0$ as $\delta\downarrow0$. For all $u,L>0$, $\delta\in[0,\delta_\star]$ and all sufficiently large $T$ (depending on $\delta$),
        \begin{equation}\label{eq:SD_d}
            \rfi_{(\delta,L)}^{u,T}\succeq\rfi_{L/20}^{u(1-\pi(\delta)),T}.
        \end{equation}
        For the continuous model, for all $u,L>0$ and $\delta\in[0,\delta_\star]$,
        \begin{equation}\label{eq:SD_c}
            \uptheta_{(\delta,L)}^u\succeq\uptheta_{L/10}^{u(1-\pi(\delta))}.
        \end{equation}
        The same dominations hold for the fattened models, i.e.\ with $\rfi_{(\delta,L),\_,r}^{u,T}$ and $\rfi_{L/20,\_,r}^{u(1-\pi(\delta)),T}$ (resp.\ $\uptheta^u_{(\delta,L),r}$ and $\uptheta^{u(1-\pi(\delta))}_{L/10,r}$) in place of the above, for every $r\ge0$.
    \end{lemma}
    \begin{proof}
        The case $\delta=0$ follows directly from the definitions. We prove \eqref{eq:SD_d} for $0<\delta\le\delta_\star$; the proof of \eqref{eq:SD_c} is parallel, using the memoryless property of the exponential law and the second estimate in \eqref{eq:scalar_tail_retention} instead. For a trajectory $\eta$ with $|\eta|\ge\lfloor\delta T\rfloor$, write $t_\eta:=|\eta|-\lfloor\delta T\rfloor$. Let $\mathcal X_1$ be distributed as $\mathcal X^{u,T}$, and define $\mathcal X_2\coloneq\sum_{\eta\in\mathcal X_1}\delta_{\eta}\mathbbm1_{\{|\eta|\ge\lfloor\delta T\rfloor\}}$,  $\bar{\mathcal X}_2\coloneq\sum_{\eta\in\mathcal X_2}\delta_{\eta[0,t_\eta}]$. Then, by the memoryless property of geometric distributions, $\bar{\mathcal X}_2=_{\rm d}\mathcal X^{u(1-\pi_1(\delta,T)),T}$,
        where $\pi_1(\delta, T)\coloneq P^{0,T}\left[\sigma<\lfloor\delta T\rfloor\right]\le1-e^{-\delta}\le\delta$. Now, we define $$\mathcal X_3\coloneq\sum_{\eta\in\mathcal X_2}\delta_{\eta[0,t_\eta]}\mathbbm1_{\eta\in G_\delta'(T)},$$
        where $$G_\delta'(T)=\{\eta\in W_T^{[0,\infty)}:|\eta|\ge\lfloor\delta T\rfloor,{\rm D}\big(\eta[t_\eta,|\eta|]\big)\le 1\mbox{ and }\eta[t_\eta,|\eta|]\mbox{ is }(\delta^2,T)\mbox{-visible at }\eta(t_\eta)\}.$$
        By the Markov property of simple random walks, $\mathcal X_3$ has the same distribution as $\mathcal X^{u(1-\pi_1(\delta,T))\pi_2(\delta,T),T}$,
        where $$\pi_2(\delta,T)\coloneq Q^{0,T}[{\rm D}(S[0,\lfloor\delta T\rfloor])\le 1\mbox{ and }S[0,\lfloor\delta T\rfloor]\mbox{ is }(\delta^2,T)\mbox{-visible at }0].$$ By \eqref{eq:scalar_tail_retention}, for all sufficiently large $T$ (depending on the fixed $\delta$),
        $$\pi_2(\delta,T)\ge1-\pi(\delta)+\delta.$$
        Now, let $$\mathcal X_4\coloneq\sum_{\eta\in\mathcal X_1}\delta_\eta\mathbbm1_{\eta\in G_{\delta,L}(T)}$$ and $$\mathcal X_5\coloneq\sum_{\eta\in\mathcal X_3}\delta_\eta\mathbbm1_{{\rm D}(\eta)\le L/20}.$$ Clearly, we have $\mathcal X_4=_{\rm d}\mathcal{X}^{u,T}_{(\delta,L)}$ and $\mathcal X_5=_{\rm d}\mathcal X^{u(1-\pi_1(\delta,T))\pi_2(\delta,T),T}_{L/20}$. We claim that for every $\eta\in\mathcal X_5$, there exists $\eta'\in\mathcal X_4$, such that $\eta=\eta'[0,t_{\eta'}]$. Indeed, by construction, we can always find a $\eta'$ in $\mathcal X_1$ satisfying $\eta'[0,t_{\eta'}]=\eta$ and $\eta'\in G_{\delta}'(T)$. Moreover, ${\rm D}(\eta'[0,t_{\eta'}])\le L/20$, whereas every point of the closed boxes in $\mathcal K_{\eta'(0)}$ is at distance at least $L/10$ from $\eta'(0)$. Thus the prefix meets none of these boxes, and the second visibility condition is vacuous, so $\eta'\in\mathcal X_4$. Hence, we have \begin{equation}\label{eq:SD'}
            \rfi^{u,T}_{(\delta,L)}\succeq\rfi_{L/20}^{u(1-\pi_1(\delta,T))\pi_2(\delta,T),T}.
        \end{equation}
        Since $\pi(\delta)\ge\delta$, the intensities satisfy:
        $$u(1-\pi_1(\delta,T))\pi_2(\delta,T)\ge u(1-\delta)(1-\pi(\delta)+\delta)\ge u(1-\pi(\delta)).$$
        The domination (\ref{eq:SD_d}) then follows from (\ref{eq:SD'}). Finally, since in the coupling above every trajectory of $\mathcal X_5$ is an initial segment of a trajectory of $\mathcal X_4$, fattening both sides by $r$ preserves the inclusion, which gives the statement for the fattened models.
    \end{proof}

\subsection{Coupling the FBI with the rescaled FRI}\label{subsec:coupling}
In this subsection, we construct and investigate a local coupling between the FBI and the rescaled FRI, which is crucial for the comparison between their thresholds.

We first embed a simple random walk on $\mathbb L_T^*$ into a Brownian motion by means of Skorokhod's embedding, applied coordinatewise (cf.\ \cite[Sections 3.3--3.4]{lawler2010random}). Let $\mathbf J=(J_k)_{k\ge1}$ be a sequence of i.i.d.\ random variables uniformly distributed on $\{1,2,3\}$, with law denoted by $\mathbf P$; it will always be taken independent of all other sources of randomness, and encodes which coordinate of the walk moves at each step. For $\eta=(\eta^1,\eta^2,\eta^3)\in\wt W^\infty$, $\mathbf j=(j_k)_{k\ge1}\in\{1,2,3\}^{\mathbb N^*}$ and $T\ge1$, we define a nearest-neighbour path $f^{(T)}(\eta,\mathbf j)=(\eta^*_k)_{k\ge0}$ on $\mathbb L_T^*$ as follows. Let $x_0$ be the vertex of $\mathbb L_T^*$ closest to $\eta(0)$ (chosen by a fixed rule in case of ties), so that $|x_0-\eta(0)|\le n_T^{-1}/2$. For $i\in\{1,2,3\}$, let $\sigma^i_0:=0$ and
$$\sigma^i_{m+1}:=\inf\{s>\sigma^i_m:\ |\eta^i(s)-\eta^i(\sigma^i_m)|=n_T^{-1}\},\qquad m\ge0,$$
be the successive times at which the $i$-th coordinate of $\eta$ moves by $n_T^{-1}$ (they are a.s.\ finite when $\eta$ is a Brownian path, which is the only case we need); let $N_i(k):=|\{1\le k'\le k:j_{k'}=i\}|$; and set
\begin{equation}\label{eq:def_embedding}
    \eta^*_k:=x_0+\sum_{i=1}^3\big(\eta^i(\sigma^i_{N_i(k)})-\eta^i(0)\big)e_i,\qquad k\ge0,
\end{equation}
where $e_1,e_2,e_3$ is the canonical basis of $\mathbb R^3$. In words, at the $k$-th step the coordinate $j_k$ of $\eta^*$ moves to the next level of $n_T^{-1}\mathbb Z$ reached by $\eta^{j_k}$. For $t\ge0$, we write $f^{(T)}(\eta,\mathbf j,t):=\eta^*[0,\lfloor Tt\rfloor]$. If $W$ has law $\wt Q^x$ and $\mathbf J$ is independent of $W$, then $f^{(T)}(W,\mathbf J)$ is a simple random walk on $\mathbb L_T^*$ started at $x_0$. Indeed, by the strong Markov property and the independence of the coordinates of $W$, the increments $W^i(\sigma^i_{m+1})-W^i(\sigma^i_m)$, $i\in\{1,2,3\}$, $m\ge0$, are i.i.d.\ uniform on $\{-n_T^{-1},n_T^{-1}\}$ and independent of $\mathbf J$, so that the steps $\eta^*_k-\eta^*_{k-1}=\pm n_T^{-1}e_{J_k}$, $k\ge1$, are i.i.d.\ uniform on the six neighbours of the origin in $\mathbb L_T^*$.

For $r,T,t_0>0$, we say that $(\eta,\mathbf j)$ is $(r,T,t_0)$-good if
$$|\eta(t)-f^{(T)}(\eta,\mathbf j)(\lfloor Tt\rfloor)|\le r\quad\mbox{for all }0\le t\le t_0.$$
With a slight abuse of notation, we write $\wt Q^x$ and $\wt P^x$ for $\wt Q^x\otimes\mathbf P$ and $\wt P^x\otimes\mathbf P$ respectively. The invariance principle then takes the following form: for every $r>0$,
\begin{equation}\label{3.4}
    \lim_{T\to\infty}\inf_{z\in\mathbb R^3}\wt P^z\big[(W,\mathbf J)\mbox{ is }(r,T,\tau)\mbox{-good}\big]=1.
\end{equation}
Let us briefly justify \eqref{3.4}. The law of $(W-W(0),f^{(T)}(W,\mathbf J)-x_0)$ under $\wt Q^z$ does not depend on $z$, and $|W(0)-x_0|\le n_T^{-1}/2$; hence, for $n_T\ge2/r$, the probability in \eqref{3.4} is at least $\wt P^0[(W,\mathbf J)\mbox{ is }(r/2,T,\tau)\mbox{-good}]$. Since $\tau$ is independent of $(W,\mathbf J)$ and $\wt P^0[\tau>t_0]=e^{-t_0}$, it suffices to show that $\wt Q^0[(W,\mathbf J)\mbox{ is }(r/2,T,t_0)\mbox{-good}]\to1$ as $T\to\infty$ for every fixed $t_0>0$. By \eqref{eq:def_embedding}, for $t\le t_0$,
$$|W(t)-\eta^*(\lfloor Tt\rfloor)|\le\max_{1\le i\le3}\big|W^i(t)-W^i\big(\sigma^i_{N_i(\lfloor Tt\rfloor)}\big)\big|,$$
so by the uniform continuity of $W$ on compact intervals it is enough to show that $\sup_{k\le Tt_0}|\sigma^i_{N_i(k)}-k/T|$ tends to $0$ in probability. Under $\wt Q^0$, the increments $\sigma^i_{m+1}-\sigma^i_m$, $m\ge0$, are i.i.d.\ and distributed as $3n_T^{-2}$ times the exit time of $(-1,1)$ by a standard one-dimensional Brownian motion, hence have mean $3n_T^{-2}$ and variance $Cn_T^{-4}$; moreover, $(N_i(k)-k/3)_{k\ge0}$ is a martingale with bounded increments. Writing
$$\sigma^i_{N_i(k)}-\frac kT=\Big(\sigma^i_{N_i(k)}-3n_T^{-2}N_i(k)\Big)+3n_T^{-2}\Big(N_i(k)-\frac k3\Big)+\frac kT\Big(\frac T{n_T^2}-1\Big)$$
and applying Doob's maximal inequality to the first two terms over $k\le Tt_0$, we see that each of the three terms is of order $T^{-1/2}$ uniformly in $k\le Tt_0$, which gives the claim.

    Recall Definitions \ref{def:BFI} and \ref{def:sFRI}. The coupling will be realized through a point process of \emph{pairs} of trajectories whose two marginals are distributed as $\Theta^u$ and $\mathcal X^{u,T}$ respectively. For a point measure $\mathcal Z$ on $\wt W^{[0,\infty)}\times W_T^{[0,\infty)}$ and $A\subset\mathbb R^3$, in analogy with \eqref{eq:def_X[A]} and \eqref{eq:intro_X(A)}, we write $\mathcal Z[A]$ (resp.\ $\mathcal Z(A)$) for the restriction of $\mathcal Z$ to the pairs $(\wt\eta,\eta)$ with $\wt\eta(0)\in A$ (resp.\ with $({\rm range}(\wt\eta)\cup{\rm range}(\eta))\cap A\neq\emptyset$), say that such a pair starts in $A$ (resp.\ traverses $A$), and call $\eta$ the \emph{partner} of $\wt\eta$. Using (\ref{3.4}), we prove that for large $T$, $\Theta^u$ and $\mathcal X^{u,T}$ can be coupled to be close inside any fixed box.

    \begin{proposition}\label{prop:coupling}
        For all $u>0$ and $T\ge1$, there exists a PPP $\mathcal Z^{u,T}$ on $\wt W^{[0,\infty)}\times W_T^{[0,\infty)}$ whose first and second marginals are distributed as $\Theta^u$ and $\mathcal X^{u,T}$ respectively, with the following property. For all $x\in\mathbb R^3$, $R,r>0$ and $\epsilon\in(0,1)$, there is $T_0=T_0(u,R,r,\epsilon)<\infty$ such that for all $T>T_0$,
        \begin{equation}\label{eq:coupling_close}
            \mathbb P\big[d_H(\eta,\wt\eta)\le r\ \mbox{ for every }(\wt\eta,\eta)\in\mathcal Z^{u,T}(B(x,R))\big]\ge1-\epsilon.
        \end{equation}
        In words, with probability at least $1-\epsilon$, every trajectory of either model traversing $B(x,R)$ is within Hausdorff distance $r$ of its partner.
    \end{proposition}
    \begin{proof}
        Let $\mathcal Y_1$ be a PPP on $\wt W^\infty\times\{1,2,3\}^{\mathbb N^*}$ with intensity $u\int_{\mathbb R^3}\wt Q^z\,dz$ (recall that $\wt Q^z$ now stands for $\wt Q^z\otimes\mathbf P$), and enumerate its atoms measurably as $(\wt\eta^0_i,\mathbf J_i)_{i\ge1}$. Let $(\wt\tau_i)_{i\ge1}$ be i.i.d.\ ${\rm Exp}(1)$ random variables independent of $\mathcal Y_1$, and set
        $$\wt\eta_i:=\wt\eta^0_i[0,\wt\tau_i],\qquad \eta_i:=f^{(T)}(\wt\eta^0_i,\mathbf J_i,\wt\tau_i),\qquad \mathcal Z^{u,T}:=\sum_{i\ge1}\delta_{(\wt\eta_i,\eta_i)}.$$
        By the marking and mapping theorems for PPPs (see, e.g., \cite[Chapter 5]{last2018lectures}), $\mathcal Z^{u,T}$ is a PPP on $\wt W^{[0,\infty)}\times W_T^{[0,\infty)}$, its first marginal $\sum_i\delta_{\wt\eta_i}$ is a PPP with intensity $u\int_{\mathbb R^3}\wt P^z\,dz=u\nu$, i.e.\ it has the law of $\Theta^u$, and its second marginal $\sum_i\delta_{\eta_i}$ is a PPP with intensity $u\int_{\mathbb R^3}\mathcal L_T(z)\,dz$, where $\mathcal L_T(z)$ denotes the law of $f^{(T)}(W,\mathbf J,\tau)$ under $\wt P^z$. Since $\lfloor T\tau\rfloor\sim{\rm Geo}(1-e^{-1/T})$ is independent of the simple random walk $f^{(T)}(W,\mathbf J)$, we have $\mathcal L_T(z)=P^{x_0(z),T}$, where $x_0(z)$ is the vertex of $\mathbb L^*_T$ closest to $z$; as $\{z:x_0(z)=y\}$ has Lebesgue measure $n_T^{-3}$ for every $y\in\mathbb L^*_T$, we get $\int_{\mathbb R^3}\mathcal L_T(z)\,dz=\mu^{(T)}$, so that the second marginal has the law of $\mathcal X^{u,T}$.

        We now prove \eqref{eq:coupling_close} by first noting that trajectories starting far from $B(x,R)$ rarely reach it: for $T>100$, $z\in\mathbb R^3$ and $y\in\mathbb L_T^*$,
        \begin{equation}\label{eq:far_hit}
        \begin{aligned}
            \wt P^z\big[{\rm range}(W[0,\tau])\cap B(x,R)\neq\emptyset\big]&\le Ce^{-(|z-x|-R)/4},\\
            P^{y,T}\big[{\rm range}(S[0,\sigma])\cap B(x,R)\neq\emptyset\big]&\le Ce^{-(|y-x|-R)/4},
        \end{aligned}
        \end{equation}
        since both events require the trajectory to have diameter at least $|z-x|-R$ (resp.\ $|y-x|-R$), and the diameter of $W[0,\tau]$ (resp.\ of $S[0,\sigma]$) has an exponential tail by the exponential (resp.\ geometric) distribution of the killing time together with Gaussian (resp.\ Hoeffding) bounds on the coordinates. Hence we can fix $K=K(u,R,\epsilon)\ge1$ such that
        \begin{equation}\label{eq:far_start}
        \begin{aligned}
            &u\int_{B(x,R+K)^c}\wt P^z\big[{\rm range}(W[0,\tau])\cap B(x,R)\neq\emptyset\big]\,dz\\
            &\qquad+u\sum_{y\in\mathbb L_T^*\setminus B(x,R+K-1)}n_T^{-3}P^{y,T}\big[{\rm range}(S[0,\sigma])\cap B(x,R)\neq\emptyset\big]\le\frac\epsilon2
        \end{aligned}
        \end{equation}
        for all $T>100$. Let $R':=R+K$ and consider the events
        \begin{align*}
            E_1&:=\{(\wt\eta^0_i,\mathbf J_i)\mbox{ is }(r,T,\wt\tau_i)\mbox{-good for all }i\ge1\mbox{ with }\wt\eta_i(0)\in B(x,R')\},\\
            E_2&:=\{\mbox{no pair of }\mathcal Z^{u,T}[B(x,R')^c]\mbox{ traverses }B(x,R)\}.
        \end{align*}
        On $E_1$, for every $i$ with $\wt\eta_i(0)\in B(x,R')$, each point $\eta_i(k)$, $k\le\lfloor T\wt\tau_i\rfloor$, is within distance $r$ of $\wt\eta_i(k/T)$, and each point $\wt\eta_i(t)$, $t\le\wt\tau_i$, is within distance $r$ of $\eta_i(\lfloor Tt\rfloor)$; that is, $d_H(\eta_i,\wt\eta_i)\le r$. On $E_2$, every pair traversing $B(x,R)$ starts in $B(x,R')$. Hence the event in \eqref{eq:coupling_close} contains $E_1\cap E_2$, and it suffices to show that $\mathbb P[E_1^c]+\mathbb P[E_2^c]\le\epsilon$ for all large $T$. By the Mecke formula (see \cite[Theorem 4.1]{last2018lectures}),
        $$\mathbb P[E_1^c]\le u\int_{B(x,R')}\wt P^z\big[(W,\mathbf J)\mbox{ is not }(r,T,\tau)\mbox{-good}\big]\,dz\le 8u(R')^3\,\varepsilon_{\mathrm{cpl}}(r,T),$$
        where $\varepsilon_{\mathrm{cpl}}(r,T):=1-\inf_{z\in\mathbb R^3}\wt P^z[(W,\mathbf J)\mbox{ is }(r,T,\tau)\mbox{-good}]$ tends to $0$ as $T\to\infty$ by \eqref{3.4}; and $\mathbb P[E_2^c]$ is at most the expected number of pairs starting outside $B(x,R')$ one of whose components traverses $B(x,R)$, which is bounded by the left-hand side of \eqref{eq:far_start}, i.e.\ by $\epsilon/2$.
    \end{proof}
    In the sequel, whenever we work under the coupling of Proposition \ref{prop:coupling}, we identify $\Theta^u$ and $\mathcal X^{u,T}$ with the two marginals of $\mathcal Z^{u,T}$.

\subsection{Russo's formula and decoupling inequalities}\label{subsec:decouple}
    We shall use the following version of Russo's formula for Poisson point processes of trajectories; see \cite[Theorem 19.1]{last2018lectures} for a proof. Recall the notions of increasing events and of pivotality from \eqref{eq:pivotal_general}. We say that an increasing event $\mathcal E$ of closed subsets of $\mathbb R^3$ is determined by a compact set $K$ if $\mathcal J\in\mathcal E$ depends only on $\mathcal J\cap K$. For instance, for $A_1\subset B(0,R)$ the event $\{A_1\connect{\mathcal J}\partial B(0,R)\}$ is increasing and determined by $B(0,R)$, and ${\rm Piv}_\eta(\mathcal J;\mathcal E)$ is then the event ${\rm Piv}_{{\rm range}(\eta)}(\mathcal J;A_1,\partial B(0,R))$ of \eqref{eq:intro_pivotal}.
    \begin{lemma}\label{lem:russo}
        Let $\mathcal W$ be $\wt W^{[0,\infty)}$ or $W_T^{[0,\infty)}$, and let $\mu_1,\mu_2$ be measures on $\mathcal W$ such that $\mu_i(\{\eta:{\rm range}(\eta)\cap K\neq\emptyset\})<\infty$ for every compact $K\subset\mathbb R^3$ and $i=1,2$. For $\lambda\ge0$, let $\Xi^\lambda$ be a PPP on $\mathcal W$ with intensity $\mu_1+\lambda\mu_2$. Then, for every increasing event $\mathcal E$ determined by a compact set, the function $\lambda\mapsto\mathbb P[\mathcal O(\Xi^\lambda)\in\mathcal E]$ is continuously differentiable on $[0,\infty)$ and
        \begin{equation}\label{eq:russo_general}
            \frac{d}{d\lambda}\mathbb P\big[\mathcal O(\Xi^\lambda)\in\mathcal E\big]=\int_{\mathcal W}\mathbb P\big[{\rm Piv}_\eta(\mathcal O(\Xi^\lambda);\mathcal E)\big]\,d\mu_2(\eta).
        \end{equation}
    \end{lemma}

    We now turn to the decoupling inequalities.

We obtain decoupling inequalities for rescaled FRI by adapting similar results for FRI on $\mathbb Z^d$ (see, for example, \cite[Eq.(5.32),(5.34)]{cai2023chemical}). Roughly speaking, two events that depend solely on the behavior of the rescaled FRI within one of two distant boxes are approximately independent, as the total mass of trajectories traversing both boxes is negligible.

We first introduce some further notation. Recall the definition of $L_0,l_0,L_n,\mathbb{L}_n$ and $\ell$ from Section \ref{subsec:notation}. For all $n\in\mathbb N$, define $\mathcal{J}_n=\{(n,x):x\in\mathbb{L}_n\}$. For $n\in\mathbb{N},x\in\mathbb{L}_n$, we define a set $\Lambda_{x,n}$ of binary trees whose vertices of height $k$ belong to $\mathcal J_{n-k}$. Roughly speaking, a vertex $(k+1,y)\in\mathcal J_{k+1}$ has two offsprings $(k,y_1),(k,y_2)\in\mathcal J_k$ such that $y_1,y_2$ are within distance $O(L_{k+1})$ of $y$ and $|y_1-y_2|>L_{k+1}/\ell$. More precisely, we define
    \begin{equation}\label{eq:defLambda}
        \begin{aligned}
            \Lambda_{x,n}:=\{&\mathcal{T}\subset\displaystyle\bigcup_{k=0}^n\mathcal{J}_k:\mathcal{T}\cap\mathcal{J}_k=\{(k,y_{n-k,j}):j=0,1,...,2^{n-k}-1\}\mbox{ for }0\le k\le n,\\&\mbox{where }y_{0,0}=x,\mbox{ such that }y_{n-k,2j},y_{n-k,2j+1}\in B(y_{n-k-1,j},5L_{k+1})\\&\mbox{and }|y_{n-k,2j}-y_{n-k,2j+1}|>L_{k+1}/\ell,\ \forall0\le k\le n-1,\ 0\le j\le 2^{n-k-1}-1 \}
        \end{aligned}
    \end{equation}
    We will call $(k,y_{n-k,2j})$ and $(k,y_{n-k,2j+1})$ the two offsprings of $(k+1,y_{n-k-1,j})$ in the above definition, and in turn call $(k+1,y_{n-k-1,j})$ the parent of $(k,y_{n-k,2j})$ and $(k,y_{n-k,2j+1})$.
    
    Throughout this subsection, $\mathcal X^u$ represents one of the three point processes $\Theta^u$, $\mathcal X^{u,T}$ and $\mathcal Z^{u,T}$ (the pair process of Proposition \ref{prop:coupling}), where $u>0$ and $T>100$ are arbitrary; in the first two cases, we write $\mathcal O^u:=\mathcal O(\mathcal X^u)$ for its occupied set. Let $A$ be a measurable event on point measures on the corresponding space ($\wt W^{[0,\infty)}$, $W_T^{[0,\infty)}$ or $\wt W^{[0,\infty)}\times W_T^{[0,\infty)}$), which is \emph{local} in the sense that $\mathbbm 1_A(\mathcal X_1)=\mathbbm 1_A(\mathcal X_2)$ whenever $\mathcal X_1(B(0,10L_0))=\mathcal X_2(B(0,10L_0))$ (recall \eqref{eq:intro_X(A)} and the corresponding notation for pairs from Section \ref{subsec:coupling}). For $x\in\mathbb Z^3$, let $\mathsf t_x$ denote the translation by $x$, acting on trajectories and on pairs of trajectories in the obvious way, and write $A_{0,x}=A(\mathsf t_{-x}\cdot)$. For all $\mathcal{T}\in \Lambda_{x,n},x\in\mathbb{L}_n,n\in\mathbb{N}$, we define
    \begin{equation}\label{eq:defAT}
        A_\mathcal{T}:=\displaystyle\bigcap_{(0,y)\in\mathcal{T}}A_{0,y}.
    \end{equation}
    Then, we have the following decoupling inequality for the FBI, the rescaled FRI and their coupling:
    \begin{proposition}\label{prop:decouple}
        Let $\mathcal X^u$ and $A$ be as above. There exists $C=C(u)>0$ such that for all $l_0>100\ell, L_0>C, n\in\mathbb{N},x\in\mathbb{L}_n,\mathcal{T}\in\Lambda_{x,n}$, we have
        \begin{equation}\label{2.15}
            \mathbb{P}[A_\mathcal{T}(\mathcal X^u)]\leq(\mathbb{P}[A_{0,0}(\mathcal X^u)]+2e^{-L_0/16})^{2^n}.
        \end{equation}
    \end{proposition}
    \begin{proof}
        The arguments for the rescaled FRI, the FBI and the pair process are identical in general, so we only present the first.  For all $x\in\mathbb{L}_n,n\in\mathbb{N}$, let $G_{x,n}$ denote the event that every trajectory of $\mathcal X^{u,T}$ starting outside $B(x,20L_n)$ never reaches $B(x,10L_n)$. By standard Gaussian estimates, we can show that for all large $L_0$ (dependent on $u$),
        \begin{equation}\label{2.16}
        \begin{aligned}
            \mathbb{P}[G_{x,n}^c]\le& \sum_{y\in B(x,20L_n)^c\cap \mathbb L_T^*}un_T^{-3} \cdot P^{y,T}[S[0,\sigma]\cap B(x,10L_n)\neq\emptyset]\\
            \le&\sum_{y\in B(x,20L_n)^c\cap \mathbb L_T^*}un_T^{-3} \cdot C'e^{-\frac18|y-x|}           \leq e^{-L_n/8}
        \end{aligned}
        \end{equation}
        for all $n\in\mathbb{N}, x\in\mathbb{L}_n$ and some $C'>0$. Here, in the second inequality, we have used the estimate
        \begin{align*}
            &\;P^{y,T}[S[0,\sigma]\cap B(x,10L_n)\neq\emptyset]\le P^{y,T}\Big[{\rm D}\left(S[0,\sigma]\right)>\frac12|y-x|\Big]\\
            \le\; &P^{y,T}\Big[\sigma>\frac12|y-x|T\Big]+P^{y,T}\Big[\max_{k\le\frac12|y-x|T}|S_k-y|>\frac12|y-x|\Big]            \lesssim e^{-\frac18|y-x|},
        \end{align*}
        where in the last step we used that $\sigma$ is geometric with parameter $1-e^{-1/T}$, together with Hoeffding's inequality applied to the coordinates of $n_T\cdot S$ (recall that $n_T^2\ge T/2$ for $T>100$). For the pair process, $G_{x,n}$ is the event that no pair starting outside $B(x,20L_n)$ has a marginal trajectory reaching $B(x,10L_n)$; its complement has probability at most the sum of the bounds \eqref{2.16} for the two marginals, which is again at most $e^{-L_n/8}$ for large $L_0$.
        For all $\mathcal{T}\in\Lambda_{x,n},n\in\mathbb{N},x\in\mathbb{L}_n$, define $$\hat{A}_\mathcal{T}:=A_\mathcal{T}(\mathcal X^{u,T}[B(x,20L_n)]).$$
        (Recall the notation from \eqref{eq:def_X[A]}.) Assume $\mathcal{T}\cap\mathcal{J}_{n-1}=\{(n-1,x_1),(n-1,x_2)\}$, and let $\mathcal{T}_i\in\Lambda_{x_i,n-1}$($i=1,2$) be the subtree of $\mathcal{T}$ comprising $(n-1,x_i)$ and all its descendants. Note that $\hat{A}_{\mathcal{T}_1}$ and $\hat{A}_{\mathcal{T}_2}$ are independent since $B(x_1,20L_{n-1})\cap B(x_2,20L_{n-1})=\emptyset$. To lighten the notation, we write $A_{\mathcal{T}}^*$ for $A_{\mathcal{T}}(\mathcal X^{u,T})$ in the remainder of the proof. By (\ref{2.16}) and the independence of $\hat{A}_{\mathcal T_i},i=1,2$, there exists $C=C(u)$ such that
        \begin{equation}\label{2.17}
            \begin{aligned}
                &\ \mathbb{P}[A_\mathcal{T}^*]+2e^{-L_n/16}\leq\mathbb{P}[\hat{A}_{\mathcal{T}_1}\cap\hat{A}_{\mathcal{T}_2}]+\mathbb{P}[G_{x_1,n-1}^c]+\mathbb{P}[G_{x_2,n-1}^c]+2e^{-L_n/16}\\
                \leq&\ (\mathbb{P}[A_{\mathcal{T}_1}^*]+e^{-L_{n-1}/8})(\mathbb{P}[A_{\mathcal{T}_2}^*]+e^{-L_{n-1}/8})+2e^{-L_{n-1}/8}+2e^{-L_n/16}\\
                \leq&\ (\mathbb{P}[A_{\mathcal{T}_1}^*]+2e^{-L_{n-1}/16})(\mathbb{P}[A_{\mathcal{T}_2}^*]+2e^{-L_{n-1}/16})
            \end{aligned}
        \end{equation}
        for $L_0>C$. By induction on $n$, (\ref{2.17}) indicates (\ref{2.15}).
    \end{proof}

\subsection{Critical intensities}\label{subsec:critical}
    For all $x\in\mathbb R^3$ and random subset $\mathcal J\subset\mathbb R^3$, we define two events (see also \cite{drewitz2014chemical}):
    \begin{equation}\label{eq:e/u}\begin{aligned}
        {\rm Exist}_x(R,\mathcal J)\coloneq&\{\mbox{there exists a cluster in } B(x,R)\cap \mathcal J\mbox{ with}\\
            &\mbox{diameter at least }R/5\},\\
        {\rm Unique}_x(R,\mathcal J)\coloneq&\{\mbox{all clusters in }B(x,R)\cap \mathcal J \mbox{ with diameter at least }\frac{R}{10}\\
            &\mbox{are connected by }B(x,2R)\cap \mathcal J\}.
    \end{aligned}\end{equation}
    Let $\mathcal J^u\subset\mathbb R^3,u\in[0,\infty)$ be a set-valued process indexed by $u$, and assume that $\mathcal J^u$ is translation-invariant and non-decreasing in $u$. We introduce the following three critical intensities:
    \begin{equation}\label{eq:intro_alpha}
        \begin{aligned}
            \alpha_*(\mathcal J^u)&:=\sup\{u>0:\mathbb{P}[B(0,\tfrac12)\connect{\mathcal J^u}\infty]=0\};\\
            \alpha_{**}(\mathcal J^u)&:=\sup\{u>0:\inf_{R\in\mathbb N^*}\mathbb{P}[B(0,R)\connect{\mathcal J^u}\partial B(0,2R)]=0\};\\
            \alpha_\#(\mathcal J^u)&:=\inf\{u_0>0:\mbox{for all } u>u_0,\; 
            \mathcal J^u\mbox{ strongly percolates}\},
        \end{aligned}
    \end{equation}
    where``$\mathcal J^u$ strongly percolates'' means that there exists $\beta,\rho>0$ such that for any integer $R>0$,
    \begin{equation}
        \begin{aligned}
            \mathbb{P}[{\rm Exist}_0(R,\mathcal J^u)]\geq 1-e^{-\beta R^\rho}
        \end{aligned}
    \end{equation}
    and
    \begin{equation}
        \begin{aligned}
            \mathbb{P}[{\rm Unique}_0(R,\mathcal J^u)]\geq 1-e^{-\beta R^\rho}.
        \end{aligned}
    \end{equation}
    Consideration of quantities similar to $\alpha_\#(\mathcal J^u)$ can be traced to \cite{drewitz2014chemical} (see also \cite{antal1996chemical} for similar ideas), which facilitates certain renormalization arguments when $u>\alpha_\#(\mathcal J^u)$. The interval $(\alpha_\#(\mathcal J^u),\infty)$ is often referred to as the local uniqueness regime.

    In the rest of the paper, we write $u_*^{(\delta,L),p,r}(T)$ for $\alpha_*\left(\rfi_{(\delta,L),p,r}^{u,T}\right)$, and $\wt u_*^{L,r}$ for $\alpha_*(\uptheta^u_{L,r})$. Other thresholds such as $u_{**}^{(\delta,L),p,r}(T)$ and $\wt u_\#^{L,r}$ are defined in the same manner. We adopt the same abbreviation rules as in the notations for point processes and occupied sets (e.g. $u_*^{L,\_,r}(T)=u_*^{(0,L),0,r}(T)$).

    All the thresholds used in this paper are non-trivial in the following sense.
    \begin{proposition}[Non-triviality of the thresholds]\label{prop:nontrivial}
        \begin{enumerate}
            \item[(i)] For all $L\in(0,\infty]$ and $r\in[0,\infty)$, $0<\wt u_{**}^{L,r}\le\wt u_*^{L,r}<\infty$.
            \item[(ii)] For all $L\in(0,\infty]$ and $r\in[0,\infty)$, there exist $T_1=T_1(L,r)<\infty$ and $0<c\le C<\infty$, depending only on $L$ and $r$, such that for all $T>T_1$,
            $$c\le u_{**}^{L,\_,r}(T)\le u_*^{L,\_,r}(T)\le C.$$
        \end{enumerate}
    \end{proposition}
    The inequalities $\alpha_{**}\le\alpha_*$ above are immediate from the definitions. The upper bounds extend to the thresholds of the models with Bernoulli boxes by monotonicity, and to those of the diluted models by Lemma \ref{stochastic_domination} (at the price of the factor $(1-\pi(\delta))^{-1}$ and of replacing $L$ by $L/20$); the lower bounds extend to the diluted models by monotonicity. The proof of the remaining bounds relies on standard comparisons with Galton--Watson processes and Bernoulli percolation. 
    By monotonicity, it suffices to prove the lower bounds for $L=\infty$ and the upper bounds for $r=0$ and $L\le1$. For the lower bound, exploring the cluster of a unit box trajectory by trajectory and using \eqref{eq:nu_cap} (resp.\ its lattice analogue) together with the subadditivity of the capacity, one dominates the number of trajectories in the cluster by the total progeny of a Galton--Watson process which is subcritical for small $u$, so that its total progeny has an exponential tail, whence $\mathbb P[B(0,R)\connect{}\partial B(0,2R)]\to0$ by a union bound over the unit boxes in $B(0,R)$. For the upper bound, one divides space into boxes of size comparable to $L$ and declares a box occupied if it contains a cluster of trajectories connecting it to the neighbouring boxes and intersecting the corresponding clusters of these boxes (for $r=0$ this uses the hittability of the trajectories discussed after Lemma \ref{lem:near_box_face}); the occupation events are finite-range dependent with probability tending to $1$ as $u\to\infty$, so that for large $u$ the occupied boxes dominate a supercritical Bernoulli site percolation by the Liggett--Schonmann--Stacey theorem \cite{liggett1997domination}, which yields an infinite cluster. In (ii), the uniformity in $T$ comes from that of the estimates involved. 

    We have the following preliminary result on the equality of critical parameters.
    \begin{proposition}\label{prop:trivial_sharp}
    For all $0<L<\infty$ and $r>0$, we have
        \begin{equation}
            \wt u_{**}^{L,r}=\wt u_*^{L,r}=\wt u_\#^{L,r}
        \end{equation}
    \end{proposition}
    This equality is obtained by adapting the proof of \cite[Proposition 6.1]{cai2022continuity}, which leverages the OSSS inequality and some version of the Grimmett–Marstrand Theorem. Note that the straightforward adaption of this approach relies heavily on two properties of the underlying process $\uptheta^u_{L,r}$:
    \begin{itemize}
        \item The finite-range property.
        \item The ``sprinkling property''\textemdash that the model dominates independent Bernoulli boxes paving $\mathbb R^3$. 
    \end{itemize}    
    Note that these properties are absent in the original FBI model.

    We shall use two properties of the strongly subcritical regime. The first one shows that a lower bound on annulus-crossing probabilities characterizes $\alpha_{**}$; the proof follows the same renormalization argument as the proof of
    \cite[Proposition 1.3]{duminil2020subcritical}, using
    Proposition~\ref{prop:decouple} in place of the corresponding
    Poisson--Boolean renormalization estimate. This proposition is the key ingredient for the proof of the lower bound of \eqref{eq:sandwich}. Recall the definition of $\alpha_{**}(\cdot)$ from \eqref{eq:intro_alpha}.
    \begin{proposition}\label{cor:character**}
        Let $\mathcal X^u$ be $\Theta^u$ or $\mathcal X^{u,T}$ and $\mathcal O^u$ its occupied set. There exists a universal constant $c_1>0$ such that for every $M>0$ there is $R_1=R_1(M)<\infty$ with the following property. For all $u\in(0,M]$ and all integers $R\ge R_1$,
        \begin{equation}\label{eq:dichotomy}
            \mathbb P\big[B(0,R)\connect{\mathcal O^u}\partial B(0,8R)\big]<c_1\quad\Longrightarrow\quad\inf_{R'\in\mathbb N^*}\mathbb P\big[B(0,R')\connect{\mathcal O^u}\partial B(0,2R')\big]=0.
        \end{equation}
        In particular, for all $u\in\big(\alpha_{**}(\mathcal O^u),M\big]$ and all integers $R\ge R_1$,
        $$\mathbb P\big[B(0,R)\connect{\mathcal O^u}\partial B(0,8R)\big]\ge c_1.$$
    \end{proposition}
    The second property is a polynomial lower bound on two-point connection probabilities above $\wt u_{**}$, which is crucial for the proof of Proposition \ref{prop:converge_ss}.
    \begin{proposition}\label{cor:polycost}
        There exists a universal constant $\varkappa>0$ such that the following holds. For all $M>\wt u_{**}$ and $\epsilon>0$, there exist $c_2=c_2(M,\epsilon)>0$ and $\delta=\delta(\epsilon)\in(0,\delta_\star]$ such that for all $u\in[\wt u_{**}+\epsilon,M]$, all large $R\in\mathbb N$ and all $x,y\in B(0,R)\cap\mathbb Z^3$,
        \begin{equation}\label{eq:polycost}
            \mathbb P\big[B(x,\tfrac12)\connect{\mathcal O}B(y,\tfrac12)\big]\ge c_2R^{-\varkappa},
        \end{equation}
        where $\mathcal O=\mathcal O\left(\Theta^u_{(\delta,(\log R)^2)}\setminus\Theta ^u_{(\delta,(\log R)^2)}(B(0,2R)^c)\right)$ is the union of traces of trajectories in $\Theta^u_{(\delta,(\log R)^2)}$ that stay within $B(0,2R)$ (recall from \eqref{eq:intro_dilute_c} that these are the trajectories of $\Theta^u$ whose part before the last time interval of length $\delta$ has diameter at most $(\log R)^2$, and whose tail of duration $\delta$ has diameter at most $1$ and capacity at least $\delta^2$).
    \end{proposition}
    The proof is given in Appendix \ref{app:polycost}. In short, one first combines Proposition \ref{cor:character**} with a union bound to obtain a polynomial lower bound on the connection probability between two unit boxes aligned along a coordinate direction, and then passes to arbitrary pairs of boxes by chaining such connections, using reflection and the FKG inequality, and by gluing consecutive pieces with an independent sprinkling, i.e.\ an independent copy of the diluted FBI with a small intensity.

\section{Proof of Proposition \ref{prop:converge_ss}}\label{sec:converge_ss}
Before diving into the proof, let us briefly explain the strategy, which is similar to that of \cite{cai2022continuity} (see also \cite{duminil2023equality}). We consider a series of truncated FBIs $\left(\Theta_{L_n}^u\right)_{n\in\mathbb N}$, where $(L_n)_{n\in\mathbb N}$ is the geometric sequence of scales fixed at the beginning of Section \ref{sec:prelim}, and compare the crossing probabilities of certain annuli by FBIs truncated at consecutive scales. Passing from $\Theta^u_{L_n}$ to $\Theta^u_{L_{n+1}}$ amounts to adding the trajectories of diameter in $(L_n,L_{n+1}]$. And we show that, as far as annulus-crossing probabilities are concerned, this addition can be compensated by increasing the intensity $u$ by $e^{-cL_n}$ (Proposition \ref{prop:diff}). Since $\sum_ne^{-cL_n}<\infty$, the thresholds $\wt u_{**}^{L_n}$ then converge to $\wt u_{**}$. To make this precise, we interpolate linearly between consecutive truncations by a process $\Xi^u_t$, $t\ge0$, and express the derivatives of the crossing probability with respect to $t$ and $u$ by Russo's formula: both are integrals, with respect to $\nu$, of the probability that a given trajectory is pivotal for the crossing, the $t$-derivative involving only the long trajectories (those of diameter in $(L_n,L_{n+1}]$), while the $u$-derivative accounts for all trajectories of diameter at most $L_{n+1}$. Proposition \ref{prop:diff} thus reduces to the statement that the expected $\nu$-mass of long pivotal trajectories is exponentially smaller than that of pivotal trajectories of diameter at most $L_n$ (Proposition \ref{prop:compare_I}). The latter is proved by a geometric construction described after Proposition \ref{prop:compare_I}: given a long pivotal trajectory, which connects the rooted explored sets $\mathcal C_{\rm in}$ and $\mathcal C_{\rm out}$ associated with the two boundaries of the annulus, we build a bridge of short trajectories reaching within distance $O(\sqrt{L_{n+1}})$ of both clusters at a cost $e^{o(L_n)}$, thereby creating pivotal trajectories of diameter $O(\sqrt{L_{n+1}})\le L_n$.

We introduce a linear interpolation between $\Theta_{L_n}^u$ and $\Theta_{L_{n+1}}^u$, namely
\begin{equation}\label{eq:intro_interpolate}
    \Xi_t^u:=\Theta_{L_n}^u\cup\Theta_{L_n,L_{n+1}}^{u\{t\}},\; n\le t<n+1,
\end{equation}
where $\{t\}=t-n$, $\Theta_{L_n,L_{n+1}}^{u\{t\}}=_{\rm d}\Theta_{L_{n+1}}^{u\{t\}}\setminus\Theta_{L_n}^{u\{t\}}$ and is independent of $\Theta_{L_n}^u$.
For any $0<2r\le R<\infty$ and any $t,u\ge0$, define
$$\phi(t,u;r,R):=\mathbb P\big[\partial B(0,r)\connect{\mathcal O(\Xi_t^u)}\partial B(0,R)\big].$$

Recall the definition of pivotal set from \eqref{eq:intro_pivotal}. Throughout this section, we write ${\rm Piv}_A$ for ${\rm Piv}_A\left(\mathcal O(\Xi_t^u);\partial B(0,r),\partial B(0,R)\right)$ for all $A\subset\mathbb R^3$.

We will derive Proposition \ref{prop:converge_ss} from the following differential inequality.
\begin{proposition}\label{prop:diff}
    Arbitrarily fix $\epsilon>0$. There exists some constant $c=c(\epsilon)>0$, such that for any $0<2r\le R<\infty$, all sufficiently large non-integer $t$ and $\wt u_{**}+\epsilon\le u\le\wt u_{**}^1+10$, we have the following inequality:
    $$\frac{\partial\phi}{\partial t}(t,u;r,R)\le e^{-cL_{\lfloor t\rfloor}}\frac{\partial\phi}{\partial u}(t,u;r,R)$$
\end{proposition}
We defer its proof for a few lines and first show how to derive Proposition \ref{prop:converge_ss} from it.
\begin{proof}[Proof of Proposition \ref{prop:converge_ss} assuming Proposition \ref{prop:diff}]
We prove by contradiction. Assume that $\wt u_{**}^L\ge\wt u_{**}+\epsilon$ for all $L>0$ for some $\epsilon>0$.
By Proposition \ref{prop:diff} with tolerance $\epsilon/4$, there exists $c=c(\epsilon)>0$ such that for all large $n$, $0<2r\le R<\infty$, $0<s<1$ and $\wt u_{**}+\epsilon/4+e^{-cL_n}\le u\le \wt u_{**}^1+10$,
$$\frac\partial{\partial s}(\phi(n+s,u- e^{-cL_n}s;r,R))=\frac{\partial\phi}{\partial t}(n+s,u- e^{-cL_n}s;r,R)-e^{-cL_n}\frac{\partial\phi}{\partial u}(n+s,u-e^{-cL_n}s;r,R)\le 0,$$
yielding, by the continuity of $s\mapsto\phi(n+s,u-e^{-cL_n}s;r,R)$ on $[0,1]$,
\begin{equation}\label{eq:ineq_phi}
    \phi(n+1,u-e^{-cL_n};r,R)\le\phi(n,u;r,R).
\end{equation}
Take $N\in\mathbb N$ large enough so that $\sum_{n\ge N}e^{-cL_n}<\epsilon/4$. By iterating \eqref{eq:ineq_phi}, we have
$$\phi(N+l,u-\epsilon/4;r,R)\le \phi\left(N+l,u-\sum_{n=N}^{N+l-1}e^{-cL_n};r,R\right)\le \phi(N,u;r,R)$$
for all $l\in\mathbb N^*$ and $\wt u_{**}+\epsilon/2\le u\le\wt u_{**}^1+10$. Let $l$ tend to infinity, and we get
\begin{equation}\label{eq:final_ineq}
    \mathbb P\Big[B(0,r)\connect{\mathcal O(\Theta^{u-\epsilon/4})}\partial B(0,R)\Big]\le\phi(N,u;r,R).
\end{equation}
Now, take $r=\frac R2$, $u=\wt u_{**}+\frac34\epsilon$. Noting that by our original assumption, $\wt u_{**}+\frac34\epsilon<\wt u_{**}^{L_N}$, so $\liminf_{R\to\infty}\phi(N,\wt u_{**}+\frac34\epsilon;R/2,R)=0$. Hence,
$$\liminf_{R\to\infty}\mathbb P\Big[B(0,R/2)\connect{\mathcal O(\Theta^{\wt u_{**}+\epsilon/2})}\partial B(0,R)\Big]=0$$
by \eqref{eq:final_ineq}, which contradicts the definition of $\wt u_{**}$.
\end{proof}

We now turn to the proof of Proposition \ref{prop:diff}. We first apply Russo's formula to represent the partial derivatives in terms of pivotal events. The proposition then boils down to the fact that the total mass of pivotal long trajectories (those with large diameters) can be controlled by that of shorter pivotal trajectories. This is then obtained via a geometric construction. More precisely, given the pivotality of certain long trajectories, we narrow the gap between the two rooted explored sets associated with $\partial B(0,r)$ and $\partial B(0,R)$ by adding a bridge of trajectories to the original configuration at an affordable cost, thus recovering shorter pivotal trajectories.

We now apply Russo's formula (Lemma \ref{lem:russo}) to $\Xi^u_t$. Recall the definition of the measure $\nu$ from \eqref{eq:intro_nu}, and write $\nu_{\le n}$ and $\nu_{n+1}$ for its restrictions to $\{{\rm D}\le L_n\}$ and $\{L_n<{\rm D}\le L_{n+1}\}$ respectively, so that $\Xi^u_t$ has intensity $u\nu_{\le n}+u(t-n)\nu_{n+1}$. For all $x\in\mathbb Z^3$ and $k\in\mathbb N$, define (with $L_{-1}:=0$)
$$\Pi_{x,k}:=\big\{\eta\in\wt W^{[0,\infty)}:\ \eta(0)\in B(x,\tfrac12),\ L_{k-1}<{\rm D}(\eta)\le L_k\big\}$$
and write $\Pi_{x,\le n}=\bigcup_{k=0}^n\Pi_{x,k}=\{\eta\in\wt W^{[0,\infty)}:\eta(0)\in B(x,\tfrac12),\ {\rm D}(\eta)\le L_n\}$. Define
\begin{equation}\label{eq:intro_Ixk}
\begin{aligned}
    I_{x,k}:=&\int_{\Pi_{x,k}}\mathbbm1_{{\rm Piv}_{\eta}}d\nu(\eta),\\
    I_{x,\le n}:=&\int_{\Pi_{x,\le n}}\mathbbm1_{{\rm Piv}_{\eta}}d\nu(\eta),
\end{aligned} 
\end{equation}
where ${\rm Piv}_\eta$ stands for ${\rm Piv}_{{\rm range}(\eta)}(\mathcal O(\Xi^u_t);\mathcal E)$ (see \eqref{eq:pivotal_general}), with $\mathcal E:=\{\partial B(0,r)\connect{}\partial B(0,R)\}$ the connection event in the definition of $\phi$. These random variables depend on $u$ and $t$ through ${\rm Piv}_\eta$; we omit this dependence from the notation, as $u$ and $t$ are fixed in the remainder of the proof. 
Applying Lemma \ref{lem:russo} to the event $\{\partial B(0,r)\connect{\mathcal J}\partial B(0,R)\}$, once with $(\mu_1,\mu_2,\lambda)=(u\nu_{\le n},u\nu_{n+1},t-n)$ and once with $(\mu_1,\mu_2,\lambda)=(0,\nu_{\le n}+(t-n)\nu_{n+1},u)$, and splitting the integrals according to the unit box containing $\eta(0)$, we obtain that for all $n\in\mathbb N$, $n< t<n+1$ and $u\ge0$,
    \begin{equation}\label{eq:russo_t}
        \frac{\partial\phi}{\partial t}(t,u;r,R)=u\sum_{x\in\mathbb Z^3}\mathbb E[I_{x,n+1}],
    \end{equation}
    \begin{equation}\label{eq:russo_u}
        \frac{\partial\phi}{\partial u}(t,u;r,R)=\sum_{x\in\mathbb Z^3}\mathbb E[I_{x,\le n}]+(t-n)\sum_{x\in\mathbb Z^3}\mathbb E[I_{x,n+1}].
    \end{equation}
As alluded to above, it remains to bound the terms $(I_{x,n+1})_{x\in\mathbb Z^3}$ using $(I_{x,\le n})_{x\in\mathbb Z^3}$. For any even square number $L$, we denote by ${\rm Grid}_L$ the collection of centers of boxes of side length $2\sqrt L$ paving $B(0,L)$, i.e.
$${\rm Grid}_L:=\left\{x\in\mathbb Z^3\cap B(0,L-\sqrt L):x-\sqrt L\cdot\vec1\in2\sqrt L\cdot\mathbb Z^3\right\}.$$
Set ${\rm Grid}_L^+:={\rm Grid}_L+2\sqrt L\cdot\{-1,0,1\}^3$, i.e., ${\rm Grid}_L$ together with one additional layer of sites around it.
Write $U_{\rm in}:=\partial B(0,r)$ and $U_{\rm out}:=\partial B(0,R)$, and define the two rooted explored sets by
\begin{equation}\label{eq:rooted_clusters}
\begin{aligned}
\mathcal C_{\rm in}&:=U_{\rm in}\cup\bigcup\{\mathcal K:\mathcal K\text{ is a cluster of }\mathcal O(\Xi_t^u),\ \mathcal K\cap U_{\rm in}\ne\emptyset\},\\
\mathcal C_{\rm out}&:=U_{\rm out}\cup\bigcup\{\mathcal K:\mathcal K\text{ is a cluster of }\mathcal O(\Xi_t^u),\ \mathcal K\cap U_{\rm out}\ne\emptyset\}.
\end{aligned}
\end{equation}
The deterministic boundaries are part of these sets. In particular, on
\begin{equation}\label{eq:def_N}
\mathcal N:=\{\mathcal C_{\rm in}\cap\mathcal C_{\rm out}=\emptyset\}
       =\{U_{\rm in}\disconnect{\mathcal O(\Xi_t^u)}U_{\rm out}\},
\end{equation}
an added trajectory is pivotal if and only if its range meets both rooted sets. This also includes a trajectory that crosses the annulus by itself or meets one boundary directly. For all $x,y\in\mathbb Z^3$ and $\eta\in\wt W^{[0,\infty)}$, denote by ${\rm Piv}_{L,\eta}^{x,y}$ the event that $\eta$ is pivotal and intersects $\mathcal C_{\rm in}$ and $\mathcal C_{\rm out}$ in $B(x,\sqrt L)$ and $B(y,\sqrt L)$ respectively, i.e.
$$\begin{aligned}
    {\rm Piv}_{L,\eta}^{x,y}:=\{&\mathcal C_{\rm in}\cap\mathcal C_{\rm out}=\emptyset,\ \mathcal C_{\rm in}\cap{\rm range}(\eta)\cap B(x,\sqrt L)\neq\emptyset,\\
    &\mathcal C_{\rm out}\cap{\rm range}(\eta)\cap B(y,\sqrt L)\neq\emptyset\}.
\end{aligned}$$
For $k\in\mathbb N$, $x\in\mathbb Z^3$ and $y,z\in x+{\rm Grid}_{4L_k}$, define 
\begin{equation}\label{eq:def_Iyz}
I_{x,k}^{y,z}:=\int_{\Pi_{x,k}}\mathbbm 1_{{\rm Piv}_{4L_k,\eta}^{y,z}}d\nu(\eta),
\end{equation}
then it suffices to show the following proposition that localizes the comparison.
\begin{proposition}\label{prop:compare_I}
    Fix $\epsilon>0$. There exists $c=c(\epsilon)>0$ such that, for all large $n$ (depending on $\epsilon$), all $n<t<n+1$, $\wt u_{**}+\epsilon\le u\le\wt u_{**}^1+10$, $x\in\mathbb Z^3$ and $y,z\in x+{\rm Grid}_{4L_{n+1}}$, we have
    $$\mathbb E[I_{x,n+1}^{y,z}]\le e^{-cL_n}\sum_{w\in B(x,8L_{n+1})\cap\mathbb Z^3}\mathbb E[I_{w,\le n}].$$
\end{proposition}
\begin{proof}[Proof of Proposition \ref{prop:diff} assuming Proposition \ref{prop:compare_I}]
    Noting that all trajectories in $\Pi_{x,n+1}$ stay within $B(x,4L_{n+1})$, which is covered by the boxes $B(y,2\sqrt{L_{n+1}})$, $y\in x+{\rm Grid}_{4L_{n+1}}$, by sub-additivity we have
    $$I_{x,n+1}\le\sum_{y,z\in x+{\rm Grid}_{4L_{n+1}}}I_{x,n+1}^{y,z},$$
    so by Proposition \ref{prop:compare_I},
    $$\mathbb E[I_{x,n+1}]\le e^{-c'L_n}|{\rm Grid}_{4L_{n+1}}|^2\sum_{w\in B(x,8L_{n+1})\cap\mathbb Z^3}\mathbb E[I_{w,\le n}].$$
    Summing this inequality over $x\in\mathbb Z^3$, we have
    $$\sum_{x\in\mathbb Z^3}\mathbb E[I_{x,n+1}]\le e^{-c'L_n}|{\rm Grid}_{4L_{n+1}}|^2(16L_{n+1}+1)^3\sum_{x\in\mathbb Z^3}\mathbb E[I_{x,\le n}].$$
    Noting that the pre-factor $u e^{-c'L_n}|{\rm Grid}_{4L_{n+1}}|^2(16L_{n+1}+1)^3\le e^{-c'L_n/2}$ for all large $n$, the proposition now follows from Lemma \ref{lem:russo}.
\end{proof}
The remainder of this section is devoted to the proof of Proposition \ref{prop:compare_I}. The idea is as follows. The $\nu$-mass of the trajectories hitting two given sets decays exponentially in their diameter (Lemmas \ref{lem:inter_estimate} and \ref{lem:longshort}). Hence, within a given configuration, the pivotal trajectories of diameter larger than $L_n$ carry a $\nu$-mass smaller by a factor $e^{-cL_n}$ than the pivotal trajectories of diameter $O(\sqrt{L_{n+1}})$, provided $\mathcal C_{\rm in}$ and $\mathcal C_{\rm out}$ come within distance $O(\sqrt{L_{n+1}})$ of each other at a place where both carry some capacity. Creating this situation is the main difficulty. To this end we work conditionally on $\mathcal C_{\rm in}$ and $\mathcal C_{\rm out}$, which requires the spatial Markov property of $\Xi_t^u$ stated below, and build, out of the remaining trajectories, a bridge of short trajectories running from a box where $\mathcal C_{\rm in}$ has good capacity to a box where $\mathcal C_{\rm out}$ has good capacity (Proposition \ref{prop:french_stick}). Each step of the bridge costs only a polynomial factor, by the Russo--Seymour--Welsh type estimate of Proposition \ref{cor:polycost}, so that the whole bridge costs $e^{O(L_{n+1}^{1/2}(\log L_{n+1})^2)}$, which is negligible compared with the exponential gain. Attaching the bridge to $\mathcal C_{\rm out}$ by one more trajectory then produces pivotal trajectories of diameter $O(\sqrt{L_{n+1}})$, and the cost of this last operation is accounted for by the Mecke formula.
\begin{lemma}\label{lem:DMP}
    Let $U$ be a non-empty compact subset of $\mathbb R^3$, and let $\mathcal C$ be the union of $U$ and all clusters of $\mathcal O(\Xi_t^u)$ intersecting $U$. Conditionally on $\mathcal C$, the trajectories not connected to $U$ have the law of
    $$\widehat\Xi_t^u\setminus\widehat\Xi_t^u(\mathcal C),$$
    where $\widehat\Xi_t^u$ is an independent copy of $\Xi_t^u$.
\end{lemma}
This lemma can be proved by conditioning on the set of binary cubes traversed by $\mathcal C$ and then passing to the limit as the diameter of the cubes tends to $0$. We refer to \cite[Lemma 9.2]{sheffield2012conformal} for a similar argument.

Another key input is Proposition \ref{prop:french_stick} below, which states the following fact: given two deterministic closed sets, we are able to construct a cluster out of trajectories of $\Xi_t^u$ that do not hit the two prescribed sets, such that the cluster ``almost touches'' both sets, where ``almost touch'' is characterized by the property below.
\begin{definition}\label{def:property_H}
    For any two closed subsets $U_1,U_2\subset\mathbb R^3$, any $a>0$ and any box $B(x,R)$, we say that $B(x,R)$ has property ${\rm H}(U_1,U_2;a)$ if $${\rm cap}(U_1\cap B(x,R))\cdot{\rm cap}(U_2\cap B(x,R))\ge a.$$
\end{definition}
We first select the boxes in which the bridge mentioned above starts and ends.
\begin{definition}\label{def:occupied}
    Let $U_1,U_2\subset\mathbb R^3$ be two non-empty disjoint closed sets, let $L$ be an even square number and let $m_1,m_2\ge0$. For $i=1,2$, we say that a site $z\in{\rm Grid}_L^+$ is \emph{$i$-occupied} if ${\rm cap}(B(z,2\sqrt L)\cap U_i)\ge m_i$, and we say that $z$ is \emph{vacant} if it is neither $1$-occupied nor $2$-occupied.
\end{definition}
\begin{lemma}\label{lem:closest_pair}
    Let $U_1,U_2$ be two non-empty disjoint closed subsets of $\mathbb R^3$, and let $L=4L_{n+1}$ for some $n\in\mathbb N$. Let $x_1,x_2\in{\rm Grid}_L$, set $m_i={\rm cap}(B(x_i,\sqrt L)\cap U_i)\wedge e^{-(\log L)^3}$, $i=1,2$, and understand occupied and vacant sites in the sense of Definition \ref{def:occupied} with these thresholds. Then there exist two (deterministic) sites $y_1\in{\rm Grid}_L$ and $y_2\in{\rm Grid}_L^+$, minimizing their distance among all pairs such that $y_1$ is $1$-occupied and $y_2$ is $2$-occupied (such pairs exist, since $x_1$ is $1$-occupied and $x_2\in{\rm Grid}_L\subset{\rm Grid}_L^+$ is $2$-occupied), such that all the sites $z\in{\rm Grid}_L$ with $|z-y_1|_\infty\vee|z-y_2|_\infty<|y_1-y_2|_\infty$ are vacant. Moreover, there exists a sequence of distinct sites $(z_i)_{i_1\le i\le i_2}$ such that $z_{i_1}=y_1$, $z_{i_2}=y_2$, $z_i\in{\rm Grid}_L$ for $i<i_2$, $|z_i-z_{i+1}|_\infty=2\sqrt L$ for $i_1\le i<i_2$, and $z_i$ is vacant for $i_1<i<i_2$.
\end{lemma}
\begin{proof}
    Find an $i$-occupied vertex $x_i'$ for $i=1,2$ respectively, with $x_1'\in{\rm Grid}_L$ and $x_2'\in{\rm Grid}_L^+$, such that their $l^\infty$ distance is minimal. Take one of the shortest sequences of distinct points, $(z_i)_{0\le i\le k}\in{\rm Grid}_L^+$, with $z_i\in{\rm Grid}_L$ for $i<k$, such that $z_0=x_1'$, $z_k=x_2'$ and $|z_i-z_{i+1}|_\infty=2\sqrt L$, $i=0,1,...,k-1$. Define $i_1:=\sup\{0\le i\le k:z_i\in{\rm Grid}_L,\ z_i\mbox{ is }1\mbox{-occupied}\}$, and take $y_1=z_{i_1}$; define $i_2:=\inf\{i_1\le i\le k:z_i\mbox{ is }2\mbox{-occupied}\}$, and take $y_2=z_{i_2}$. Then, $(z_i)_{i_1\le i\le i_2}$ is the bridge we desire; by construction $y_1$ is $1$-occupied and $y_2$ is $2$-occupied, the sites $z_i$, $i_1<i<i_2$, are vacant by the choice of $i_1$ and $i_2$, and all the sites $z\in{\rm Grid}_L$ with $|z-y_1|_\infty\vee|z-y_2|_\infty<|y_1-y_2|_\infty$ are vacant because $|y_1-y_2|_\infty\le|x_1'-x_2'|_\infty$ and the latter is minimal.
\end{proof}
\begin{proposition}\label{prop:french_stick}
    Let $U_1,U_2$ be two non-empty disjoint closed subsets of $\mathbb R^3$. Arbitrarily fix $\epsilon>0$, then there exist constants $c=c(\epsilon),C=C(\epsilon)>0$ and $n_0=n_0(\epsilon)\in\mathbb N$ such that the following holds for all $n\ge n_0$, with $L=4L_{n+1}$. For all $u\in[\wt u_{**}+\epsilon,\wt u_{**}^1+10],t\in[n,n+1)$ and
    any $x_1,x_2\in{\rm Grid}_L$, let $m_1,m_2$ and $y_1,y_2$ be given by Lemma \ref{lem:closest_pair}. Then, when $|y_1-y_2|>2\sqrt L$, the event $\mathcal A=\mathcal A(L;U_1,U_2;x_1,x_2;y_1,y_2;t,u,\epsilon)$ defined by
    $$\mathcal A:=\left\{\exists\mbox{ a cluster of }\mathcal O,\ \mbox{denoted by }\mathcal C,\mbox{ such that }{\rm cap}\big(\mathcal C\cap B(y_i,3\sqrt L)\big)\ge c, i=1,2 \right\},$$
    where $\mathcal O=\mathcal O\left(\Xi_t^u\setminus\Xi_t^u(U_1\cup U_2)\right)$, has probability at least $e^{-CL^{1/2}(\log L)^2}$. In particular, since $y_i$ is $i$-occupied, on $\mathcal A$, the box $B(y_i,3\sqrt L)$ has property ${\rm H}(U_i,\mathcal C;cm_i)$ for $i=1,2$. Moreover, when $|y_1-y_2|\le 2\sqrt L$, the box $B(y_1,4\sqrt L)$ has property ${\rm H}(U_1,U_2;m_1m_2)$.
\end{proposition}
\begin{proof}
    The second assertion concerning the case $|y_1-y_2|\le 2\sqrt L$ is obvious from the fact that $y_i$ is $i$-occupied, $i=1,2$, so we focus on the probability lower bound in the case $|y_1-y_2|>2\sqrt L$. Write $\mathcal V^u=\Xi_t^u\setminus\Xi_t^u(U_1\cup U_2)$. Let $(z_i)_{i_1\le i\le i_2}$ be the sequence given by Lemma \ref{lem:closest_pair}; it is a ``bridge'' of consecutive boxes of side length $2\sqrt L$ such that the centers of the starting and ending boxes are $y_1$ and $y_2$, and the remaining ones are vacant. We construct the cluster $\mathcal C$ along the path of vacant boxes by first applying Proposition \ref{cor:polycost} to a truncated FBI process of intensity $u-\epsilon/2$, which is still larger than $\wt u_{**}$, to construct, in each of the aforementioned vacant boxes, a cluster connecting two points at distance of order $\sqrt L$ on the boundary of the box, then using an independent FBI process of intensity $\epsilon/2$ to glue adjacent pairs of these clusters together.

    Arbitrarily take a sequence of vertices $(w_i)_{i_1\le i<i_2}\in\mathbb Z^3$ such that $w_i\in\partial B(z_i,\sqrt L)\cap\partial B(z_{i+1},\sqrt L)$. First, we construct a cluster joining $B(w_{i-1},1/2)$ and $B(w_i,1/2)$ with trajectories of $\mathcal V^{u-\epsilon/2}$ for each $i_1<i<i_2$. Let $\delta\in(0,\delta_\star]$ be fixed later. Write $\wt L=\left(\log (2\sqrt L)\right)^2$. For all $i_1< i<i_2$, write (recall \eqref{eq:intro_dilute_c})
    $$\mathcal Y_i=\Theta^{u-\epsilon/2}_{(\delta,\wt L)}\setminus\left[\Theta ^{u-\epsilon/2}_{(\delta,\wt L)}\big(B(z_i,2\sqrt L)^c\big)\right]$$
    and $\mathcal Y_i^0=\mathcal Y_i\setminus\mathcal Y_i(U_1\cup U_2)$. Note that $\mathcal Y_i\subset \Xi_t^{u-\epsilon/2}$, since the diameter of any trajectory of $\mathcal Y_i$ is at most $\wt L+1$, smaller than $L_n$. Consequently, $\mathcal Y_i^0\subset\mathcal V^{u-\epsilon/2}$. On the one hand, by Proposition \ref{cor:polycost}, we may take $\delta$ small enough so that
    $$\mathbb P\big[B(w_{i-1},1/2)\connect{\mathcal O(\mathcal Y_i)}B(w_i,1/2)\big]\ge cL^{-\varkappa/2}$$
    for some $c=c(\epsilon)>0$. On the other hand, since $z_i$ is vacant, $\mathcal Y_i$ and $\mathcal Y_i^0$ are identical with high probability, namely, by \eqref{eq:nu_cap} and \eqref{eq:cap_compare_small}, for all sufficiently large $L$,
    $$\begin{aligned}
        \mathbb P[\mathcal Y_i\neq\mathcal Y_i^0]\le&\ \mathbb P\left[\Theta^{u-\epsilon/2}\left((U_1\cup U_2)\cap B(z_i,2\sqrt L)\right)\neq\emptyset\right]\\
        \le&\ (u-\epsilon/2){\rm cap}_1\left((U_1\cup U_2)\cap B(z_i,2\sqrt L)\right)\\
        \le&\ u\,{\rm cap}\left((U_1\cup U_2)\cap B(z_i,2\sqrt L)\right)\le 2(\wt u_{**}^1+10)e^{-(\log L)^3},
    \end{aligned}$$
    where the last inequality follows from the assumption $u\le\wt u_{**}^1+10$ and the fact that $z_i$ is vacant.
    Hence, we have
    \begin{equation}\label{eq:Yi0_cluster}\begin{aligned}
        \mathbb P\big[B(w_{i-1},1/2)\connect{\mathcal O(\mathcal Y_i^0)}B(w_i,1/2)\big]\ge&\ \mathbb P\big[B(w_{i-1},1/2)\connect{\mathcal O(\mathcal Y_i)}B(w_i,1/2)\big]-\mathbb P[\mathcal Y_i\neq\mathcal Y_i^0]\\
        \ge&\ cL^{-\varkappa/2}-2(\wt u_{**}^1+10)e^{-(\log L)^3}\ge c'L^{-\varkappa/2}
    \end{aligned}\end{equation}
    for some $c'=c'(\epsilon)>0$ and all large $L$. Let $\mathcal A_{\mathrm{chain}}=\bigcap_{i_1<i<i_2}\{B(w_{i-1},1/2)\connect{\mathcal O(\mathcal Y_i^0)}B(w_i,1/2)\}$, then by the FKG inequality for Poisson point processes,
    \begin{equation}\label{eq:A'_lower}
        \mathbb P[\mathcal A_{\mathrm{chain}}]\ge(c'L^{-\varkappa/2})^{i_2-i_1}\ge e^{-CL^{1/2}\log L}
    \end{equation}
    for some $C=C(\epsilon)>0$.

    Next, conditionally on $\mathcal V^{u-\epsilon/2}$ with the restriction that $\mathcal A_{\mathrm{chain}}$ holds, we join the successive clusters of $\mathcal Y_i^0,i_1<i<i_2$ constructed in $\mathcal A_{\mathrm{chain}}$ with trajectories of $\mathcal V^*:=\mathcal V^u\setminus\mathcal V^{u-\epsilon/2}$. For each $i_1<i<i_2$, let $\mathcal C_i$ be the cluster of $\mathcal Y_i^0$ connecting $B(w_{i-1},1/2)$ and $B(w_i,1/2)$ (deterministically choose one if there are more than one). By the definition of $\mathcal Y_i^0$, 
    $${\rm cap}(\mathcal C_i\cap B(w,(\log L)^2))\ge\delta^2$$
    for all $i_1<i<i_2$ and $w\in\{w_{i-1},w_i\}$.
    Let $$\mathcal B_i=\{\exists\ \eta\in\mathcal V^*[B(w_i,1/2)]\mbox{ such that }{\rm range}(\eta)\cap \mathcal C_j\neq\emptyset,j=i,i+1\}.$$
    Let $\Theta^*=\Xi_t^u\setminus\Xi_t^{u-\epsilon/2}$. By an argument similar to the one yielding \eqref{eq:Yi0_cluster}, we obtain
    \begin{equation}\label{eq:Bi_lower}\begin{aligned}
        &\mathbb P[\mathcal B_i|\mathcal V^{u-\epsilon/2}]\\
        \ge\ &\mathbb P\Big[\exists\ \eta\in\Theta^*[B(w_i,1/2)]\mbox{ such that }{\rm range}(\eta)\cap \mathcal C_j\neq\emptyset,j=i,i+1|\mathcal V^{u-\epsilon/2}\Big]\\ \qquad\qquad &-\mathbb P[\Theta^*[B(w_i,1/2)]\neq\mathcal V^*[B(w_i,1/2)]]\\
        \ge\ &c\epsilon\delta^4e^{-C(\log L)^2}-C'\epsilon e^{-(\log L)^3}-C'\epsilon e^{-c\sqrt L}\ge c'e^{-C'(\log L)^2}
    \end{aligned}\end{equation}
    for some $c,c',C,C'>0$, where the first term in the last line follows from Lemma \ref{lem:inter_estimate}, and the two subtracted terms bound the mass of the trajectories of $\Theta^*$ starting in $B(w_i,\frac12)$ and hitting $U_1\cup U_2$: the first term accounts for those hitting $(U_1\cup U_2)\cap B(z_i,2\sqrt L)$, by \eqref{eq:nu_cap} and the vacancy of $z_i$, and the second for those leaving $B(z_i,2\sqrt L)$, which have diameter at least $\sqrt L-\frac12$.
    On $\mathcal A_{\mathrm{chain}}\cap\bigcap_{i_1<i<i_2-1}\mathcal B_i$, the clusters $\mathcal C_i$ are joined into a single cluster $\mathcal C$ of $\mathcal O$, and ${\rm cap}(\mathcal C\cap B(y_i,3\sqrt L))\ge{\rm cap}(\mathcal C_{j}\cap B(w,(\log L)^2))\ge\delta^2$ for the appropriate $j$ and $w\in\{w_{i_1},w_{i_2-1}\}$, since $B(w,(\log L)^2)\subset B(y_i,3\sqrt L)$; we take $c:=\delta^2$. Note that $\mathcal A\supset \mathcal A_{\mathrm{chain}}\cap\bigcap_{i_1<i<i_2-1}\mathcal B_i$ and, by conditional FKG,
    $$\mathbb P\left[\mathcal A_{\mathrm{chain}}\cap\bigcap_{i_1<i<i_2-1}\mathcal B_i\right]\ge\mathbb E\left[\mathbbm1_{\mathcal A_{\mathrm{chain}}}\prod_{i_1<i<i_2-1}\mathbb P[\mathcal B_i|\mathcal V^{u-\epsilon/2}]\right].$$
    The proposition now follows by plugging in the estimates \eqref{eq:A'_lower} and \eqref{eq:Bi_lower}.   
\end{proof}

\begin{figure}[H]
		\centering
		\IfFileExists{baguette2.jpg}{\includegraphics[width=0.6\textwidth]{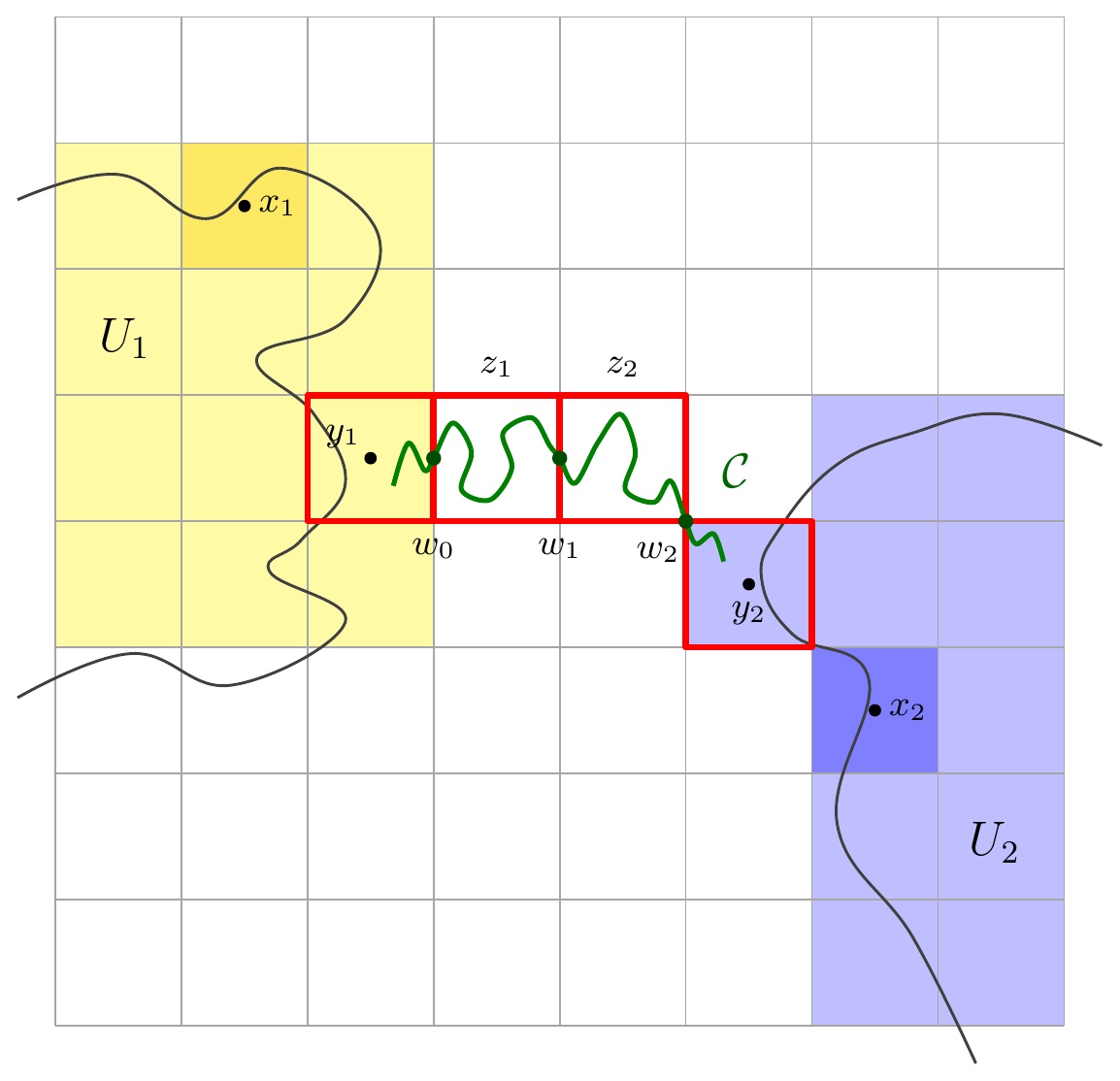}}{\fbox{\parbox{0.75\textwidth}{\centering Figure source unavailable: \texttt{baguette2.jpg}.}}}
		\caption{Illustration of the proof idea of Proposition \ref{prop:french_stick}. The squares are the boxes $B(z,\sqrt L)$, $z\in{\rm Grid}_L$. The light yellow (resp.\ blue) squares correspond to the $1$-occupied (resp.\ $2$-occupied) sites, and the darker squares to $x_1$ and $x_2$, which determine the thresholds $m_1$ and $m_2$. The red squares form the bridge $y_1=z_{i_1},\dots,z_{i_2}=y_2$ of Lemma \ref{lem:closest_pair}, which starts and ends at a closest pair of occupied sites, so that its intermediate sites are vacant. The green curve depicts the cluster $\mathcal C$, made of pieces built inside the vacant boxes and glued near the points $w_i$.}
		\label{Fig.main1}
\end{figure}

Now, we are in a good position to present the proof of Proposition \ref{prop:compare_I}. For the rest of this section we fix $\epsilon>0$, $n\in\mathbb N$, $t\in(n,n+1)$, $u\in[\wt u_{**}+\epsilon,\wt u_{**}^1+10]$, $x\in\mathbb Z^3$ and $y,z\in x+{\rm Grid}_{4L_{n+1}}$ as in Proposition \ref{prop:compare_I}, and we introduce the objects used in the proof. By Lemma \ref{lem:DMP}, conditionally on the rooted sets $\mathcal C_{\rm in},\mathcal C_{\rm out}$ on the event $\mathcal N$ of \eqref{eq:def_N}, the remaining process, denoted by $\Xi^\dagger$, has the law of $\widehat\Xi_t^u\setminus\widehat\Xi_t^u(\mathcal C_{\rm in}\cup\mathcal C_{\rm out})$. Here the hat denotes the independent copy from that lemma; in the conditional calculations below the rooted sets are held fixed. Since $I_{x,n+1}^{y,z}$ (see \eqref{eq:def_Iyz}) vanishes outside $\mathcal N$, all statements below are understood on this event. We apply Proposition \ref{prop:french_stick} (translated by $x$) with $L=4L_{n+1}$, $U_1=\mathcal C_{\rm in}$, $U_2=\mathcal C_{\rm out}$, $x_1=y$ and $x_2=z$, write $v_1:=y_1$, $v_2:=y_2$ for the two sites given by Lemma \ref{lem:closest_pair} and $c_3=c_3(\epsilon)$ for the constant $c$ of Proposition \ref{prop:french_stick}; the thresholds $m_1,m_2$ of Proposition \ref{prop:french_stick} become
\begin{equation}\label{eq:def_m_inout}
\begin{aligned}
    m_{\rm in}:=&\ {\rm cap}\big(\mathcal C_{\rm in}\cap B(y,2\sqrt{L_{n+1}})\big)\wedge e^{-(\log(4L_{n+1}))^3},\\
    m_{\rm out}:=&\ {\rm cap}\big(\mathcal C_{\rm out}\cap B(z,2\sqrt{L_{n+1}})\big)\wedge e^{-(\log(4L_{n+1}))^3}.
\end{aligned}
\end{equation}
Thus $v_1\in x+{\rm Grid}_{4L_{n+1}}$ and $v_2\in x+{\rm Grid}_{4L_{n+1}}^+$ are measurable with respect to $\mathcal C_{\rm in},\mathcal C_{\rm out}$, all the sites $w\in{x+}{\rm Grid}_{4L_{n+1}}$ satisfying $|w-v_1|\vee|w-v_2|<|v_1-v_2|$ are vacant, the site $v_1$ is $1$-occupied and $v_2$ is $2$-occupied by Lemma \ref{lem:closest_pair}. Moreover, by Proposition \ref{prop:french_stick}, if $|v_1-v_2|\le4\sqrt{L_{n+1}}$, then the box $B(v_1,8\sqrt{L_{n+1}})$ has property ${\rm H}(\mathcal C_{\rm in},\mathcal C_{\rm out};m_{\rm in}m_{\rm out})$, and if $|v_1-v_2|>4\sqrt{L_{n+1}}$, then the event
$$\begin{aligned}
    \mathcal A':=\Big\{&\exists\ \mbox{a cluster of}\ \mathcal O(\Xi^\dagger),\ \mbox{denoted by }\mathcal C^\dagger,\ \mbox{such that }{\rm cap}\big(\mathcal C^\dagger\cap B(v_1,6\sqrt{L_{n+1}})\big)\ge c_3\\
    &\mbox{and }{\rm cap}\big(\mathcal C^\dagger\cap B(v_2,6\sqrt{L_{n+1}})\big)\ge c_3\Big\}
\end{aligned}$$
(which is well defined, since $v_1,v_2,m_{\rm in},m_{\rm out}$ are functions of $\mathcal C_{\rm in},\mathcal C_{\rm out}$) has a conditional probability lower bound
$$\mathbb P[\mathcal A'|\mathcal C_{\rm in},\mathcal C_{\rm out}]\ge e^{-CL_{n+1}^{1/2}(\log L_{n+1})^2}.$$
We record two consequences of \eqref{eq:def_m_inout}. First, since ${\rm cap}(\mathcal C_{\rm in}\cap B(y,4\sqrt{L_{n+1}}))\ge m_{\rm in}$ and ${\rm cap}(\mathcal C_{\rm out}\cap B(z,4\sqrt{L_{n+1}}))\ge m_{\rm out}$, the sites $y$ and $z$ are respectively $1$-occupied and $2$-occupied in the sense of Definition \ref{def:occupied}, whereas $(v_1,v_2)$ is a closest such pair; hence
\begin{equation}\label{eq:uv_vs_yz}
    |v_1-v_2|\le|y-z|.
\end{equation}
Second, by the monotonicity of the capacity and \eqref{eq:cap_cont}, ${\rm cap}(\mathcal C_{\rm in}\cap B(y,2\sqrt{L_{n+1}}))\le{\rm cap}(B(y,2\sqrt{L_{n+1}}))\le 8\sqrt{L_{n+1}}$, and similarly for $\mathcal C_{\rm out}$, so that for all large $n$
\begin{equation}\label{eq:m_vs_cap}
\begin{aligned}
    {\rm cap}\big(\mathcal C_{\rm in}\cap B(y,2\sqrt{L_{n+1}})\big)\le&\ e^{2(\log(4L_{n+1}))^3}\,m_{\rm in},\\
    {\rm cap}\big(\mathcal C_{\rm out}\cap B(z,2\sqrt{L_{n+1}})\big)\le&\ e^{2(\log(4L_{n+1}))^3}\,m_{\rm out}.
\end{aligned}
\end{equation}

The proof of Proposition \ref{prop:compare_I} rests on an estimate of $m_{\rm in}m_{\rm out}$ in terms of the total mass of the pivotal trajectories of diameter at most $L_n$ starting near $x$,
\begin{equation}\label{eq:def_Sigma}
    \Sigma:=\sum_{w\in B(x,8L_{n+1})\cap\mathbb Z^3}I_{w,\le n}.
\end{equation}
\begin{lemma}\label{lem:m_estimate}
    For all large $n$ and all $y,z\in x+{\rm Grid}_{4L_{n+1}}$,
    \begin{equation}\label{eq:m_goal}
        \mathbb E\big[m_{\rm in}m_{\rm out}\mathbbm 1_{\mathcal N}\big]\le e^{CL_{n+1}^{3/4}}\,\mathbb E[\Sigma].
    \end{equation}
\end{lemma}
\begin{proof}[Proof of Proposition \ref{prop:compare_I} assuming Lemma \ref{lem:m_estimate}]
    Set $A_{\rm in}:=\mathcal C_{\rm in}\cap B(y,2\sqrt{L_{n+1}})$ and $A_{\rm out}:=\mathcal C_{\rm out}\cap B(z,2\sqrt{L_{n+1}})$. By definition, on $\mathcal N$,
    $$I_{x,n+1}^{y,z}=\nu\big(\big\{\eta:\ \eta(0)\in B(x,\tfrac12),\ {\rm range}(\eta)\cap A_{\rm in}\neq\emptyset\neq{\rm range}(\eta)\cap A_{\rm out},\ L_n<{\rm D}(\eta)\le L_{n+1}\big\}\big).$$
    Every trajectory hitting both $A_{\rm in}$ and $A_{\rm out}$ with ${\rm D}(\eta)\le L_n$ is pivotal on $\mathcal N$ and starts in $B(w,\frac12)$ for some $w\in B(x,8L_{n+1})\cap\mathbb Z^3$. Hence Lemma \ref{lem:longshort} (applied with $L=L_n$ and $\rho=4\sqrt{L_{n+1}}$) and \eqref{eq:m_vs_cap} give, for all large $n$,
    \begin{equation}\label{eq:reduce_to_m}
        I_{x,n+1}^{y,z}\le Ce^{-cL_n}\,\Sigma+e^{-cL_n/2}\,m_{\rm in}m_{\rm out}\mathbbm 1_{\mathcal N}.
    \end{equation}
    Taking expectations and using \eqref{eq:m_goal} together with $L_{n+1}^{3/4}=o(L_n)$ yields the proposition.
\end{proof}

Recall that $(v_1,v_2)$ is a closest pair of sites in whose neighbouring boxes $\mathcal C_{\rm in}$ and $\mathcal C_{\rm out}$, respectively, carry the desired capacities. When $v_1$ and $v_2$ are close, i.e.\ when $|v_1-v_2|\le L_{n+1}^{3/4}$, Lemma \ref{lem:m_estimate} is a direct consequence of Lemma \ref{lem:inter_estimate}; see \eqref{eq:case1} below. When $|v_1-v_2|>L_{n+1}^{3/4}$, Lemma \ref{lem:m_estimate} is proved by adding to the configuration, at an affordable price, a trajectory which connects a cluster of $\mathcal O(\Xi^\dagger)$ to $\mathcal C_{\rm out}$ near $v_2$ and thereby creates pivotal trajectories of small diameter near $v_1$. We now define the configurations to which a trajectory is added and the trajectories to be added. Let $\varrho:=L_{n+1}^{5/8}$ and
\begin{equation}\label{eq:def_App}
\begin{aligned}
    \mathcal A'':=\ &\mathcal N\cap\big\{|v_1-v_2|>L_{n+1}^{3/4}\big\}\cap\Big\{{\rm D}(\eta)<\varrho\mbox{ for all }\eta\in\Xi^\dagger\big(B(x,8L_{n+1})\big)\Big\}\\
    &\cap\Big\{\exists\mbox{ a cluster }\mathcal C^\dagger\mbox{ of }\mathcal O(\Xi^\dagger)\mbox{ with }\min_{w\in\{v_1,v_2\}}{\rm cap}\big(\mathcal C^\dagger\cap B(w,6\sqrt{L_{n+1}})\big)\ge c_3\Big\}.
\end{aligned}
\end{equation}
For a configuration $\omega\in\mathcal A''$ we fix a cluster $\mathcal C^\dagger=\mathcal C^\dagger(\omega)$ as in \eqref{eq:def_App} by a measurable rule and set
\begin{equation}\label{eq:def_G}
\begin{aligned}
    \mathscr G(\omega):=\Big\{\eta\in\wt W^{[0,\infty)}:\ &\eta(0)\in B(v_2,\tfrac12),\ \varrho\le{\rm D}(\eta)\le4\varrho,\ {\rm range}(\eta)\cap\mathcal C_{\rm out}\cap B(v_2,6\sqrt{L_{n+1}})\neq\emptyset,\\
    &{\rm range}(\eta)\cap\mathcal C^\dagger\cap B(v_2,6\sqrt{L_{n+1}})\neq\emptyset\Big\},\\
    \mathscr G_a(\omega):=\Big\{\eta\in\mathscr G(\omega):\ &{\rm range}(\eta)\cap\mathcal C_{\rm in}=\emptyset\Big\},\qquad \mathscr G_b(\omega):=\mathscr G(\omega)\setminus\mathscr G_a(\omega).
\end{aligned}
\end{equation}
Since $4\varrho\le L_n$ for large $n$, we have $\mathscr G(\omega)\subset\Pi_{v_2,\le n}$, and the intensity measure of $\Xi_t^u$ coincides with $u\nu$ on $\mathscr G(\omega)$. The cost of adding a trajectory of $\mathscr G_a(\omega)$ is controlled by the Mecke formula, and the following deterministic lemma ensures that the added trajectory can be recovered from the resulting configuration.
\begin{lemma}\label{lem:unique_bridge}
    For every configuration $\omega'$ there is at most one $\eta\in\omega'$ such that
    \begin{equation}\label{eq:bridge}
        \omega'\setminus\eta\in\mathcal A''\qquad\mbox{and}\qquad\eta\in\mathscr G_a(\omega'\setminus\eta).
    \end{equation}
\end{lemma}
\begin{proof}
    Suppose that $\eta\neq\zeta$ both satisfy \eqref{eq:bridge}, and write $\omega:=\omega'\setminus\eta$ and $\tilde\omega:=\omega'\setminus\zeta$, with associated sites $v_1,v_2$ and $\tilde v_1,\tilde v_2$ and clusters $\mathcal C^\dagger$ and $\tilde{\mathcal C}^\dagger$. Since $\eta$ and $\zeta$ avoid $\mathcal C_{\rm in}$, the set $\mathcal C_{\rm in}$ and the threshold $m_{\rm in}$ are the same for $\omega$, $\tilde\omega$ and $\omega'$; in particular $\tilde v_1$ is $1$-occupied in $\omega$. Next, $\zeta$ meets $B(x,8L_{n+1})$ and ${\rm D}(\zeta)\ge\varrho$, so $\zeta$ is not a trajectory of $\Xi^\dagger(\omega)$ by the definition of $\mathcal A''$; as it avoids $\mathcal C_{\rm in}(\omega)$, it is contained in $\mathcal C_{\rm out}(\omega)$. Similarly, $\eta$ meets $B(x,8L_{n+1})$ and ${\rm D}(\eta)\ge\varrho$, so $\eta$ is not a trajectory of $\Xi^\dagger(\tilde\omega)$ by the definition of $\mathcal A''$ for $\tilde\omega$; in particular, $\eta$ is not a trajectory of $\tilde{\mathcal C}^\dagger$, so that all trajectories of $\tilde{\mathcal C}^\dagger$ belong to $\omega$; since $\zeta$ hits $\tilde{\mathcal C}^\dagger$, we get $\tilde{\mathcal C}^\dagger\subset\mathcal C_{\rm out}(\omega)$. By the definition of $\mathcal A''$ for $\tilde\omega$, ${\rm cap}(\mathcal C_{\rm out}(\omega)\cap B(\tilde v_1,6\sqrt{L_{n+1}}))\ge c_3$, and by subadditivity one of at most $4^3$ boxes $B(w,2\sqrt{L_{n+1}})$, $w\in x+{\rm Grid}_{4L_{n+1}}^+$, covering $B(\tilde v_1,6\sqrt{L_{n+1}})$ satisfies ${\rm cap}(\mathcal C_{\rm out}(\omega)\cap B(w,2\sqrt{L_{n+1}}))\ge c_3/64>m_{\rm out}(\omega)$. Thus $w$ is $2$-occupied in $\omega$ and $|w-\tilde v_1|\le8\sqrt{L_{n+1}}$. The minimality of $(v_1,v_2)$ now gives $|v_1-v_2|\le|\tilde v_1-w|\le8\sqrt{L_{n+1}}<L_{n+1}^{3/4}$, contradicting $\omega\in\mathcal A''$.
\end{proof}
\begin{proof}[Proof of Lemma \ref{lem:m_estimate}]
    We first treat the case $|v_1-v_2|\le L_{n+1}^{3/4}$, in which the pivotal trajectories of small diameter can be found directly. Both $\mathcal C_{\rm in}\cap B(v_1,4\sqrt{L_{n+1}})$ and $\mathcal C_{\rm out}\cap B(v_2,4\sqrt{L_{n+1}})$ have capacity at least $m_{\rm in}$, resp. $m_{\rm out}$, both sets are contained in $B(w,2L_{n+1}^{3/4})$ for every $w\in B(v_1,\frac12)$, and on $\mathcal N$ every trajectory starting in $B(v_1,\frac12)$, hitting both sets and staying in $B(w,4L_{n+1}^{3/4})$ (so that ${\rm D}(\eta)\le L_n$) is pivotal. The lower bound in Lemma \ref{lem:inter_estimate}, applied at scale $2L_{n+1}^{3/4}$, therefore gives
    \begin{equation}\label{eq:case1}
        \Sigma\ge I_{v_1,\le n}\ge m_{\rm in}m_{\rm out}\,e^{-CL_{n+1}^{3/4}}\qquad\mbox{on }\mathcal N\cap\{|v_1-v_2|\le L_{n+1}^{3/4}\}.
    \end{equation}

    In the remaining case $|v_1-v_2|>L_{n+1}^{3/4}$ we have $v_1\neq v_2$, and we first pass from $\mathcal N$ to the event $\mathcal A''$ of \eqref{eq:def_App}. By Proposition \ref{prop:french_stick} and the exponential tail of the diameter of a trajectory, on $\mathcal N\cap\{|v_1-v_2|>L_{n+1}^{3/4}\}$,
    $$\mathbb P\big[\mathcal A''\,\big|\,\mathcal C_{\rm in},\mathcal C_{\rm out}\big]\ge e^{-CL_{n+1}^{1/2}(\log L_{n+1})^2}-CL_{n+1}^3e^{-c\varrho}\ge e^{-C'L_{n+1}^{1/2}(\log L_{n+1})^2},$$
    and since $m_{\rm in},m_{\rm out},v_1,v_2$ are measurable with respect to $\mathcal C_{\rm in},\mathcal C_{\rm out}$,
    \begin{equation}\label{eq:to_App}
        \mathbb E\big[m_{\rm in}m_{\rm out}\mathbbm 1_{\mathcal N\cap\{|v_1-v_2|>L_{n+1}^{3/4}\}}\big]\le e^{C'L_{n+1}^{1/2}(\log L_{n+1})^2}\,\mathbb E\big[m_{\rm in}m_{\rm out}\mathbbm 1_{\mathcal A''}\big].
    \end{equation}

    Next we estimate the mass of the connecting trajectories \eqref{eq:def_G}. Fix $\omega\in\mathcal A''$. Since $v_2$ is $2$-occupied and ${\rm cap}(\mathcal C^\dagger\cap B(v_2,6\sqrt{L_{n+1}}))\ge c_3$, the lower bound in Lemma \ref{lem:inter_estimate} (at scale $2\varrho$) gives
    \begin{equation}\label{eq:G_lower}
        \nu(\mathscr G(\omega))\ge c_3\,m_{\rm out}\,e^{-C\varrho}.
    \end{equation}
    A trajectory $\eta\in\mathscr G_b(\omega)$ meets $\mathcal C_{\rm out}$ and also $\mathcal C_{\rm in}$ (which already contains $\partial B(0,r)$), hence is pivotal in $\omega$, so that
    \begin{equation}\label{eq:Gb}
        \nu(\mathscr G_b(\omega))\le I_{v_2,\le n}(\omega)\le\Sigma(\omega).
    \end{equation}
    If instead $\eta\in\mathscr G_a(\omega)$ and $\omega':=\omega+\delta_\eta$, then $\mathcal C_{\rm in}(\omega')=\mathcal C_{\rm in}(\omega)$, $\mathcal C_{\rm out}(\omega')\supset\mathcal C^\dagger(\omega)$ and $\omega'\in\mathcal N$; as $v_1$ is $1$-occupied and ${\rm cap}(\mathcal C^\dagger\cap B(v_1,6\sqrt{L_{n+1}}))\ge c_3$, the lower bound in Lemma \ref{lem:inter_estimate} (at scale $7\sqrt{L_{n+1}}$, with starting points in $B(v_1,\frac12)$) yields
    \begin{equation}\label{eq:Ga}
        \Sigma(\omega')\ge I_{v_1,\le n}(\omega')\ge c_3\,m_{\rm in}(\omega)\,e^{-C\sqrt{L_{n+1}}}.
    \end{equation}

    Finally we transfer \eqref{eq:Ga} to an estimate in expectation. By the Mecke formula for the Poisson point process $\Xi_t^u$, Lemma \ref{lem:unique_bridge} and \eqref{eq:Ga},
    \begin{equation}\label{eq:mecke}
        \begin{aligned}
        u\,\mathbb E\big[m_{\rm in}\,\nu(\mathscr G_a)\,\mathbbm 1_{\mathcal A''}\big]=&\ \mathbb E\Big[\sum_{\eta\in\Xi_t^u}m_{\rm in}(\Xi^u_t\setminus\eta)\,\mathbbm 1\big\{\eta\mbox{ satisfies }\eqref{eq:bridge}\mbox{ with }\omega'=\Xi^u_t\big\}\Big]\\
        \le&\ c_3^{-1}e^{C\sqrt{L_{n+1}}}\,\mathbb E[\Sigma].
        \end{aligned}
    \end{equation}
    Here, the equality is a variant of Mecke formula \cite[Theorem 4.1]{last2018lectures}, 
    $$\mathbb E[\sum_{\eta\in\Xi^u_t}f(\eta,\Xi^u_t\setminus\eta)]=\int\mathbb E[f(\eta,\Xi^u_t)]\,\mu(d\eta),$$ 
    where $\mu$ is the intensity measure of $\Xi^u_t$, used with $f(\eta,\omega):=m_{\rm in}(\omega)\mathbbm 1_{\{\omega\in\mathcal A'',\ \eta\in\mathscr G_a(\omega)\}}$ and combined with the fact that $\mu$ coincides with $u\nu$ on $\mathscr G(\omega)$. For the inequality, note that by Lemma \ref{lem:unique_bridge} the sum in the middle contains at most one non-zero term, and that for this term, \eqref{eq:Ga} applied with $\omega=\Xi^u_t\setminus\eta$ and $\omega'=\Xi^u_t$ gives $m_{\rm in}(\Xi^u_t\setminus\eta)\le c_3^{-1}e^{C\sqrt{L_{n+1}}}\Sigma(\Xi^u_t)$.

    We can now conclude. By \eqref{eq:G_lower}, then \eqref{eq:Gb} and $m_{\rm in}\le1$, and finally \eqref{eq:mecke} and $u\ge\wt u_{**}+\epsilon\ge\epsilon$, we have
    $$\begin{aligned}
        \mathbb E\big[m_{\rm in}m_{\rm out}\mathbbm 1_{\mathcal A''}\big]\le&\ c_3^{-1}e^{C\varrho}\,\mathbb E\big[m_{\rm in}\,\nu(\mathscr G)\,\mathbbm 1_{\mathcal A''}\big]\\
        =&\ c_3^{-1}e^{C\varrho}\,\mathbb E\big[m_{\rm in}\big(\nu(\mathscr G_a)+\nu(\mathscr G_b)\big)\mathbbm 1_{\mathcal A''}\big]\\
        \le&\ c_3^{-1}e^{C\varrho}\Big(\mathbb E\big[m_{\rm in}\,\nu(\mathscr G_a)\,\mathbbm 1_{\mathcal A''}\big]+\mathbb E[\Sigma]\Big)\\
        \le&\ c_3^{-1}e^{C\varrho}\Big(\epsilon^{-1}c_3^{-1}e^{C\sqrt{L_{n+1}}}+1\Big)\mathbb E[\Sigma].
    \end{aligned}$$
    Combining this with \eqref{eq:to_App}, and recalling that $\varrho=L_{n+1}^{5/8}$ dominates both $\sqrt{L_{n+1}}$ and $L_{n+1}^{1/2}(\log L_{n+1})^2$, we obtain for all large $n$
    $$\begin{aligned}
        \mathbb E\big[m_{\rm in}m_{\rm out}\mathbbm 1_{\mathcal N\cap\{|v_1-v_2|>L_{n+1}^{3/4}\}}\big]\le&\ e^{C'L_{n+1}^{1/2}(\log L_{n+1})^2}\,c_3^{-1}e^{C\varrho}\Big(\epsilon^{-1}c_3^{-1}e^{C\sqrt{L_{n+1}}}+1\Big)\mathbb E[\Sigma]\\
        \le&\ e^{C''L_{n+1}^{5/8}}\,\mathbb E[\Sigma],
    \end{aligned}$$
    which together with \eqref{eq:case1} proves \eqref{eq:m_goal}.
\end{proof}

\section{Proof of Theorem \ref{thm:sharpness}}\label{sec:sharpness}
As explained in Section \ref{subsec:strategy}, Theorem \ref{thm:sharpness} follows from Proposition \ref{prop:converge_ss} once Lemma \ref{lem:sub_sharp_trun} is established. We apply the OSSS inequality to show that for all $0<u<\wt u_*^L$, the probability that a unit box is connected to the boundary of a concentric large box in $\uptheta^u_L$ decays exponentially, which implies that $u\le\wt u_{**}^L$. Throughout this section we fix $L>0$; to lighten the notation we assume that $L\in\mathbb N$, the general case requiring only to replace $L$ by $\lceil L\rceil$ in the boxes below.

For all $u>0$, $R\in\mathbb N^*$, define
\begin{equation}\label{eq:intro_vartheta}
    \vartheta(u;R,L):=\mathbb P\left[B(0,\frac12)\connect{\uptheta_L^u}\partial B(0,R)\right].
\end{equation}
For convenience, we sometimes write $\vartheta_R$ for $\vartheta(u;R,L)$ and write $\mathcal E$ for the connection event in \eqref{eq:intro_vartheta}.

Let $K\in\mathbb N$ be a constant to be taken large. For all $x\in K^{-1}\cdot \mathbb Z^3$, write $\Theta_L^{u,x}=\Theta_L^u[B(x,(2K)^{-1})]$. Then, $\Theta_L^{u,x}, x\in{K^{-1}\cdot}\mathbb Z^3$ are mutually independent, and $\uptheta_L^u=\mathcal O(\bigcup_{x\in K^{-1}\cdot\mathbb Z^3}\Theta_L^{u,x})$ almost surely. (Recall that ``$\mathcal O$'' stands for ``occupied set''.) For all $x\in K^{-1}\cdot\mathbb Z^3$, let 
$${\rm Infl}_L^{u,x}:=\mathbb P\left[\left\{B(0,\frac12)\connect{\uptheta_L^u}\partial B(0,R)\right\}^c\cap\left\{B(0,\frac12)\connect{\overline\uptheta_L^{u,x}}\partial B(0,R)\right\}\right].$$
Here, ``${\rm Infl}$'' stands for ``influence'', and $\overline\uptheta_L^{u,x}:=\mathcal O(\bigcup_{y\neq x}\Theta_L^{u,y}\cup\overline\Theta_L^{u,x})$, where $\overline\Theta_L^{u,x}=_{\rm d}\Theta_L^{u,x}$ is independent of $\Theta_L^u$.

Arbitrarily fix a deterministic ordering of the set of vertices $K^{-1}\cdot\mathbb Z^3$. The word ``first'' appearing later in this paragraph refers to this prescribed order. We introduce the following randomized algorithm $\mathbf T$ which reveals $\mathbbm 1_{\mathcal E}$ by sampling $\Theta_{L}^{u,x}$, $x\in B(0,L+R+\frac12)\cap K^{-1}\cdot\mathbb Z^3$:
\begin{enumerate}
    \item Choose an integer $\xi$ from $\{1,2,..,R\}$ uniformly and independently of $\Theta_L^u$.
    \item Let $\mathcal C_0=\partial B(0,\xi)$. Let $i=0$.
    \item Take the first vertex $x\in B(0,L+R+\frac1{2K})\cap K^{-1}\cdot\mathbb Z^3$ such that $\Theta_L^{u,x}$ has not been sampled and $B(x,L+\frac1{2K})\cap \mathcal C_i\neq\emptyset$. End the algorithm if there exists no such $x$. Sample $\Theta_L^{u,x}$, and let $\mathcal C_{i+1}$ be the union of $\partial B(0,\xi)$ and of all the clusters of the occupied set of the trajectories sampled so far which intersect $\partial B(0,\xi)$.
    \item Increase $i$ by $1$ and return to Step 3.
\end{enumerate}

The algorithm indeed reveals $\mathbbm1_\mathcal E$. To see this, note the two following facts. First, $\mathcal E$ is equivalent to connection between $B(0,\frac12)$ and $\partial B(0,R)$ via $\mathcal O(\Theta_L^u[B(0,L+R+\frac1{2K})])$. Second, when the algorithm ends, $\mathcal C_i$ is the union of $\partial B(0,\xi)$ and of all the clusters of $\mathcal O(\Theta_L^u[B(0,R+L+\frac1{2K})])$ intersecting $\partial B(0,\xi)$: indeed, every trajectory of $\Theta^u_L$ meeting $\mathcal C_i$ starts in some $B(x,\frac1{2K})$ with $B(x,L+\frac1{2K})\cap\mathcal C_i\neq\emptyset$, hence has been sampled and is included in $\mathcal C_i$. Every cluster connecting $B(0,\frac12)$ and $\partial B(0,R)$ intersects $\partial B(0,\xi)$, so it is among the revealed ones.

Now, we introduce the OSSS inequality for truncated FBI (see \cite[Theorem 3.1]{o2005every} for the proof).
\begin{lemma}\label{lem:OSSS}
    There exists a universal constant $C>0$ such that
    \begin{equation}\label{eq:OSSS}
        {\rm Var}(\mathbbm1_{\mathcal E})\le C\sum_{x\in B(0,L+R+\frac 1{2K})\cap K^{-1}\cdot\mathbb Z^3}\rho_x\cdot{\rm Infl}_L^{u,x},
    \end{equation}
    where $\rho_x=\mathbb P[\Theta_L^{u,x}\mbox{ is sampled in }\mathbf T]$.
\end{lemma}

With the above lemma and Russo's formula (Lemma \ref{lem:russo}), we prove following differential inequality from which we derive Lemma \ref{lem:sub_sharp_trun}.
\begin{lemma}\label{lem:diff_ineq}
    There exists a constant $C=C(L)>0$ such that
    $$R\vartheta_R(1-\vartheta_R)\le Cu(1+\Sigma_R)\frac{\partial \vartheta_R}{\partial u},$$
    where $\Sigma_R:=\sum_{i=1}^R\vartheta_i$.
\end{lemma}
\begin{proof}
    Our starting point is Lemma \ref{lem:OSSS}. Noting that ${\rm Var}(\mathbbm1_{\mathcal E})=\vartheta_R(1-\vartheta_R)$, we aim to bound from above the terms on the right-hand side of \eqref{eq:OSSS}. 
    
    First, $\Theta_L^{u,x}$ is sampled only if $B(x,L+\frac1{2K})$ intersects the final $\mathcal C_i$, i.e.\ only if $B(x,L+\frac1{2K})\connect{\uptheta_L^u}\partial B(0,\xi)$ (recall that, by our convention, this includes the case $B(x,L+\frac1{2K})\cap\partial B(0,\xi)\neq\emptyset$). Since $\xi$ is uniform on $\{1,\dots,R\}$ and independent of $\Theta^u_L$,
    \begin{align*}
        \rho_x\le&\ \frac1R\sum_{i=1}^R\mathbb P\left[B(x,L+\frac1{2K})\connect{\uptheta_L^u}\partial B(0,i)\right]\\
        \le&\ \frac{2L+3}{R}+\frac1R\sum_{i:\,|i-|x|_\infty|>L+1}\mathbb P\left[B(0,L+\frac1{2})\connect{\uptheta_L^u}\partial B\left(0,\lfloor|i-|x|_\infty|\rfloor\right)\right]\\
        \le&\ \frac{2L+3}{R}+\frac4R\sum_{j=1}^R\mathbb P\left[B(0,L+\frac1{2})\connect{\uptheta_L^u}\partial B\left(0,L+j\right)\right]
        \lesssim\frac{L^2}{R}(1+\Sigma_R).
    \end{align*}
    Here, in the second step we bounded by $1$ the at most $2L+3$ terms with $|i-|x|_\infty|\le L+1$; for the other terms we used that $\partial B(0,i)$ does not meet the interior of $B(x,|i-|x|_\infty|)$, so that the connection event implies $B(x,L+\frac1{2K})\connect{\uptheta^u_L}\partial B(x,\lfloor|i-|x|_\infty|\rfloor)$, together with translation invariance and the inclusion $B(0,L+\frac1{2K})\subset B(0,L+\frac12)$. In the third step we wrote $\lfloor|i-|x|_\infty|\rfloor=L+j$, where $1\le j\le R+1$ since $|x|_\infty\le L+R+1$ and each $j$ arises from at most two indices $i$, and we bounded the term $j=R+1$ by the term $j=R$ (the connection probabilities being non-increasing in $j$). The last step follows from the following union bound, valid for $1\le j\le R$ (every cluster connecting $B(0,L+\frac12)$ to $\partial B(0,L+j)$ meets one of the boxes $B(y,\frac12)$, $y\in\partial B(0,L)\cap\mathbb Z^3$, which cover the shell $\{L-\frac12\le|z|_\infty\le L+\frac12\}$):
    $$\mathbb P\left[B(0,L+\frac1{2})\connect{\uptheta_L^u}\partial B\left(0,L+j\right)\right]\le\sum_{y\in\partial B(0,L)\cap\mathbb Z^3}\mathbb P\left[B(y,\frac12)\connect{\uptheta_L^u}\partial B(y,j)\right]\lesssim L^2\vartheta_j.$$
    
    Second, we bound ${\rm Infl}_L^{u,x}$ from above. Recall the notion of pivotal trajectory from \eqref{eq:intro_pivotal}. Throughout this proof, we use the abbreviation ${\rm Piv}_\eta={\rm Piv}_\eta(\uptheta_L^u;B(0,\frac12),\partial B(0,R))$ for any $\eta\in\wt W^{[0,\infty)}$. Note that
    \begin{align*}
        {\rm Infl}_L^{u,x}\le&\ \mathbb P\left[\left\{B(0,\frac12)\connect{\uptheta_L^u}\partial B(0,R)\right\}^c\cap\left\{B(0,\frac12)\connect{\uptheta_L^u\cup\mathcal O(\overline\Theta_L^{u,x})}\partial B(0,R)\right\}\right]\\
        \le&\ \mathbb P\left[\left\{B(0,\frac12)\connect{\uptheta_L^u}\partial B(0,R)\right\}^c\cap\left\{B(0,\frac12)\connect{\uptheta_L^u\cup\mathcal O(\overline\Theta_L^{u,x})}\partial B(0,R)\right\}\cap\left\{\left|\overline\Theta_L^{u,x}\right|=1\right\}\right]\\&+\mathbb P\left[\left|\overline\Theta_L^{u,x}\right|\ge2\right]\\
        \le&\ \mathbb P\left[\exists\ \eta\in\overline\Theta_L^{u,x}\mbox{ s.t. }{\rm Piv}_\eta\mbox{ happens}\right]+\mathbb P\left[\left|\overline\Theta_L^{u,x}\right|\ge2\right]\\
        \le&\ u\cdot\mathbb E\left[\int_{\Pi^{(K)}_{x,\le L}}\mathbbm1_{{\rm Piv}_\eta}d\nu(\eta)\right]+(uK^{-3})^2,
    \end{align*}
    where $\Pi^{(K)}_{x,\le L}:=\{\eta\in\wt W^{[0,\infty)}:\eta(0)\in B(x,\frac1{2K}),{\rm D}(\eta)\le L\}$. In the last line, we used the Markov inequality and the fact that $\left|\overline\Theta_L^{u,x}\right|$ is a Poisson random variable with parameter bounded by $uK^{-3}$. 

    Combining the above two estimates, we have
    $$\vartheta_R(1-\vartheta_R)\lesssim\frac{L^2}{R}(1+\Sigma_R)\left(u\int_{\Pi^{(K)}}\mathbb P[{\rm Piv}_\eta]d\nu(\eta)+(L+R)^3K^3\cdot(uK^{-3})^2\right),$$
    where $\Pi^{(K)}:=\{\eta\in\wt W^{[0,\infty)}:\eta(0)\in B(0,R+L+\frac1 K),{\rm D}(\eta)\le L\}$. Taking $K$ to infinity, the last inequality becomes
    $$\vartheta_R(1-\vartheta_R)\lesssim\frac{uL^2}{R}(1+\Sigma_R)\int_{\Pi}\mathbb P[{\rm Piv}_\eta]d\nu(\eta),$$
    where $\Pi:=\{\eta\in\wt W^{[0,\infty)}:\eta(0)\in B(0,R+L),{\rm D}(\eta)\le L\}$.
    Moreover, by Russo's formula (Lemma \ref{lem:russo}, applied with $\mu_1=0$, $\mu_2=\nu|_{\{{\rm D}\le L\}}$ and $\lambda=u$),
    $$\frac{\partial\vartheta_R}{\partial u}=\int_{\{{\rm D}(\eta)\le L\}}\mathbb P[{\rm Piv}_\eta]d\nu(\eta).$$
    To conclude the proof, just note that ${\mathbb P}[{\rm Piv}_\eta]=0$ whenever ${\rm D}(\eta)\le L$ and $\eta\notin\Pi$.
\end{proof}
\begin{proof}[Proof of Lemma \ref{lem:sub_sharp_trun}]
    For $u\in[0,\wt u_*^L+1]$,
    \begin{align*}
        1-\vartheta_R\ge&\ \mathbb P\big[\uptheta_L^u\cap B(0,\frac12)=\emptyset\big]\ge\mathbb P\Big[\Theta_L^u\big[B(0,L+\frac12)\big]=\emptyset\Big]\\
        \ge&\ \exp\left(-u(2L+1)^3\right)\ge\exp\left(-(\wt u_*^L+1)(2L+1)^3\right).
    \end{align*}
    Hence, by Lemma \ref{lem:diff_ineq}, there exists $c=c(L)>0$ such that
    $$\frac{\partial\vartheta_R}{\partial u}\ge\frac{cR}{1+\Sigma_R}\vartheta_R.$$
    By \cite[Lemma 2.10]{duminil2017lectures}, there exists $u_0\in[0,\wt u_*^L+1]$  such that:
    \begin{itemize}
        \item For $0\le u<u_0$, there exists $c'=c'(u,L)>0$ such that$$\vartheta_R(u;R,L)\le\exp(-c'R)$$ for all large $R$.
        \item There exists $c''=c''(L)>0$ such that for all $u\in[u_0,\wt u_*^L+1]$,
        $$\mathbb P\left[B(0,\frac12)\connect{\uptheta^u_L}\infty\right]\ge c''(u-u_0).$$
    \end{itemize}
    Apparently, $u_0=\wt u_*^L$, so for any $u<\wt u_*^L$,
    $$\mathbb P\left[B(0,\frac12)\connect{\uptheta_L^u}\partial B(0,R)\right]\le\exp(-c'R)$$
    for some $c'>0$ and all large $R$.
    By a union bound,
    $$\mathbb P\left[B(0,R)\connect{\uptheta_L^u}\partial B(0,2R)\right]\le\sum_{x\in\partial B(0,R)\cap\mathbb Z^3}\mathbb P\left[B(x,\frac12)\connect{\uptheta_L^u}\partial B(x,R)\right]\lesssim R^3e^{-c'R}\lesssim e^{-\frac12c'R}$$
    for all large $R$, yielding that $u\le \wt u_{**}^L$.
    Since $u<\wt u_*^L$ can be chosen arbitrarily, we have $\wt u_*^L\le\wt u_{**}^L$, finishing the proof.
\end{proof}
\begin{proof}[Proof of Theorem \ref{thm:sharpness}]
    Combining Proposition \ref{prop:converge_ss} and Lemma \ref{lem:sub_sharp_trun}, we have
    $$\wt u_{**}=\lim_{L\to\infty}\wt u_{**}^L=\lim_{L\to\infty}\wt u_*^L\ge \wt u_*,$$
    where the last inequality holds because $\uptheta^u_L\subset\uptheta^u$. Together with the trivial inequality $\wt u_{**}\le\wt u_*$, this proves \eqref{eq:sharpness}.
\end{proof}

\section{Proof of Theorem \ref{main_result}}\label{sec:main}
Recall from Section \ref{subsec:strategy} that Theorem \ref{main_result} reduces to Proposition \ref{prop:DtoC}, which compares the strongly subcritical thresholds of the rescaled FRI and of the (truncated) FBI. We first prove the scaling identity \eqref{eq:intro_scaling} and complete the deduction of Theorem \ref{main_result}, and then turn to Proposition \ref{prop:DtoC}.
\begin{lemma}\label{relation}
        For all $T\ge1$, let $T'=(e^{1/T}-1)^{-1}$, then we have
        \begin{equation}
            \ufr_*(3,T')=\frac{1}{6}(T'+1)n_T^{-3}\cdot u_*(T).
        \end{equation}
    \end{lemma}
    \begin{proof}
        For $u,u'>0$, note that by definition, $\mathcal X^{u,T}$ can be constructed by starting ${\rm Poi}(un_T^{-3})$ independent geometrically killed simple random walks on $\mathbb L_T^*$ with expected length $T'$ at each vertex of $\mathbb L_T^*$, while $\mathcal{FI}^{u',T'}$ can be realized by starting ${\rm Poi}(6u'/(T'+1))$ simple random walks on $\mathbb Z^3$ with the same length distribution at each vertex of $\mathbb Z^3$ (recall that the killing probability $1/(T'+1)$ equals $1-e^{-1/T}$). Thus, $\rfi^{u,T}$ has the law of $n_T^{-1}\cdot\mathcal{FI}^{u',T'}$ if we take $u'=(T'+1)n_T^{-3}\cdot u/6$. Since a deterministic spatial rescaling does not affect the existence of an unbounded cluster, the desired equation follows from the definition of the critical parameters.
    \end{proof}

\begin{proof}[Proof of Theorem \ref{main_result} assuming Proposition \ref{prop:DtoC}]
    By Propositions \ref{prop:converge_ss} and \ref{prop:DtoC}, $u_{**}(T)$ converges to $\wt u_{**}$ as $T\to\infty$. Since $u_{**}(T)=u_*(T)$ by \eqref{eq:intro_FRIsharp} and $\wt u_{**}=\wt u_*$ by Theorem \ref{thm:sharpness}, this is precisely \eqref{eq:intermediate}. By Lemma \ref{relation},
    $$(T')^{1/2}\ufr_*(3,T')=\frac16(T')^{1/2}(T'+1)n_T^{-3}\cdot u_*(T).$$
    As $T\to\infty$, we have $T'=T-\frac12+O(T^{-1})\to\infty$ and $n_T^{-3}=T^{-3/2}(1+O(T^{-1/2}))$, so that $(T')^{1/2}(T'+1)n_T^{-3}\to1$. Since $T\mapsto T'$ is an increasing bijection of $(0,\infty)$, \eqref{1.1} follows from \eqref{eq:intermediate}.
\end{proof}

The rest of this section is devoted to Proposition \ref{prop:DtoC}. In Section \ref{subsec:lower} we prove the lower bound in \eqref{eq:sandwich} by combining the coupling of Proposition \ref{prop:coupling} with the characterization of the strongly subcritical threshold given in Proposition \ref{cor:character**}. In Section \ref{subsec:upper} we prove the upper bound assuming two intermediate propositions, whose proofs are deferred to Sections \ref{sec:fattening} and \ref{sec:comparison}.
\subsection{The lower bound}\label{subsec:lower}
Fix $u\in(0,\wt u_{**})$. By Proposition \ref{cor:character**}, in order to show that $u\le u_{**}(T)$ for all large $T$, it suffices to find one large scale $L$ at which the probability that $\rfi^{u,T}$ crosses the annulus $B(0,8L)\setminus B(0,L)$ is smaller than the universal constant $c_1$ of that proposition, uniformly in all large $T$. This is the content of the following lemma.
\begin{lemma}\label{lemma 4.2}
        For every $u\in(0,\wt u_{**})$,
        \begin{equation}
            \displaystyle\liminf_{L\to\infty}\displaystyle\limsup_{T\to\infty}\mathbb{P}[B(0,L)\connect{\rfi^{u,T}}\partial B(0,8L)]=0.
        \end{equation}
    \end{lemma}
    \begin{proof}
        We first choose the scale. Write $p_R:=\mathbb P[B(0,R)\connect{\uptheta^u}\partial B(0,2R)]$ for $R\in\mathbb N^*$. Since $u<\wt u_{**}$, we have $\inf_{R}p_R=0$ by \eqref{eq:intro_thresholds}. Each $p_R$ is positive (a single trajectory of $\Theta^u$ crosses the annulus with positive probability), so the infimum is never attained and $\liminf_{R\to\infty}p_R=0$. Fix $\epsilon>0$, let $R_0\ge3$ be an integer with $p_{R_0}\le\epsilon$, and set $L:=\lceil(R_0+1)/4\rceil$, so that $L+1\le R_0\le4L-1$. We shall prove that
        \begin{equation}\label{eq:lower_goal}
            \limsup_{T\to\infty}\mathbb P[B(0,L)\connect{\rfi^{u,T}}\partial B(0,8L)]\le 3\epsilon,
        \end{equation}
        which implies the lemma since $R_0$ can be taken arbitrarily large.

        We now set up the coupling. For $r>0$, let
        $$E_2(r):=\big\{\exists\,\wt\eta_1\neq\wt\eta_2\in\Theta^u(B(0,8L+1)):\ 0<d(\wt\eta_1,\wt\eta_2)\le2r\big\},$$
        where we recall that $d(\cdot,\cdot)$ denotes the $\ell^\infty$-distance between sets. In words, on $E_2(r)^c$, any two distinct trajectories of $\Theta^u$ traversing $B(0,8L+1)$ which do not intersect are at distance larger than $2r$ from each other, so that the discretization through the coupling below cannot create additional connections.
        By the multivariate Mecke formula (see \cite[Theorem 4.4]{last2018lectures}), $\mathbb P[E_2(r)]$ is at most the expected number of ordered pairs of distinct trajectories of $\Theta^u(B(0,8L+1))$ at distance in $(0,2r]$ from each other, namely
        \begin{equation*}
            q(r):=u^2\int_{\mathbb R^3\times\mathbb R^3}\wt P^{z_1,z_2}\big[\gamma_1,\gamma_2\mbox{ both meet }B,\ 0<d(\gamma_1,\gamma_2)\le2r\big]\,dz_1\,dz_2,
        \end{equation*}
        where $B:=B(0,8L+1)$ and $\gamma_i:=W^i[0,\tau_i]$.
        As $r\downarrow0$, the integrand decreases to $0$ pointwise, and it is bounded by $\wt P^{z_1}[W\mbox{ meets }B]\,\wt P^{z_2}[W\mbox{ meets }B]$, whose integral equals ${\rm cap}_1(B)^2<\infty$ by \eqref{eq:nu_cap}; hence $q(r)\to0$ by dominated convergence, and we may fix $r\in(0,1]$ with $q(r)\le\epsilon$. Write $E_2:=E_2(r)$. We now work under the coupling $\mathcal Z^{u,T}$ of Proposition \ref{prop:coupling}, and let $E_1$ be the event in \eqref{eq:coupling_close} with $x=0$, $R=8L$ and this $r$, so that $\mathbb P[E_1^c]\le\epsilon$ for all large $T$; in particular, on $E_1$ every trajectory of $\mathcal X^{u,T}(B(0,8L))$ is within Hausdorff distance $r$ of its partner in $\Theta^u$.

        Finally, we claim that
        \begin{equation}\label{eq:transfer}
            \{B(0,L)\connect{\rfi^{u,T}}\partial B(0,8L)\}\cap E_1\cap E_2^c\subset\{B(0,L+1)\connect{\uptheta^u}\partial B(0,8L-1)\}.
        \end{equation}
        Indeed, the clusters of $\rfi^{u,T}$ are unions of ranges of trajectories, two of which lie in the same cluster if and only if they are linked by a finite chain of pairwise intersecting trajectories. Hence, on the event on the left-hand side, there is a chain $\eta_1,\dots,\eta_k$ of trajectories of $\mathcal X^{u,T}$ such that ${\rm range}(\eta_j)\cap{\rm range}(\eta_{j+1})\neq\emptyset$ for $1\le j<k$, $\eta_1$ meets $B(0,L)$ and $\eta_k$ meets $\partial B(0,8L)$. Choosing a shortest such chain, every $\eta_j$ meets $B(0,8L)$: otherwise, the trajectory preceding the first $\eta_j$ disjoint from $B(0,8L)$ would meet both $B(0,8L)$ and its complement, hence $\partial B(0,8L)$, and the chain could be shortened. On $E_1$, the $\eta_j$ have partners $\wt\eta_1,\dots,\wt\eta_k\in\Theta^u$ with $d_H(\eta_j,\wt\eta_j)\le r\le1$; in particular each $\wt\eta_j$ meets $B(0,8L+1)$, i.e.\ $\wt\eta_j\in\Theta^u(B(0,8L+1))$. Any point of ${\rm range}(\eta_j)\cap{\rm range}(\eta_{j+1})$ is within distance $r$ of both $\wt\eta_j$ and $\wt\eta_{j+1}$, so $d(\wt\eta_j,\wt\eta_{j+1})\le2r$, and on $E_2^c$ this forces ${\rm range}(\wt\eta_j)\cap{\rm range}(\wt\eta_{j+1})\neq\emptyset$ (unless $\wt\eta_j=\wt\eta_{j+1}$). Hence $\bigcup_{j}{\rm range}(\wt\eta_j)$ is a connected subset of $\uptheta^u$ which meets $B(0,L+r)$ and contains a point of $\ell^\infty$-norm at least $8L-r$; since $r\le1$, it connects $B(0,L+1)$ to $\partial B(0,8L-1)$, proving \eqref{eq:transfer}. Since $L+1\le R_0$ and $8L-1>2R_0$, a connected set as on the right-hand side of \eqref{eq:transfer} also connects $B(0,R_0)$ to $\partial B(0,2R_0)$. Combining this with \eqref{eq:transfer} and the bounds on $\mathbb P[E_1^c]$ and $\mathbb P[E_2]$, we obtain, for all large $T$,
        $$\mathbb P[B(0,L)\connect{\rfi^{u,T}}\partial B(0,8L)]\le p_{R_0}+\epsilon+\epsilon\le3\epsilon,$$
        which is \eqref{eq:lower_goal}.
    \end{proof}
\begin{proof}[Proof of the lower bound in \eqref{eq:sandwich}]
    Fix $u\in(0,\wt u_{**})$, and let $R_1=R_1(u)$ be as in Proposition \ref{cor:character**} (with $M=u$). 
    
    By Lemma \ref{lemma 4.2}, there exists $L\ge R_1$ such that $\mathbb P[B(0,L)\connect{\rfi^{u,T}}\partial B(0,8L)]<c_1$ for all large $T$. For all such $T$, Proposition \ref{cor:character**} applied to $\mathcal O^u=\rfi^{u,T}$ yields \[\inf_{R'\in\mathbb N^*}\mathbb P[B(0,R')\connect{\rfi^{u,T}}\partial B(0,2R')]=0,\] i.e., $u\le u_{**}(T)$. Hence $\liminf_{T\to\infty}u_{**}(T)\ge u$ for every $u\in(0,\wt u_{**})$, which is the lower bound in \eqref{eq:sandwich}.
\end{proof}
\subsection{The upper bound}\label{subsec:upper}
The proof of the upper bound in \eqref{eq:sandwich} consists of two steps. First, we show that slightly fattening the trajectories of the rescaled FRI (together with a truncation of their diameters, which provides the finite-range property) changes the strongly subcritical threshold only by an arbitrarily small amount. Second, we couple the truncated and fattened rescaled FRI with the truncated and fattened FBI and compare their thresholds. The two steps are implemented in the following two propositions, whose proofs are deferred to Sections \ref{sec:fattening} and \ref{sec:comparison} respectively.

Recall from Section \ref{subsec:critical} that $u_{**}^{L,\_,r}(T)=\alpha_{**}\big(\rfi^{u,T}_{L,\_,r}\big)$ is the strongly subcritical threshold of the truncated and fattened rescaled FRI, and that $\wt u_\#^{L-2,r/2}$ is the threshold above which the truncated and fattened FBI, $\uptheta^u_{L-2,r/2}$, strongly percolates.
\begin{proposition}\label{prop:fattening}
    For all $L\in\mathbb N$ and $\epsilon>0$, there exists $r=r(\epsilon,L)>0$ such that for all large $T$,
    \begin{equation}\label{5.3}
        u_{**}(T)\leq(1+\epsilon)u_{**}^{L,\_,r}(T)+\epsilon,
    \end{equation}
\end{proposition}
\begin{remark}
    We introduce the truncation in diameter to obtain the finite-range property which facilitates the comparison between thresholds for rescaled FRI with and without fattening. This technical restriction will be further illustrated in the proof.
\end{remark}
\begin{proposition}\label{prop:comparison}
    Fix $L>2,\ r\in(0,2]$ and $\epsilon>0$, then $$u_{*}^{L,\_,r}(T)\leq\widetilde{u}_{\#}^{L-2,r/2}+\epsilon$$ for all large $T$.
\end{proposition}
\begin{proof}[Proof of the upper bound in \eqref{eq:sandwich} assuming Propositions \ref{prop:fattening} and \ref{prop:comparison}]
    Fix $L>2$ and $\epsilon>0$, and let $r=r(\epsilon,L)$ be given by Proposition \ref{prop:fattening}; since $u_{**}^{L,\_,r}(T)$ is non-increasing in $r$, \eqref{5.3} remains true when $r$ is decreased, so we may assume $r\le2$. By Propositions \ref{prop:fattening} and \ref{prop:comparison}, for all large $T$,
    \begin{equation}\label{eq:many_eps}
        u_{**}(T)\le(1+\epsilon)u_{**}^{L,\_,r}(T)+\epsilon\le(1+\epsilon)u_{*}^{L,\_,r}(T)+\epsilon\le(1+\epsilon)(\wt u_\#^{L-2,r/2}+\epsilon)+\epsilon.
    \end{equation}
    Moreover, since $\uptheta^u_{L-2,r/2}\supset\uptheta^u_{L-2}$ for every $u>0$, Proposition \ref{prop:trivial_sharp} and the monotonicity of $\alpha_{**}(\cdot)$ give
    \begin{equation}\label{eq:trivial_sharp'}
        \wt u_\#^{L-2,r/2}=\wt u_{**}^{L-2,r/2}\le\wt u_{**}^{L-2}.
    \end{equation}
    Combining \eqref{eq:many_eps} and \eqref{eq:trivial_sharp'}, and letting $T\to\infty$, then $\epsilon\to0$ and finally $L\to\infty$, we get
    $$\limsup_{T\to\infty}u_{**}(T)\le \lim_{L\to\infty}\wt u_{**}^{L}.$$
    We hereby conclude the proof.
\end{proof}

\section{Proof of Proposition \ref{prop:fattening}}\label{sec:fattening}
In this section we prove Proposition \ref{prop:fattening}: fattening the trajectories of the rescaled FRI by a small $r>0$, combined with a truncation of their diameters, decreases the strongly subcritical threshold by an arbitrarily small amount. The proof uses the modifications of the rescaled FRI introduced in Section \ref{sec:prelim} and consists of four steps.

\emph{Step 1: dilution.} We first pass from $\rfi^{u,T}$ to the diluted model $\rfi^{u,T}_{(\delta,L)}$ of \eqref{eq:intro_dilute}, which only keeps the trajectories in $G_{\delta,L}(T)$. Removing trajectories can only increase the threshold, so $u_{**}(T)\le u_{**}^{(\delta,L)}(T)$. The point of the dilution is that every remaining trajectory carries capacity at least $\delta^2$ in a unit box close to each box of $\mathcal K_{\eta(0)}$ that it enters (Definition \ref{def:visible}). Consequently, whenever two clusters of the diluted model come close to each other, Lemma \ref{connection} provides a single additional trajectory connecting them at a cost bounded from below by $\kappa(\delta,L)$; this is what makes the cost of the modifications below comparable to that of adding trajectories.

\emph{Step 2: spontaneous addition of Bernoulli boxes.} We attach to the diluted model the independent Bernoulli boxes of \eqref{eq:intro_rfimod}, with a small density $p$ (Lemma \ref{add_p}). 

\emph{Step 3: fattening.} We then fatten the trajectories by $r$ (Lemma \ref{add_r}); the Bernoulli boxes serve as a resampling device in this step: we introduce the fattening at the price of decreasing the density of the Bernoulli boxes. In both steps the decrease of the threshold is controlled through Russo's formula.

\emph{Step 4: removing the auxiliary modifications.} Finally, we remove the Bernoulli boxes and the dilution. Removing the Bernoulli boxes can only increase the threshold, so that they can be dropped directly by monotonicity. The dilution is then removed by means of the stochastic domination of Lemma \ref{stochastic_domination}, at the price of a factor $1-\pi(\delta)$ in the intensity and of replacing $L$ by $L/20$; applying the argument with $20L$ in place of $L$ yields \eqref{5.3}.

Steps 2 and 3 are the content of the following two lemmas. Throughout this section, $\epsilon>0$ is fixed as in Proposition \ref{prop:fattening}, and $L\in\mathbb N$ with $L\ge100$ is a fixed auxiliary scale, chosen in terms of the scale of Proposition \ref{prop:fattening} in the proof of \eqref{5.3} below. Recall $\delta_\star$ from the proof of Lemma \ref{connection}.
\begin{lemma}\label{add_p}
    Let $\delta\in(0,\delta_\star]$, then there exists $p_0=p_0(\epsilon,\delta,L)\in(0,1)$ such that for all $p\in(0,p_0]$,
    \begin{equation}
        u_{**}^{(\delta,L)}(T)\leq u_{**}^{(\delta,L),p}(T)+\epsilon/2
    \end{equation}
    for all large $T$.
\end{lemma}

\begin{lemma}\label{add_r}
    Let $\delta\in(0,\delta_\star]$ and $p\in(0,\frac14]$, then there exists $r=r(\delta,L,p)>0$ such that
    \begin{equation}
        u_{**}^{(\delta,L),2p}(T)\leq u_{**}^{(\delta,L),p,r}(T)
    \end{equation}
    for all large $T$.
\end{lemma}

Admitting Lemmas \ref{add_p} and \ref{add_r}, we first complete the proof of \eqref{5.3}.
\begin{proof}[Proof of (\ref{5.3}) admitting Lemma \ref{add_p} and Lemma \ref{add_r}.]
    Let $L'\in\mathbb N$ be the scale of Proposition \ref{prop:fattening}, and set $L:=20\max\{L',5\}$. Note that by Lemma \ref{stochastic_domination}, we have the following stochastic domination:
    \begin{equation}
        \rfi_{(\delta,L),\_,r}^{u,T}\succeq\rfi_{L/20,\_,r}^{u(1-\pi(\delta)),T}
    \end{equation}
    for all $T>C(\delta),r>0$.
        This implies
        \begin{equation}
            u_{**}^{(\delta,L),\_,r}(T)\leq (1-\pi(\delta))^{-1}u_{**}^{L/20,\_,r}(T).
        \end{equation}
        Since $\pi(\delta)\to0$ as $\delta\downarrow0$, we can find $\delta=\delta(\epsilon)$ such that $(1-\pi(\delta))^{-1}<1+\epsilon$ for all $T>C(\delta)$. Let $p_0=p_0(\epsilon,\delta,L)$ be given by Lemma \ref{add_p}, set $p:=\frac12\min\{p_0,\frac12\}$, and let $r=r(\delta,L,p)$ be given by Lemma \ref{add_r}. Then, altogether, for all large $T$,
        \begin{equation*}
            \begin{aligned}
                u_{**}(T)&\leq u_{**}^{(\delta,L)}(T)\leq u_{**}^{(\delta,L),2p}(T)+\frac{\epsilon}{2}\leq u_{**}^{(\delta,L),p,r}(T)+\frac\epsilon2\\
                &\leq u_{**}^{(\delta,L),\_,r}(T)+\frac\epsilon2\leq(1+\epsilon)u_{**}^{L/20,\_,r}(T)+\epsilon\le(1+\epsilon)u_{**}^{L',\_,r}(T)+\epsilon,
            \end{aligned}
        \end{equation*}
    where the last step uses $L/20\ge L'$ and the monotonicity of the threshold in the truncation scale. We hereby conclude the proof.
    \end{proof}

\begin{figure}[H]
		\centering
		\IfFileExists{pivotal_box.pdf}{\includegraphics[width=0.85\textwidth]{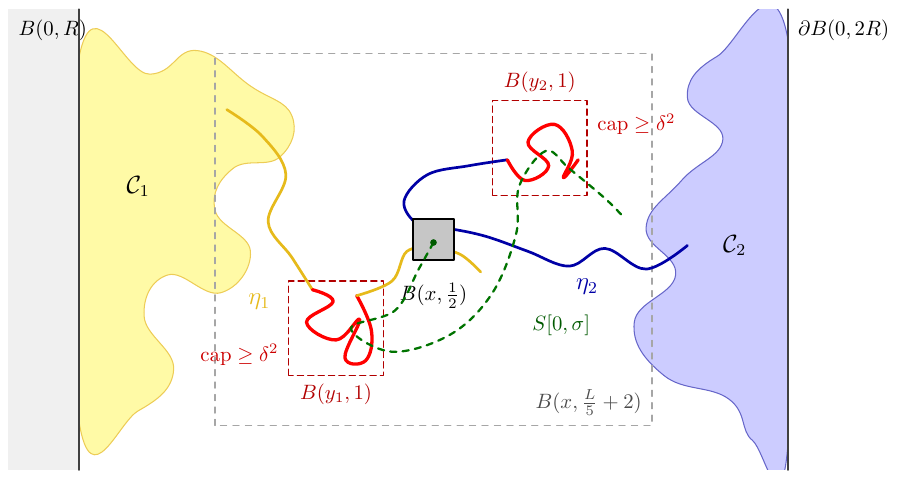}}{\fbox{\parbox{0.75\textwidth}{\centering Figure source unavailable: \texttt{pivotal_box.pdf}.}}}
		\caption{Illustration of the proof idea of Lemma \ref{add_p}. The Bernoulli box $B(x,\frac12)$ (gray) is pivotal: the rooted sets $\mathcal C_1$ and $\mathcal C_2$ attached to $B(0,R)$ and $\partial B(0,2R)$ (shaded regions) are disjoint, and they meet $B(x,\frac12)$ through the trajectories $\eta_1$ and $\eta_2$ respectively. By visibility, $\eta_i$ contains a piece (red) with capacity at least $\delta^2$ in a unit box $B(y_i,1)$ with $y_i\in B(x,\frac L5+2)$. By Lemma \ref{connection}, a trajectory $S[0,\sigma]$ started in $B(x,\frac12)$ (dashed) hits both red pieces with probability at least $\kappa(\delta,L)$, and is then pivotal.}
		\label{Fig.pivotal}
    \end{figure}

    We now turn to Lemma \ref{add_p} and first explain the idea. Suppose that the Bernoulli box $B(x,\frac12)$ is pivotal for the crossing, and consider the two rooted sets to be connected, i.e.\ the union of $B(0,R)$ (resp.\ $\partial B(0,2R)$) and of all the clusters (made of trajectories and Bernoulli boxes) intersecting it. Each of them meets $B(x,\frac12)$ either through a trajectory, or through another Bernoulli box, or directly through $B(0,R)$ (resp.\ $\partial B(0,2R)$). In the case where both contacts occur through trajectories, each of the two rooted sets contains a trajectory of the diluted model which meets $B(x,\frac12)$, and by the visibility of these trajectories each cluster has capacity at least $\delta^2$ in some unit box within distance $L/5+2$ of $x$. Similar capacity lower bounds hold trivially when the trajectories are replaced by (boundaries of) boxes. Lemma \ref{connection} then shows that a trajectory started from any point of $B(x,\frac12)$ hits both rooted sets while belonging to $G_{\delta,L}(T)$, with probability at least $\kappa(\delta,L)$; such a trajectory is pivotal when the Bernoulli box $B(x,\frac12)$ is closed (see Figure \ref{Fig.pivotal}). This bounds the probability that $B(x,\frac12)$ is pivotal by $[\kappa(1-p)]^{-1}$ times the corresponding term in the expansion of $\partial_u\psi_R$; the resulting comparison is $\partial_p\psi_R\le16\kappa^{-1}\partial_u\psi_R$ for $p\le1/2$, uniformly in $R$ (the factor $8$ accounting for the starting points shared by several closed unit boxes). Integrating this differential inequality along the segment $t\mapsto(u+\frac\epsilon2t,p(1-t))$ gives $\psi_R(u+\frac\epsilon2,0)\ge\psi_R(u,p)$ for all $R$ as soon as $p\le\min\{1/2,\epsilon\kappa/32\}$, which by \eqref{eq:intro_alpha} is the claim.
    \begin{proof}[Proof of Lemma \ref{add_p}]
        Fix $T>100$. For any $R\in\mathbb N^*$, define
        $$\psi_R(u,p;\delta,L,T)=\mathbb{P}[B(0,R)\connect{\rfi_{(\delta,L),p}^{u,T}}\partial B(0,2R)].$$
        Recall the definition of pivotal sets from \eqref{eq:intro_pivotal}. In this proof, we write
        \begin{align*}
            {\rm Piv}_A&={\rm Piv}_A\left(\rfi_{(\delta,L),p}^{u,T};B(0,R),\partial B(0,2R)\right)
        \end{align*}
        for all $A\subset\mathbb R^3$. For Bernoulli boxes, write
        $$\mathrm{Piv}^{\mathrm B}_x:=\{B(0,R)\disconnect{\omega^{\mathrm B}_{x,0}}\partial B(0,2R)\}\cap\{B(0,R)\connect{\omega^{\mathrm B}_{x,1}}\partial B(0,2R)\},$$
        where $\omega^{\mathrm B}_{x,i}$ is the current occupied configuration with the $x$-th Bernoulli box forced to state $i$, keeping all trajectories and other Bernoulli variables fixed. 
        Then, by Russo's formula (Lemma \ref{lem:russo} for the derivative in $u$, and its classical version for the Bernoulli variables $\zeta_x$ for the derivative in $p$), we have
        \begin{equation}
            \frac{\partial\psi_R}{\partial p}=\displaystyle\sum_{x\in\mathbb{Z}^3:B(x,\frac{1}{2})\cap B(0,2R)\neq\emptyset}\mathbb{P}[\mathrm{Piv}^{\mathrm B}_x]
        \end{equation}
        and
        \begin{equation}
        \begin{aligned}
                \frac{\partial\psi_R}{\partial u}
                =&\sum_{z\in\mathbb L_T^*}n_T^{-3}\cdot\mathbb{E}\Bigl[P^{z,T}\bigl[S[0,\sigma]\in G_{\delta,L}(T),\ {\rm Piv}_{S[0,\sigma]}\bigr]\Bigr]\\
                \ge&\frac18\displaystyle\sum_{\substack{x\in B(0,2R+L+1)\cap\mathbb{Z}^3\\z\in B(x,\tfrac12)\cap\mathbb L_T^*}}n_T^{-3}\cdot\mathbb{E}\Bigl[P^{z,T}\bigl[&S[0,\sigma]\in G_{\delta,L}(T),\ \\
                &{\rm Piv}_{S[0,\sigma]}\bigr]\Bigr],
        \end{aligned}
        \end{equation}
        where the inequality holds because every $z\in\mathbb L_T^*$ belongs to at most $8$ of the closed boxes $B(x,\frac12)$, $x\in\mathbb Z^3$, and the terms with $|z|>2R+L+1$ vanish.
        Denote by $\mathcal{C}_1$ and $\mathcal{C}_2$ the rooted explored sets attached to $B(0,R)$ and $\partial B(0,2R)$, respectively, in $\omega^{\mathrm B}_{x,0}$, including the deterministic roots. On the event $\mathrm{Piv}^{\mathrm B}_x$, there exist $y_1,y_2\in B(x,\frac{L}{5}+2)\cap\mathbb L_T^*$ such that ${\rm cap}^{(T)}(A_i)\ge\delta^2$ for $i=1,2$, where $A_i=\mathcal C_i\cap B(y_i,1)\cap\mathbb L_T^*$. For each $i$, if the contact occurs through a trajectory $\eta_i\in\mathcal X_{(\delta,L)}^{u,T}$, its visibility provides such a $y_i$: the contact point lies either in the tail of $\eta_i$, or in a box of $\mathcal K_{\eta_i(0)}$ together with its first entrance point, or in the central box $B(\eta_i(0),\frac L{10})$ together with the point at which the prefix first leaves it (or with the endpoint of the prefix, if it never does); in each case Definition \ref{def:visible} provides a capacity block within distance $L/5+1$ of the contact point. If the contact is through an occupied neighboring box $B(w,1/2)$, take $y_i=w$. If the contact is directly with $B(0,R)$ or $\partial B(0,2R)$, take $y_i=x$. Since $R\in\mathbb N^*$, the corresponding $A_i$ contains the lattice points of a unit face, whose rescaled capacity is bounded below uniformly in $R,x$ and all large $T$; thus the same capacity bound holds, after decreasing $\delta_\star$ if necessary.

        By Lemma \ref{connection}, for all large $T$, any $z\in B(x,\tfrac12)\cap\mathbb L_T^*$ and any configuration in $\mathrm{Piv}^{\mathrm B}_x\cap\{\zeta_x\ge p\}$,
        \begin{align*}
            &P^{z,T}[S[0,\sigma]\in G_{\delta,L}(T),\ {\rm Piv}_{S[0,\sigma]}]\\
            \geq&P^{z,T}[S[0,\sigma]\in G_{\delta,L}(T),\  S[0,\sigma]\cap A_i\neq\emptyset,i=1,2]\geq \kappa(\delta,L).
        \end{align*}
        Averaging over the configuration of $\mathcal X_{(\delta,L)}^{u,T}$ and of the Bernoulli boxes, and noting that $\mathrm{Piv}^{\mathrm B}_x$ is independent of $\zeta_x$, so that $\mathbb P[\mathrm{Piv}^{\mathrm B}_x\cap\{\zeta_x\ge p\}]=(1-p)\mathbb P[\mathrm{Piv}^{\mathrm B}_x]$, we get $$\mathbb{P}[\mathrm{Piv}^{\mathrm B}_x]\leq [\kappa(1-p)]^{-1}\mathbb{E}\Bigl[P^{z,T}\bigl[S[0,\sigma]\in G_{\delta,L}(T),\ {\rm Piv}_{S[0,\sigma]}\bigr]\Bigr],$$
        which implies, after averaging over $z\in B(x,\frac12)\cap\mathbb L_T^*$ (a set of cardinality at least $n_T^3$), summing over $x$ and using the multiplicity bound above,
        \begin{equation*}
            \frac{\partial}{\partial p}\psi_R(u,p)\leq C_1\cdot\frac{\partial}{\partial u}\psi_R(u,p),
        \end{equation*}
        where $C_1=C_1(\delta,L):=16\kappa^{-1}$, for $p\le1/2$.

        When $p\le p_0:=\min\{1/2,\epsilon/(2C_1)\}$,
        \begin{align*}
            &\frac{d}{dt}\left(\psi_R(u+\frac{1}{2}\epsilon t,p(1-t))\right)\\
            =&\frac{1}{2}\epsilon\frac{\partial}{\partial u}\psi_R(u+\frac{1}{2}\epsilon t,p(1-t))-p\frac{\partial}{\partial p}\psi_R(u+\frac{1}{2}\epsilon t,p(1-t))\ge0.
        \end{align*}
        Therefore, for all $p\le p_0$,
        $\psi_R(u+\frac{1}{2}\epsilon,0)\geq\psi_R(u,p)$
        for all $T>C(\delta,L)$, which implies
        $u_{**}^{(\delta,L)}(T)\leq u_{**}^{(\delta,L),p}(T)+\epsilon/2.$
    \end{proof}

    The proof of Lemma \ref{add_r} follows the same pattern, with two additional ingredients. First, in order to apply Russo's formula to the fattening, we interpolate between the models without and with sausages: the sausage $B(\eta,r)$ of a trajectory $\eta$ is switched on or off according to an independent Bernoulli variable attached to the unit box containing $\eta(0)$, and the parameter $q$ of these variables varies from $0$ to $1$. Second, the pivotality of the sausages attached to a box $B(x,\frac12)$ is a more delicate event than the pivotality of a Bernoulli box. Since all trajectories of the diluted model have diameter at most $L+1$, switching on these sausages only affects the connectivity of the configuration in a neighbourhood of $x$ of size of order $L$, and it can do so when two objects of the configuration (trajectories or Bernoulli boxes), or an object and a deterministic target set, are at distance at most $2r$ without intersecting. We bound its probability by the probability of the intersection of two independent events: the event $A^x_{r,u,T}$ that such a near miss occurs near $x$, whose probability tends to $0$ as $r\to0$ uniformly in $T$ (Lemma \ref{close}, where we use the intersection estimates of Lemmas \ref{lemma4.4}, \ref{lemma4.5} and \ref{lem:near_box_face}), and a coarse pivotal event stating that the whole neighbourhood $B(x,5L)$ is pivotal for the crossing, which does not depend on the configuration near $x$. The coarse pivotal event is then compared with the pivotality of single Bernoulli boxes (Lemma \ref{lem:coarse}): switching on the Bernoulli boxes of $B(x,5L)$ one at a time, the box which creates the connection is pivotal, and resampling the boxes of $B(x,5L)$ costs a factor $[p(1-p)]^{-CL^3}$ which does not depend on $r$. This gives $\partial_q\psi_R\le C(u,L,p)\,\mathbb P[A_{r,u,T}]\,\partial_p\psi_R$, and for $r$ small the constant is at most $p$, so that doubling the density of the Bernoulli boxes compensates for switching off the sausages. Note that the capacity carried by the trajectories is not used in this step; it enters only through Lemma \ref{add_p}.

    We first define the near-miss events. For $x\in\mathbb Z^3$, $r\in(0,1)$, $u>0$ and $T>100$, let
        \begin{equation*}
        \begin{aligned}
            E_{r,u,T}^x&:=\{\exists\eta_1,\eta_2\in\mathcal X^{u,T}\mbox{ s.t. } \eta_1(0),\eta_2(0)\in B(x,3L),0<d(\eta_1,\eta_2)\le2r\},\\
            F_{r,u,T}^x&:=\{\exists\eta\in\mathcal X^{u,T} \mbox{and }w\in\mathbb{Z}^3\cap B(x,4L)\mbox{ s.t. }\eta(0)\in B(x,3L),0<d(\eta,B(w,\tfrac12))\le r\}\\
            &\quad\cup\{\exists\eta\in\mathcal X^{u,T},\ f\in\mathbb F\mbox{ s.t. }\eta(0)\in B(x,3L),\ f\subset B(x,4L),\ 0<d(\eta,f)\le r\},
        \end{aligned}
        \end{equation*}
        let $A_{r,u,T}^x:=E_{r,u,T}^x\cup F_{r,u,T}^x$, and drop the superscript when $x=0$. Here $\mathbb F$ is the set of unit grid faces from \eqref{eq:faces}. The event $E_{r,u,T}^x$ accounts for near misses between two trajectories, the first event in the definition of $F_{r,u,T}^x$ for near misses between a trajectory and a Bernoulli box, and the second one for near misses between a trajectory and one of the target sets $B(0,R)$ and $\partial B(0,2R)$, which are unions of unit grid faces since $R\in\mathbb N^*$.
        \begin{lemma}\label{close}
            For any $\epsilon_0>0$ and $u_0>0$, there exists $r>0$ and $T_0\in\mathbb N$ such that
            $$\displaystyle\sup_{u<u_0,T>T_0}\mathbb{P}[A_{r,u,T}]<\epsilon_0.$$
        \end{lemma}
    \begin{proof}
        Recall that $A_{r,u,T}=E_{r,u,T}\cup F_{r,u,T}$. It suffices to show that there exists $r>0$ and $T_0\in\mathbb N$ such that
        \begin{equation}\label{6.16}
            \displaystyle\sup_{T>T_0}\mathbb{P}[E_{r,u_0,T}]<\epsilon_0/2
        \end{equation}
        and
        \begin{equation}\label{6.17}
            \displaystyle\sup_{T>T_0}\mathbb{P}[F_{r,u_0,T}]<\epsilon_0/2.
        \end{equation}
        To lighten the notation, we write $E$ for $E_{r,u_0,T}$ and $F$ for $F_{r,u_0,T}$.

        We show (\ref{6.16}) first. For $x\in B(0,3L)\cap\mathbb L_T^*$, let $m_x$ denote the number of trajectories of $\mathcal X^{u_0,T}$ starting from $x$, and let $M=\sum_{x\in B(0,3L)\cap\mathbb L_T^*}m_x$. Then by union bound,
        \begin{equation*}
            \mathbb{P}[E\big|m_x,x\in B(0,3L)\cap\mathbb L_T^*]
            \leq M(M-1)\cdot\displaystyle\sup_{y,z\in\mathbb L_T^*}P^{y,z,T}[0<d(S^1[0,\sigma_1],S^2[0,\sigma_2])\le2r],
        \end{equation*}
        Integrating on both sides yields
        \begin{equation}\label{6.18}
            \mathbb{P}[E]\leq [u_0(6L+1)^3]^2\cdot\displaystyle\sup_{y,z\in\mathbb L_T^*}P^{y,z,T}[0<d(S^1[0,\sigma_1],S^2[0,\sigma_2])\le2r],
        \end{equation}
        since $M\sim{\rm Poi}(\lambda_T)$, where $\lambda_T:=u_0n_T^{-3}|B(0,3L)\cap\mathbb L_T^*|\le u_0(6L+1)^3$, and $\mathbb E[M(M-1)]=\lambda_T^2$. By (\ref{6.18}) and Lemma \ref{lemma4.5}, there exist $r$ and $T_0$ such that $\sup_{T>T_0}\mathbb P[E]<\epsilon_0/2$.

        The inequality (\ref{6.17}) can be proved in a similar manner. There are at most $3(8L+1)^3$ unit grid faces contained in $B(0,4L)$. First, we have
        \begin{equation*}\begin{aligned}
            \mathbb{P}[F\big|m_x,x\in B(0,3L)\cap\mathbb L_T^*]&\leq M\cdot(8L+1)^3\\
            &\quad\cdot\Big(\displaystyle\sup_{y\in\mathbb L_T^*,\,w\in\mathbb Z^3}P^{y,T}[0<d(S[0,\sigma],B(w,1/2))\le r]\\
            &\qquad+3\sup_{y\in\mathbb L_T^*,\,f\in\mathbb F}P^{y,T}[0<d(S[0,\sigma],f)\le r]\Big).
        \end{aligned}\end{equation*}
        Second, by integration, we get
        \begin{align*}
            \mathbb{P}[F]\leq&\ u_0(6L+1)^3\cdot(8L+1)^3\Big(\sup_{y\in\mathbb L_T^*,\,w\in\mathbb Z^3}P^{y,T}[0<d(S[0,\sigma],B(w,1/2))\le r]\\
            &\qquad+3\sup_{y\in\mathbb L_T^*,\,f\in\mathbb F}P^{y,T}[0<d(S[0,\sigma],f)\le r]\Big).
        \end{align*}
        Thus, (\ref{6.17}) follows from Lemma \ref{lem:near_box_face}.
    \end{proof}

    We now introduce the interpolation between the models without and with sausages. Fix $\delta\in(0,\delta_\star]$ and $p\in(0,\frac14]$ as in Lemma \ref{add_r}, together with $u>0$, $T>100$ and $r\in(0,1)$; these parameters are omitted from the notation below. Let $\zeta_x^0,x\in\mathbb{Z}^3$ be i.i.d. random variables with distribution ${\rm U}(0,1)$, independent of $\mathcal X^{u,T}$ and of $(\zeta_y)_{y\in\mathbb Z^3}$, and for any $s\in[p,2p]$ and $q\in[0,1]$, define
        \begin{equation}
            \rfi_{(\delta,L),s,(r,q)}^{u,T}=\rfi_{(\delta,L),s}^{u,T}\cup\displaystyle\bigcup_{x\in\mathbb{Z}^3}\displaystyle\bigcup_{\eta\in\mathcal X_{(\delta,L)}^{u,T},\eta(0)\in B(x,\tfrac12)}(\mathbbm 1_{\zeta_x^0<q}\cdot B(\eta,r)).
        \end{equation}
        For any $R\in\mathbb N^*$, define
        \begin{equation}
            \psi_R(s,q)=\mathbb{P}[B(0,R)\connect{\rfi_{(\delta,L),s,(r,q)}^{u,T}}\partial B(0,2R)],
        \end{equation}
        Write $\mathrm{Piv}^{\mathrm B}_w$ for the Bernoulli-box coordinate pivotal event defined in the proof of Lemma \ref{add_p}, now in the configuration $\rfi_{(\delta,L),s,(r,q)}^{u,T}$.
        We next define the event that the sausages attached to a given box are pivotal. Let $$\omega^{\mathrm S}_{x,i}=\rfi_{(\delta,L),s}^{u,T}\cup\displaystyle\bigcup_{y\in\mathbb{Z}^3}\displaystyle\bigcup_{\eta\in\mathcal X_{(\delta,L)}^{u,T},\eta(0)\in B(y,\tfrac12)}\xi^{(i)}_{y}\cdot B(\eta,r)$$ for all $x\in\mathbb{Z}^3$ and $i\in\{0,1\}$, where $\xi^{(i)}_y=\mathbbm 1_{\zeta_y^0<q}$ for $y\in\mathbb{Z}^3,y\neq x$ and $\xi^{(i)}_x=i$. Note that $\omega^{\mathrm S}_{x,i}$ resembles $\rfi_{(\delta,L),s,(r,q)}^{u,T}$, except that the sausages generated by trajectories starting in $B(x,\tfrac12)$ are forced to be present or absent. Denote by $\mathrm{Piv}^{\mathrm S}_x$ the event $\{B(0,R)\disconnect{\omega^{\mathrm S}_{x,0}}\partial B(0,2R)\}\cap\{B(0,R)\connect{\omega^{\mathrm S}_{x,1}}\partial B(0,2R)\}$.

        The coarse pivotal event is defined as follows. For $x\in\mathbb Z^3$, let $\omega^-_x$ (resp.\ $\omega^+_x$) be the configuration obtained from $\rfi^{u,T}_{(\delta,L),s,(r,q)}$ by removing the trajectories starting in $B(x,3L)$ together with their sausages, and by switching off (resp.\ on) all the Bernoulli boxes $B(w,\frac12)$, $w\in B(x,5L)\cap\mathbb Z^3$, and let
        \begin{equation}\label{eq:def_coarse}
            \mathcal P_x:=\big\{B(0,R)\disconnect{\omega^-_x}\partial B(0,2R)\big\}\cap\big\{B(0,R)\connect{\omega^+_x}\partial B(0,2R)\big\}.
        \end{equation}
        Let $C_2<\infty$ be a universal constant such that $|B(x,5L)\cap\mathbb Z^3|\le C_2L^3$.
        \begin{lemma}\label{lem:coarse}
            For all $x\in\mathbb Z^3$, $s\in[p,2p]$ and $q\in[0,1]$, the events $\mathcal P_x$ and $A^x_{r,u,T}$ are independent, $\mathrm{Piv}^{\mathrm S}_x\subset\mathcal P_x\cap A^x_{r,u,T}$, and
            \begin{equation}\label{6.14}
                \mathbb P[\mathcal P_x]\le e^{u(6L+1)^3}[p(1-p)]^{-C_2L^3}\sum_{w\in B(x,5L)\cap\mathbb Z^3}\mathbb P[\mathrm{Piv}^{\mathrm B}_w].
            \end{equation}
        \end{lemma}
        \begin{proof}
            The event $\mathcal P_x$ is determined by the trajectories starting outside $B(x,3L)$, the switches of their sausages and the Bernoulli boxes outside $B(x,5L)$, whereas $A^x_{r,u,T}$ is determined by the trajectories starting in $B(x,3L)$, so the two events are independent. All the objects removed or switched off in $\omega^-_x$, as well as the sausages attached to $B(x,\frac12)$, are contained in $B(x,5L)\subset\omega^+_x$, so that $\omega^-_x\subset \omega^{\mathrm S}_{x,0}$ and $\omega^{\mathrm S}_{x,1}\subset\omega^+_x$; hence $\mathrm{Piv}^{\mathrm S}_x\subset\mathcal P_x$. A new connection created by switching on these sausages involves a near miss with another trajectory, a Bernoulli box or one of the target boundaries. Since $R\in\mathbb N^*$, both target boundaries are unions of unit grid faces, so all these cases are covered by $A^x_{r,u,T}$. Thus $\mathrm{Piv}^{\mathrm S}_x\subset\mathcal P_x\cap A^x_{r,u,T}$.

            We turn to \eqref{6.14}. Let $\mathcal G_x$ be the $\sigma$-algebra generated by the trajectories starting outside $B(x,3L)$, the switches of their sausages and the variables $\zeta_w$, $w\notin B(x,5L)$, so that $\mathcal P_x\in\mathcal G_x$. Enumerate $B(x,5L)\cap\mathbb Z^3=\{w_1,\dots,w_m\}$, and for $0\le k\le m$ let $\omega^k_x$ be the configuration obtained from $\omega^-_x$ by switching on the Bernoulli boxes $B(w_1,\frac12),\dots,B(w_k,\frac12)$, so that $\omega^0_x=\omega^-_x$ and $\omega^m_x=\omega^+_x$. On $\mathcal P_x$, let $k^*\in\{1,\dots,m\}$ be the smallest $k$ such that $B(0,R)\connect{\omega^k_x}\partial B(0,2R)$; then $B(w_{k^*},\frac12)$ is pivotal in the configuration $\omega^{k^*-1}_x$. The index $k^*$ is $\mathcal G_x$-measurable, and conditionally on $\mathcal G_x$, the event that $\rfi^{u,T}_{(\delta,L),s,(r,q)}$ coincides with $\omega^{k^*-1}_x$ (i.e.\ that no trajectory starts in $B(x,3L)$ and that the Bernoulli boxes of $B(x,5L)$ are in the prescribed states) has probability at least $e^{-u(6L+1)^3}[s(1-s)]^m\ge e^{-u(6L+1)^3}[p(1-p)]^{C_2L^3}$, where the factor $e^{-u(6L+1)^3}$ is a lower bound on the probability that no trajectory starts in $B(x,3L)$, and where we used $p\le s\le2p\le\frac12$. On this event, $\mathrm{Piv}^{\mathrm B}_{w_{k^*}}$ occurs, and \eqref{6.14} follows.
        \end{proof}

    \begin{proof}[Proof of Lemma \ref{add_r}]
        By Russo's formula,
        \begin{align*}
            \frac{\partial}{\partial q}\psi_R(s,q)&=\displaystyle\sum_{x\in \mathbb{Z}^3}\mathbb{P}[\mathrm{Piv}^{\mathrm S}_x]\qquad\mbox{and}\\
            \frac{\partial}{\partial s}\psi_R(s,q)&=\sum_{w\in\mathbb Z^3:\,B(w,\frac12)\cap B(0,2R)\neq\emptyset}\mathbb P[\mathrm{Piv}^{\mathrm B}_w].
        \end{align*}
        \begin{equation}\label{6.13}
        \begin{aligned}
            \mathbb{P}[\mathrm{Piv}^{\mathrm S}_x]&\leq\mathbb{P}[\mathcal P_x\cap A_{r,u,T}^x]=\mathbb{P}[A_{r,u,T}]\cdot\mathbb{P}[\mathcal P_x]\\
            &\le e^{u(6L+1)^3}[p(1-p)]^{-C_2L^3}\,\mathbb{P}[A_{r,u,T}]\sum_{w\in B(x,5L)\cap\mathbb Z^3}\mathbb P[\mathrm{Piv}^{\mathrm B}_w].
        \end{aligned}
        \end{equation}
        Summing over $x$, and noting that each $w$ belongs to $B(x,5L)$ for at most $C_2L^3$ different $x$, we get
        \begin{equation}\label{6.15}
            \frac{\partial}{\partial q}\psi_R(s,q)\leq C_3\,\mathbb P[A_{r,u,T}]\cdot\frac{\partial}{\partial s}\psi_R(s,q),
        \end{equation}
        where $C_3=C_3(u,L,p):=C_2L^3e^{u(6L+1)^3}[p(1-p)]^{-C_2L^3}$.

        Let $u_0:=\sup_{T>T_1}u_{**}^{(\delta,L),p}(T)+10$, which is finite for $T_1$ large (depending on $\delta$ and $L$), since $u_{**}^{(\delta,L),p}(T)\le u_{**}^{(\delta,L)}(T)\le(1-\pi(\delta))^{-1}u_{**}^{L/20}(T)$ by monotonicity and Lemma \ref{stochastic_domination}, and the last quantity is bounded for large $T$ by Proposition \ref{prop:nontrivial}(ii) with $r=0$. Let $r=r(\delta,L,p)$ and $T_0\ge T_1$ be given by Lemma \ref{close} with $\epsilon_0:=p/C_3(u_0,L,p)$, so that $C_3\mathbb P[A_{r,u,T}]\le p$ for all $u\le u_0$ and $T>T_0$. Then, for all $u\le u_0$, $T>T_0$ and $t\in[0,1]$, by \eqref{6.15},
        $$\frac{d}{dt}\psi_R\big(p(1+t),1-t\big)=p\,\frac{\partial\psi_R}{\partial s}\big(p(1+t),1-t\big)-\frac{\partial\psi_R}{\partial q}\big(p(1+t),1-t\big)\ge0,$$
        so that $\psi_R(2p,0)\ge\psi_R(p,1)$ for all $R$. In other words, for all $u\le u_0$ the crossing probabilities of $\rfi^{u,T}_{(\delta,L),2p}$ dominate those of $\rfi^{u,T}_{(\delta,L),p,r}$, which by \eqref{eq:intro_alpha} implies $u_{**}^{(\delta,L),2p}(T)\le u_{**}^{(\delta,L),p,r}(T)$ (recall that $u_{**}^{(\delta,L),p,r}(T)\le u_0-10$).
    \end{proof}

\section{Proof of Proposition \ref{prop:comparison}}\label{sec:comparison}
We present the proof of Proposition \ref{prop:comparison} in this section. Roughly speaking, we use Proposition \ref{prop:coupling} to show that in boxes, the (truncated) rescaled FRI with fattened paths dominates the (truncated) FBI with fattened paths with probability close to $1$. Then, a renormalization argument similar to \cite{rath2013effect} (see also \cite{grimmett1990supercritical}) yields the proposition.

More precisely, we divide the space $\mathbb R^3$ into boxes of size $L_0$, fix $u=\wt u_\#^{L-2,r/2}+\epsilon$, and call a box good if the truncated and fattened FBI $\uptheta^u_{L-2,r/2}$ has a crossing cluster in it, satisfies the local uniqueness property of \eqref{eq:e/u}, and is well approximated in it by the coupled rescaled FRI. We show that a box is good with high probability when $T$ is large, and prove the existence of an infinite cluster of $\uptheta^u_{L-2,r/2}$ within the union of good boxes using the local uniqueness property of $\uptheta^u_{L-2,r/2}$. The supercriticality of $\rfi^{u,T}_{L,\_,r}$ then follows since it contains $\uptheta^u_{L-2,r/2}$ on good boxes.

Recall ${\rm Exist}_x(\cdot,\cdot)$ and ${\rm Unique}_x(\cdot,\cdot)$ from \eqref{eq:e/u}, and the pair process $\mathcal Z^{u,T}$ of Proposition \ref{prop:coupling}. Throughout this section we fix $L>2$, $r\in(0,2]$ and $\epsilon>0$, set $u:=\wt u_\#^{L-2,r/2}+\epsilon$ (which is finite by Propositions \ref{prop:trivial_sharp} and \ref{prop:nontrivial}), and write $\mathcal Z:=\mathcal Z^{u,T}$,
\begin{equation}\label{eq:def_II'}
    \mathcal I:=\uptheta^u_{L-2,r/2}=\bigcup_{\wt\eta\in\Theta^u_{L-2}}B\big(\wt\eta,\tfrac r2\big),\qquad\mathcal I':=\rfi^{u,T}_{L,\_,r}=\bigcup_{\eta\in\mathcal X^{u,T}_L}B(\eta,r),
\end{equation}
where $\Theta^u$ and $\mathcal X^{u,T}$ are the two marginals of $\mathcal Z$. Without loss of generality, we assume that $L_0$ is even.

For any $x\in\mathbb L_0$, we introduce a series of events:
    \begin{align*}
        \mathsf A_{0,x}:=&{\rm Exist}_{x+\frac{L_0}2\cdot\vec1}\left(\frac{L_0}2,\mathcal I\right),\\
        \mathsf B_{0,x}:=&{\rm Unique}_{x+L_0\cdot\vec1}\left(L_0,\mathcal I\right),\\
        \mathsf D_{0,x}:=&\Big\{d_H(\eta,\wt\eta)\le\frac r2\mbox{ for every }(\wt\eta,\eta)\in\mathcal Z\mbox{ with }{\rm range}(\wt\eta)\cap B(x+L_0\cdot\vec1,2L_0+1)\neq\emptyset\Big\}.
    \end{align*}
    In words, $\mathsf D_{0,x}$ requires that every trajectory of $\Theta^u$ coming within distance $1$ of the box $B(x+L_0\cdot\vec1,2L_0)=x+[-L_0,3L_0]^3$ be well approximated by its partner. All three events are local events of $\mathcal Z$ in the sense of Section \ref{subsec:decouple}, since $\mathcal I\cap B(x+L_0\cdot\vec1,2L_0)$ is determined by the trajectories of $\Theta^u$ meeting $B(x+L_0\cdot\vec1,2L_0+1)\subset B(x,10L_0)$.

    Let $\overline{\mathsf A}_{0,x}=\mathsf A_{0,x}^c$ and define $\overline{\mathsf B}_{0,x}$ and $\overline{\mathsf D}_{0,x}$ similarly, which are called the $0$-bad events.
    Recall the scales $L_n$, the lattices $\mathbb L_n$ and the constant $\ell$ from Section \ref{subsec:notation}. Now we recursively define the $n$-bad events for arbitrary $n\in\mathbb N^*$ by
    \begin{equation*}
        \overline{\mathsf E}_{n,x}:=\displaystyle\bigcup_{x_1,x_2\in\mathbb L_{n-1}\cap B(x,5L_n),\ |x_1-x_2|>L_n/\ell}\overline{\mathsf E}_{n-1,x_1}\cap\overline{\mathsf E}_{n-1,x_2},
    \end{equation*}
    where $\mathsf E$ represents $\mathsf A,\mathsf B$ or $\mathsf D$. Let $\mathsf F_{n,x}=\overline{\mathsf A}_{n,x}\cup\overline{\mathsf B}_{n,x}\cup\overline{\mathsf D}_{n,x}$, and say that $x$ is $n$-bad if $\mathsf F_{n,x}$ happens, and $n$-good otherwise. We have the following estimate on the $n$-bad event $\mathsf F_{n,x}$.
    \begin{lemma}\label{decoupling}
        For any $l_0>100\ell$, $L_0>C_4=C_4(u,l_0,L,r)$, $T>C_5=C_5(u,l_0,L_0,r)$ and any $n\in\mathbb N$, $x\in\mathbb L_n$,
        \begin{equation}\label{3.6}
            \mathbb{P}[\mathsf F_{n,x}]\leq3\cdot2^{-2^n}.
        \end{equation}
    \end{lemma}
    \begin{proof}
        It suffices to prove
        \begin{equation}
            \max\{\mathbb{P}[\overline{\mathsf A}_{n,0}],\mathbb{P}[\overline{\mathsf B}_{n,0}],\mathbb{P}[\overline{\mathsf D}_{n,0}]\}\leq 2^{-2^n}.
        \end{equation}
        By Proposition \ref{prop:decouple} applied to the pair process $\mathcal Z$, there exists $C_6(u)>0$ such that for all $L_0>C_6, n\in\mathbb{N}, x\in\mathbb{L}_n, \mathcal{T}\in\Lambda_{x,n}$, $\overline{\mathsf A}_{\mathcal{T}}:=\bigcap_{(0,y)\in\mathcal{T}}\overline{\mathsf A}_{0,y}$ satisfies
        \begin{equation}
            \mathbb{P}[\overline{\mathsf A}_{\mathcal{T}}]\leq(\mathbb{P}[{\overline{\mathsf A}_{0,0}}]+2e^{-L_0/16})^{2^n}.
        \end{equation}
        Noting that $\overline{\mathsf A}_{n,x}\subset\bigcup_{\mathcal{T}\in\Lambda_{x,n}}\overline{\mathsf A}_{\mathcal{T}}$ and that $|\Lambda_{x,n}|\le(11l_0)^{6(2^n-1)}$ (each of the $2^n-1$ internal vertices of a tree in $\Lambda_{x,n}$ has at most $(11l_0)^6$ possible pairs of offspring), we could establish the conclusion of the lemma by union bound once we have shown
        \begin{equation}\label{eq:seed}
            (11l_0)^6(\mathbb{P}[\overline{\mathsf A}_{0,0}]+2e^{-L_0/16})\leq\frac{1}{2},
        \end{equation}
        which holds for large enough $L_0$ since, by translation invariance, $\mathbb P[\overline{\mathsf A}_{0,0}]=1-\mathbb P[{\rm Exist}_0(L_0/2,\mathcal I)]$, and $\mathcal I$ strongly percolates because $u>\wt u_\#^{L-2,r/2}=\alpha_\#(\mathcal I)$.
        For $\overline{\mathsf B}_{n,x}$ and $\overline{\mathsf D}_{n,x}$, decoupling inequalities also apply, and it remains to verify the analogue of \eqref{eq:seed}. For $\overline{\mathsf B}_{0,0}$ this follows as above, with ${\rm Unique}_0(L_0,\mathcal I)$ in place of ${\rm Exist}_0(L_0/2,\mathcal I)$. For $\overline{\mathsf D}_{0,0}$, note that $\mathsf D_{0,0}$ contains the event in \eqref{eq:coupling_close} with $x=L_0\cdot\vec1$, $R=2L_0+1$ and $r/2$ in place of $r$, so that $\mathbb P[\overline{\mathsf D}_{0,0}]\le(11l_0)^{-6}/4$ for all $T>C_5(u,l_0,L_0,r)$ by Proposition \ref{prop:coupling}, which suffices for large $L_0$.
    \end{proof}

    We reduce Proposition \ref{prop:comparison} to the supercriticality of $\mathcal I'$. In fact, this is implied by the existence of an infinite nearest-neighbor path of $0$-good vertices in $\mathbb{L}_0$.
    \begin{lemma}\label{continuum2}
        $\mathcal I'$ percolates if there exists an unbounded nearest-neighbor path of $0$-good vertices.
    \end{lemma}

    \begin{proof}[Proof of Lemma \ref{continuum2}.]
        We first show that for every $x\in\mathbb L_0$,
        \begin{equation}\label{eq:transfer_box}
            \mathsf D_{0,x}\subset\big\{\mathcal I\cap B(x+L_0\cdot\vec1,2L_0)\subset\mathcal I'\big\}.
        \end{equation}
        Let $p\in\mathcal I\cap B(x+L_0\cdot\vec1,2L_0)$. By \eqref{eq:def_II'}, there are $\wt\eta\in\Theta^u$ with ${\rm D}(\wt\eta)\le L-2$ and $q\in{\rm range}(\wt\eta)$ with $|p-q|\le r/2\le1$; in particular ${\rm range}(\wt\eta)$ meets $B(x+L_0\cdot\vec1,2L_0+1)$, so on $\mathsf D_{0,x}$ the partner $\eta$ of $\wt\eta$ satisfies $d_H(\eta,\wt\eta)\le r/2$. By the definition of the coupling, $|\eta(0)-\wt\eta(0)|\le(2n_T)^{-1}\le r/2$ for all sufficiently large $T$. Consequently $d(p,{\rm range}(\eta))\le|p-q|+d(q,{\rm range}(\eta))\le r$, i.e.\ $p\in B(\eta,r)$, and
        $$
            {\rm range}(\eta)\subset B\big({\rm range}(\wt\eta),\tfrac r2\big)\subset B\big(\wt\eta(0),L-2+\tfrac r2\big)\subset B\big(\eta(0),L-2+r\big)\subset B(\eta(0),L),
        $$
        so that ${\rm D}(\eta)\le L$, i.e.\ $\eta\in\mathcal X^{u,T}_L$ and $p\in B(\eta,r)\subset\mathcal I'$. This proves \eqref{eq:transfer_box}.

        Let $x,y\in\mathbb{L}_0$ be nearest neighbors and both $0$-good. Assume that $y\in x+[0,2L_0]^3$, then $y+[0,L_0]^3\subset x+[0,2L_0]^3$.
        By the definition of $\mathsf A_{0,x}$ (resp.\ $\mathsf A_{0,y}$), there exists a connected subset of $\mathcal I\cap(x+[0,L_0]^3)$, denoted by $\mathcal{C}_x$ (resp.\ of $\mathcal I\cap(y+[0,L_0]^3)$, denoted by $\mathcal{C}_y$), with diameter at least $\frac{L_0}{10}$; by the definition of $\mathsf B_{0,x}$, $\mathcal{C}_x$ and $\mathcal{C}_y$ are connected in $\mathcal I\cap B(x+L_0\cdot\vec1,2L_0)$; moreover, by \eqref{eq:transfer_box}, $\mathcal{C}_x,\mathcal{C}_y\subset\mathcal I'$ and they are in the same cluster of $\mathcal I'$.

        Take $\bar{x}\in\mathcal{C}_x$ and $\bar{y}\in\mathcal{C}_y$, then $\bar{x}$ and $\bar{y}$ are connected in $\mathcal I'$. Assume that $(x_j)_{j\ge0}$ is an infinite path of $0$-good vertices, then we can likewise define $\mathcal{C}_{x_j}$ and $\bar x_j$,$j=0,1,...$, such that $\bar x_j$ and $\bar x_{j+1}$ are connected in $\mathcal I'$. Then, $\bar x_j,j=0,1,..$ are all in a same cluster of $\mathcal I'$ whose diameter is infinite, which implies that $\mathcal I'$ percolates.
        \end{proof}

    In the remainder of this section, we aim to derive a lower bound on the probability of an infinite $0$-good path; this is achieved by restricting to a two-dimensional slice and using planar duality. Fix $l_0>100\ell$, $L_0>C_4$ and $T>C_5$ such that (\ref{3.6}) holds. For $x\in\mathbb{L}_0$ and $M<N$ which are divisible by $L_0$, let $H(x,M,N)$ denote the event that $B(x,M)$ is connected to $\partial B(x,N)$ by a *-path of 0-bad vertices in $\mathbb{L}_0$. Moreover, for any $K\in\mathbb N^*$, let $H_2(K)$ be the event that there is a $*$-circuit of $0$-bad vertices inside the plane $\mathbb L_0\cap(\mathbb Z^2\times\{0\})$ surrounding the square $[0,KL_0)^2\times\{0\}$.

    \begin{lemma}\label{continuum1}
        There exists $K\in\mathbb N^*$ such that
        $$\mathbb P[H_2(K)]<\frac12.$$
    \end{lemma}
    \begin{proof}
        We claim that
        \begin{equation}\label{3.12}
            H(0,L_n,2L_n)\subset\displaystyle\bigcup_{x\in\{-2L_n,-L_n,0,L_n\}^3}\mathsf F_{n,x}.
        \end{equation}
        Assuming (\ref{3.12}), we have
        $$\mathbb P[H(0,0,2L_n)]\le\mathbb P[H(0,L_n,2L_n)]\le 4^3\mathbb P[\mathsf F_{n,0}]\le C\cdot 2^{-2^n}$$
        by Lemma \ref{decoupling}. Since $H(0,0,NL_0)\subset H(0,0,2L_n)$ for the largest $n$ such that $2L_n\le NL_0$ (if such an $n$ exists), and since $L_n=L_0l_0^n$, we obtain that for some $\gamma>0$,
        \begin{equation}
            \mathbb P[H(0,0,NL_0)]\leq Ce^{-N^\gamma}
        \end{equation}
        holds for all $N\in\mathbb N^*$.
        The conclusion then follows from
        $$\begin{aligned}
            \mathbb P[H_2(K)]\le&\sum_{N=K}^\infty\mathbb P[\exists\mbox{*-circuit of }0\mbox{-bad vertices around }[0,KL_0)^2\times\{0\}\mbox{ containing}(0,NL_0,0)]\\
            \le&\sum_{N=K}^\infty\mathbb P[H(0,0,NL_0)].
        \end{aligned}$$
        We now prove (\ref{3.12}) by induction.

        The statement is trivial for $n=0$. For $n>0$, assume that the statement is true for $n-1$, then we will show that it is true for $n$.

        Suppose $H(0,L_n,2L_n)$ occurs and all the vertices in $\{-2L_n,-L_n,0,L_n\}^3$ are n-good. By the definition of n-goodness, all the (n-1)-bad vertices in $B(0,2L_n-1)$ are contained in at most $3\cdot4^3$ boxes of size $\lceil L_n/\ell\rceil$ which we denote by $B(z_i,\lceil L_n/\ell\rceil),i=1,2,...,m,m\leq3\cdot4^3$.

        On the other hand, let $k=\lfloor l_0/5\rfloor-1$, then on the event $H(0,L_n,2L_n)$, there exists $y_i\in\mathbb{L}_{n-1}\cap\partial B(0,L_n+5L_{n-1}i)$ for all $i\in\{0,...,k\}$ such that $H(y_i,L_{n-1},2L_{n-1})$ occurs, since any *-path of 0-bad vertices from $B(0,L_n)$ to $\partial B(0,2L_n)$ crosses $\partial B(0,L_n+5L_{n-1}i)$ for all $i$'s. By our assumption, there is an (n-1)-bad vertex in $B(y_i,2L_{n-1})$ for all $i\in\{0,...,k\}$.

        Put $a=\lceil L_n/\ell\rceil$. The boxes $B(z_j,a+2L_{n-1})$, $j=1,2,...,m$, contain at most $$3\cdot4^3\left(\left\lfloor\frac{2a+4L_{n-1}}{5L_{n-1}}\right\rfloor+1\right)<k$$ vertices in $\{y_i:0\leq i\leq k\}$, since $l_0>100\ell$ and $\ell=640$. Thus there is some $i_0$ such that $$y_{i_0}\in\left(\displaystyle\bigcup_{j=1}^m B(z_j,a+2L_{n-1})\right)^c,$$ and hence $B(y_{i_0},2L_{n-1})\cap B(z_j,\lceil L_n/\ell\rceil)=\emptyset$ for all $j\in\{1,2,...,m\}$. Thus there exists an (n-1)-bad vertex outside the boxes $B(z_j,\lceil L_n/\ell\rceil),j=1,...,m$, which leads to a contradiction.
    \end{proof}

    We are now in a position to prove Proposition \ref{prop:comparison}.

    \begin{proof}[Proof of Proposition \ref{prop:comparison}.]
        Choose $K\in\mathbb N^*$ such that Lemma \ref{continuum1} holds. Note that on $H_2(K)^c$, by planar duality, there exists an unbounded nearest-neighbor path of 0-good vertices in $\mathbb{L}_0\cap(\mathbb{Z}^2\times\{0\})$, which yields the percolation of $\mathcal I'=\rfi^{u,T}_{L,\_,r}$ by Lemma \ref{continuum2}. Thus, for all $T>C_5$, we have $\mathbb P[\rfi^{u,T}_{L,\_,r}\mbox{ percolates}]\ge\mathbb P[H_2(K)^c]\ge\frac12>0$ by Lemma \ref{continuum1}, i.e.\ $u\ge u_*^{L,\_,r}(T)$, which is the claim of Proposition \ref{prop:comparison}.
    \end{proof}

\section*{Acknowledgments} X.L. wishes to thank Pierre-Fran\c{c}ois Rodriguez for inspiring discussions. \yb{Y.B. is supported by the Cambridge Trust.} X.L.\ is supported by  Beijing Natural Science Foundation (JQ26001), 
National Key R\&D Program of China (No.~2021YFA1002700) and NSFC-12631006. Y.Z.\ is supported by NSFC-12271010, and the Fundamental Research Funds for the Central Universities and the Research Funds of Renmin University of China 24XNKJ06.

\section*{Use of AI tools}
The authors used the large language models \yb{Claude Fable~5.1 and Claude Opus~5.5 (Anthropic) and GPT-5.6 Sol, GPT-6 Astra and GPT-6.1 Sol (OpenAI, accessed via ChatGPT)} to polish the writing of this paper and to check details of some arguments. The core ideas and the technical proofs of the paper were completed by the authors in November 2025. The authors have checked all the resulting text and take full responsibility for the content of the paper.

\appendix

\section{Proof of Proposition \ref{cor:polycost}}\label{app:polycost}
\begin{proof}
We adapt the reflection and FKG argument of \cite[Lemma 6.1]{cerf2015lower}, using an independent sprinkling to join arms meeting the same unit box. Fix $M,\epsilon$ and $u\in[\wt u_{**}+\epsilon,M]$, and put $s:=\min\{\epsilon/2,1/2\}$. Recall the function $\pi$ from the proof of Lemma \ref{connection}, and choose $\delta=\delta(\epsilon)\in(0,\delta_\star]$ so small that
\[
    (\wt u_{**}+\epsilon/2)(1-\pi(\delta))\ge\wt u_{**}+\epsilon/4.
\]
Set $\ell_R:=a\log R$, where $a$ is a sufficiently large universal constant to be fixed below, and write
\[
    \Theta^u=\Theta^{u-s}\cup\Theta^s,
    \qquad \mathcal O_0:=\uptheta^{u-s}_{(\delta,\ell_R)},
\]
with the two clouds independent. For large $R$, the trajectories of the first cloud used below, as well as the sprinkling trajectories, belong to $\Theta^u_{(\delta,(\log R)^2)}$.

The exponential tail of the diameter of killed Brownian motion, together with \eqref{eq:far_hit}, gives, uniformly in $v\le M$,
\begin{equation}\label{eq:app_poly_truncation}
    \mathbb P\big[\exists\eta\in\Theta^v(B(0,2R)):
        {\rm D}(\eta)>\ell_R/10\big]\le CMR^3e^{-c\ell_R}.
\end{equation}
Indeed, one integrates the diameter tail over starting points in $B(0,2R+\ell_R)$ and the far-start bound over its complement. Choose $a$ so that $ca>4$. By \eqref{eq:SD_c}, $\mathcal O_0\succeq\uptheta^{v}_{\ell_R/10}$ with $v=(u-s)(1-\pi(\delta))\in[\wt u_{**}+\epsilon/4,M]$. Proposition \ref{cor:character**} and \eqref{eq:app_poly_truncation} therefore imply, for all sufficiently large $R$ and all integers $m\in[m_0,R/4]$, where $m_0=m_0(M)$,
\begin{equation}\label{eq:app_poly_crossing}
    \mathbb P\big[B(0,m)\connect{\mathcal O_0}\partial B(0,8m)\big]\ge c_1/2.
\end{equation}

Let $n_0:=7m_0+7$ and $n\in[n_0,R/8]$, allowing $n$ to be nonintegral. Take $m=\lceil n/7\rceil$. Covering $B(0,m)$ by at most $Cm^3$ unit boxes and using translation invariance in \eqref{eq:app_poly_crossing}, we obtain
\begin{equation}\label{eq:app_poly_one_arm}
    \mathbb P\big[B(0,\tfrac12)
        \connect{\mathcal O_0\cap B(0,n)}\partial B(0,n)\big]\ge cn^{-3}.
\end{equation}
To see this, a crossing starting in $B(z,1/2)$ with $z\in B(0,m)\cap\mathbb Z^3$ reaches distance at least $7m\ge n$ from $z$. Following a path in this crossing cluster from $B(z,\frac12)$ and stopping it at its first exit from $B(z,n)$, we see that $B(z,\frac12)$ is connected to $\partial B(z,n)$ in $\mathcal O_0\cap B(z,n)$ (restricting to $B(z,n)$ only removes the part of the path after this exit time). A translation by $-z$ then gives the desired lower bound, by translation invariance and a union bound over $z$. Cover $\partial B(0,n)$ by at most $Cn^2$ unit boxes centered on the boundary. Hence some $w\in\partial B(0,n)$ satisfies
\begin{equation}\label{eq:app_poly_selected_arm}
    \mathbb P[E_{n,w}]\ge cn^{-5},
    \qquad E_{n,w}:=\big\{B(0,\tfrac12)
        \connect{\mathcal O_0\cap B(0,n)}B(w,\tfrac12)\big\}.
\end{equation}
By coordinate symmetry we may take the first coordinate of $w$, $w_1$, to be $n$. Reflection in $\{z_1=n\}$ sends $0$ to $2ne_1$ and fixes $B(w,1/2)$. The FKG inequality thus gives a probability at least $cn^{-10}$ for two arms, one from each of $B(0,1/2)$ and $B(2ne_1,1/2)$, meeting $B(w,1/2)$ and lying respectively in $B(0,n)$ and $B(2ne_1,n)$. The same construction applies in every coordinate direction.

Join $x$ to $y$ by the three coordinate segments and subdivide each into at most eight pieces of length at most $R/4$. Apply the preceding construction to each piece of length $2n\ge2n_0$. For a shorter piece, require a single visible trajectory to visit its two endpoint boxes; by Lemma \ref{lem:inter_estimate}, this has probability bounded below by $c(M,\epsilon)>0$, with its trace confined to a box of radius $C(n_0+1)$ around an endpoint. For large $R$ this trajectory also has prefix diameter at most $\ell_R$. In total there are at most $48$ arm events, each of probability at least $c(M,\epsilon)R^{-5}$. By FKG, their intersection, denoted by $E$, satisfies
\begin{equation}\label{eq:app_poly_arms}
    \mathbb P[E]\ge c(M,\epsilon)R^{-240}.
\end{equation}
On $E$, choose measurably finite chains of trajectories realizing the arms and retain their full traces. Since a $(\delta,\ell_R)$-visible trajectory has diameter at most $2\ell_R+2$, these traces lie in $B(0,3R/2)$ for large $R$. Consecutive arms meet a common unit box, but need not intersect each other. So we now use the extra sprinkling to connect them.

Condition on $\Theta^{u-s}$ and consider such a junction box $B(w,1/2)$. From each of its two arms choose a trajectory meeting this box and let $K_1,K_2$ be their terminal segments of duration $\delta$. Visibility gives
\[
    K_j\subset B(w,2\ell_R+3),
    \qquad {\rm cap}(K_j)\ge\delta^2,\qquad j=1,2.
\]
By Lemma \ref{lem:inter_estimate}(ii), with a fixed value of its parameter, the probability that a killed Brownian motion starting in $B(w,1/2)$ visits both $K_1,K_2$ while staying in $B(w,C_0\ell_R)$ is bounded from below by $c\delta^4e^{-C\ell_R}$, for universal $C_0,C$. Append a Brownian segment of duration $\delta$ having diameter at most $1$ and capacity at least $\delta^2$. By \eqref{eq:scalar_tail_retention} its probability is at least $1/2$; the exponential killing law contributes the further factor $e^{-\delta}$. As in the proof of Lemma \ref{stochastic_domination}, this gives a $\nu$-mass at least $c\delta^4e^{-C\ell_R}$ of visible trajectories joining the two arms, starting in $B(w,1/2)$ and staying in $B(w,C_0\ell_R)$. Consequently the independent cloud $\Theta^s$ joins them with conditional probability at least
\begin{equation}\label{eq:app_poly_gluing}
    c s\delta^4e^{-C\ell_R}
        =c s\delta^4R^{-Ca}.
\end{equation}
For large $R$, $C_0\ell_R<(\log R)^2$ and each such local box is contained in $B(0,2R)$, so every connector is admitted by the model in \eqref{eq:polycost}.

There are at most $47$ junctions. Their gluing events are increasing events of the independent sprinkling cloud; conditional FKG and \eqref{eq:app_poly_gluing} therefore give
\[
    \mathbb P\big[B(x,\tfrac12)\connect{\mathcal O}B(y,\tfrac12)\big]
        \ge \mathbb P[E]\big(c s\delta^4R^{-Ca}\big)^{48}
        \ge c_2(M,\epsilon)R^{-48(5+Ca)}.
\]
All arm trajectories and connectors stay in $B(0,2R)$. The case $x=y$ follows by requiring one visible trajectory meeting $B(x,1/2)$ and staying in $B(x,2)$. Since $a$ and $C$ are universal, $\varkappa:=48(5+Ca)$ proves the proposition.
\end{proof}

	\bibliographystyle{plain}
	\IfFileExists{references.bib}{\bibliography{references}}{\par\noindent Bibliography source unavailable: \texttt{references.bib}.}

\end{document}